\documentclass[11pt]{amsart}
\usepackage[margin=1.10in]{geometry}
\usepackage{amsmath,amssymb,mathtools}
\usepackage{mathrsfs}
\usepackage{graphicx}
\usepackage{hyperref}
\hypersetup{
  colorlinks=true,
  citecolor=blue,
  linkcolor=red,
  urlcolor=black
}
\hypersetup{pdftitle={Asymptotic Spacing in the Chiral Model of Twisted Bilayer Graphene I: Infinitely Many Real Magic Angles},pdfauthor={Habib Ammari and Xin Fu}}
\allowdisplaybreaks[1]
\numberwithin{equation}{section}
\newtheorem{theorem}{Theorem}[section]
\newtheorem{lemma}[theorem]{Lemma}
\newtheorem{proposition}[theorem]{Proposition}

\theoremstyle{remark}

\DeclareMathOperator{\spec}{Spec}

\newcommand{\C}{\mathbb C}

\title[Infinitely many positive real magic parameters]{Asymptotic Spacing in the Chiral Model of Twisted Bilayer Graphene I: Infinitely Many Real Magic Angles}

\author[H.~Ammari]{Habib Ammari}
\address{Department of Mathematics, ETH Z\"urich, R\"amistrasse 101, 8092 Z\"urich, Switzerland.}
\email{habib.ammari@math.ethz.ch}

\author[X.~Fu]{Xin Fu}
\address{School of Science, Institute for Theoretical Sciences,
Westlake University, Hangzhou, Zhejiang 310030, P.R. China.}
\email{1550862645cf@gmail.com}

\date{\today}


\begin{document}

\begin{abstract}
We prove that the standard chiral Bistritzer--MacDonald model has an
exactly flat band at zero energy for an unbounded sequence of positive
real couplings. We reduce the problem to a boundary operator on the
Fourier lattice and show that its singular-value count above a fixed
threshold diverges with the coupling. The proof constructs subspaces
of arbitrarily large dimension on which a limiting transfer operator
strictly increases the norm of every nonzero vector.
\end{abstract}

\maketitle

\tableofcontents 

\section{Introduction}

Bistritzer and MacDonald \cite{BM} introduced a continuum model for
twisted bilayer graphene and found distinguished twist angles at which
the Dirac velocity vanishes. In the chiral model of Tarnopolsky,
Kruchkov, and Vishwanath \cite{TKV}, the vanishing of the Dirac velocity
yields an exactly flat band at zero energy. In the notation of \cite{TKV}, the dimensionless coupling is $\alpha=w_1/(\hbar v_F k_\theta)$, where
$k_\theta=2k_D\sin(\theta/2)$, $k_D$ is the magnitude of the monolayer
Dirac wavevector, $v_F$ is the monolayer Fermi velocity, and $w_1$ is the
intersublattice tunnelling amplitude.

\begin{figure}[htbp]
  \centering
  \includegraphics[width=0.65\linewidth]{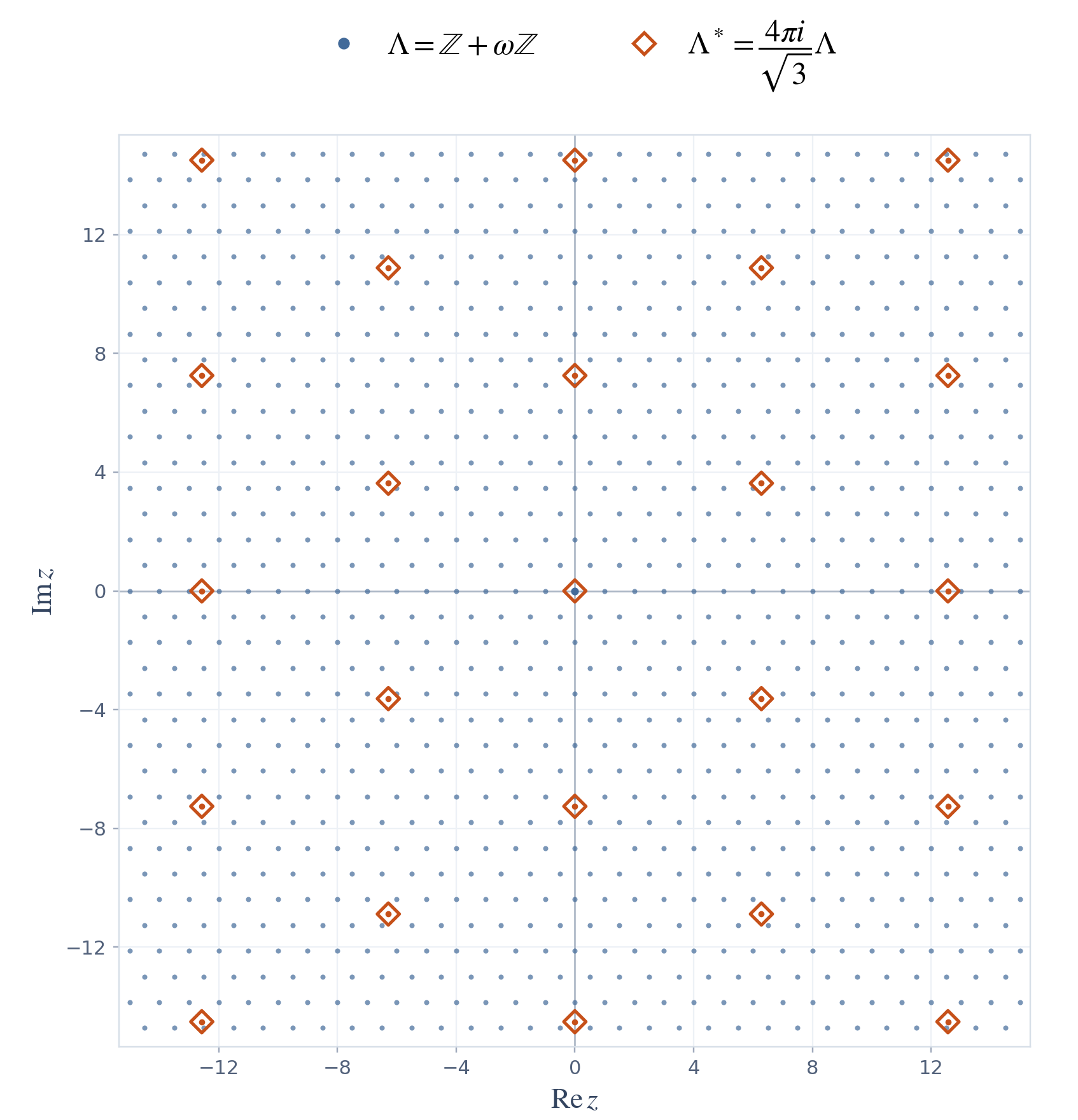}
  \caption{The lattice \(\Lambda=\mathbb Z+\omega\mathbb Z\) (blue
  circles) and its reciprocal lattice
  \(\Lambda^*=(4\pi i/\sqrt{3})\Lambda\) (orange diamonds), plotted
  on the same coordinate scale. The two markers coincide at the origin.}
  \label{fig:direct-reciprocal-lattices}
\end{figure}

\begin{figure}[htbp]
  \centering
  \includegraphics[width=\linewidth]{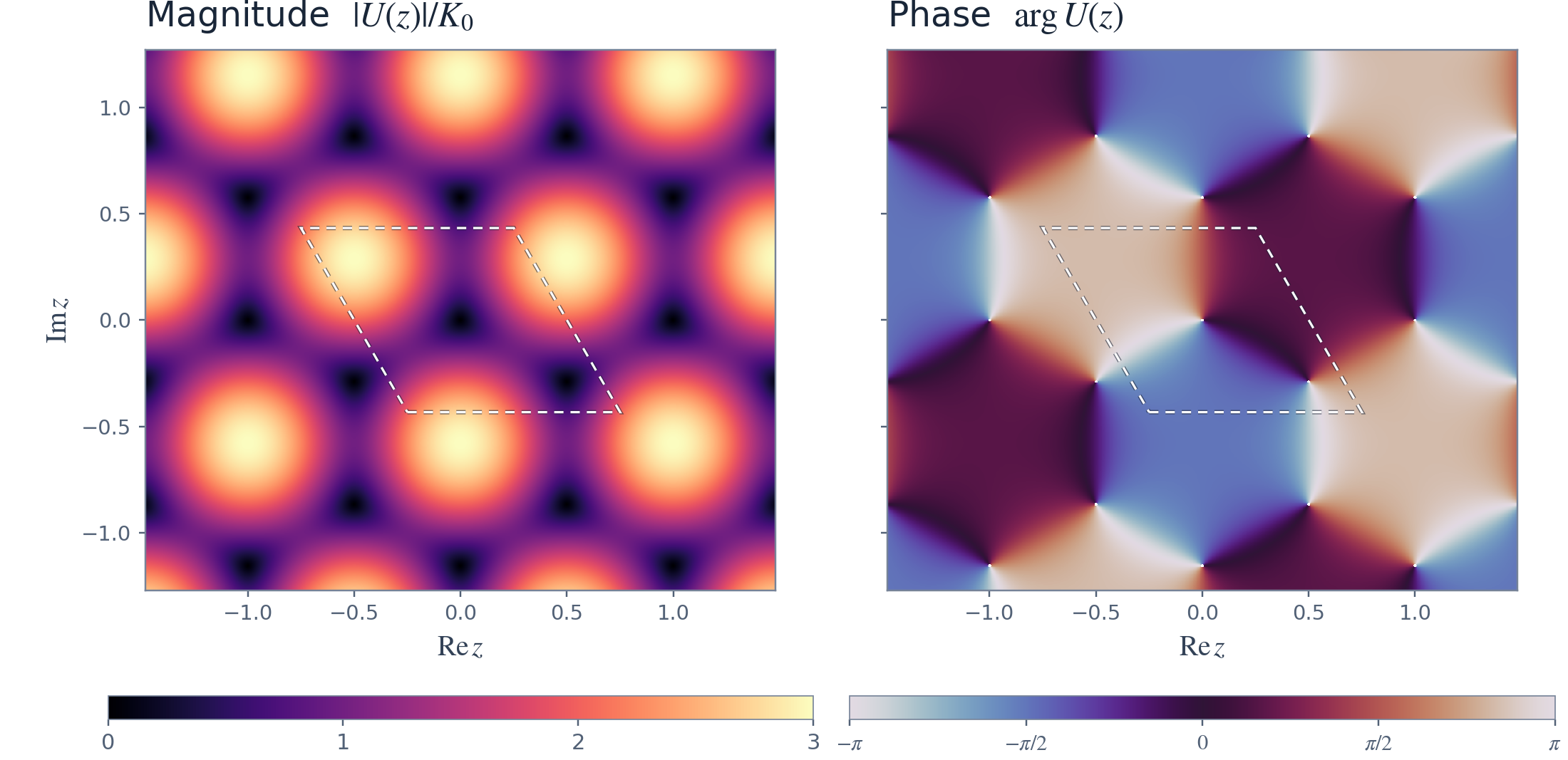}
  \caption{Normalized magnitude \(\lvert U(z)\rvert/K_0\) (left) and
  phase \(\arg U(z)\) (right) of the chiral potential defined in
  \eqref{eq:model}. The dashed parallelogram outlines a fundamental
  cell of the lattice \(\Lambda\).}
  \label{fig:chiral-potential}
\end{figure}

Let $\omega=e^{2\pi i/3}$, $\Lambda=\mathbb Z+\omega\mathbb Z$,
$\Lambda^*=(4\pi i/\sqrt3)\Lambda$, and $K_0=4\pi/3$. Figure~\ref{fig:direct-reciprocal-lattices} shows \(\Lambda\) and
\(\Lambda^*\) in the complex plane. For
$z,p\in\C$ put $\langle z,p\rangle=\Re(z\overline p)$. In the
normalization of \cite[(2.5)]{ZworskiSurvey}, the standard chiral
potential and the first-order operator are
\begin{equation}\label{eq:model}
 U(z)=-iK_0\sum_{j=0}^2\omega^j e^{i\langle z,\omega^jK_0\rangle},
 \qquad
 D(\alpha)=\begin{pmatrix}2D_{\bar z}&\alpha U(z)\\
                \alpha U(-z)&2D_{\bar z}\end{pmatrix},
 \qquad D_{\bar z}=i^{-1}\partial_{\bar z}.
\end{equation}
Figure~\ref{fig:chiral-potential} shows the magnitude and phase of \(U\).
We write $L_0^2$ for the two-component functions with square-integrable
restriction to a fundamental cell and boundary condition
\[
 u(z+\gamma)=\operatorname{diag}\big(e^{-i\langle\gamma,K_0\rangle},
                    e^{i\langle\gamma,K_0\rangle}\big)u(z),
 \qquad \gamma\in\Lambda.
\]
The domain $H_0^1$ consists of the $H^1_{\mathrm{loc}}$ functions
satisfying the same boundary condition. On
$L_0^2\oplus L_0^2$, the Bloch Hamiltonian is
\[
 H_k(\alpha)=\begin{pmatrix}0&(D(\alpha)+k)^*\\
                            D(\alpha)+k&0\end{pmatrix},
 \qquad k\in\C/\Lambda^*.
\]
We call a real coupling $\alpha$ a \emph{magic parameter} if
$0\in\spec H_k(\alpha)$ for every $k$, and denote the set of these
parameters by $\mathcal A$.

Becker, Embree, Wittsten, and Zworski characterized magic parameters
by a compact Birman--Schwinger operator \cite[Theorem~2]{BEWZ}.
We apply the criterion in the Bloch-fiber formulation of
\cite[Proposition~2.2]{BHZFine}. At $k=0$, which lies outside the
protected Dirac points $\{K_0,-K_0\}+\Lambda^*$, it gives
\begin{equation}\label{eq:flat-criterion}
  \alpha\in\mathcal A\quad\Longleftrightarrow\quad
  \ker_{H_0^1}D(\alpha)\ne0.
\end{equation}
On $L_0^2$, the operator $D(\alpha)D(0)^{-1}$ is an analytic
compact perturbation of the identity and equals the identity at
$\alpha=0$. The analytic Fredholm theorem therefore gives
discreteness of the magic set.

Watson and Luskin gave a computer-assisted proof of the existence of
a positive real magic parameter in $(0.57,0.61)$ \cite{WatsonLuskin}.
For the standard potential, Becker, Humbert, and Zworski proved
infinitude of the complex magic set and showed that the first positive
real magic parameter has minimal modulus among all magic parameters
and a flat band of multiplicity two
\cite[Theorems~2 and~3]{BHZIntegrability}. Their infinitude result
uses arithmetic identities for traces of powers of the compact
operator. Zeng \cite{Zeng} extended a fourth-order trace identity to
a wider class of symmetric potentials.

\begin{theorem}\label{thm:main}
For the potential \eqref{eq:model}, the set $\mathcal A\cap(0,\infty)$
is unbounded. More precisely, the index $\Delta(\alpha)$ defined in
Lemma~\ref{lem:boundary-index} satisfies
\[
  \lim_{\alpha\to\infty }\Delta(\alpha)=\infty .
\]
\end{theorem}

For fixed positive $w_1,v_F,k_D$, any sequence of magic parameters
$\alpha_j\to+\infty$ therefore gives a sequence of magic twist angles
tending to zero. Indeed, for all sufficiently large $j$,
$\theta_j=2\arcsin\!\bigl(w_1/(2\hbar v_F k_D\alpha_j)\bigr)$.

Tarnopolsky, Kruchkov, and Vishwanath observed approximately equal
spacing in $\alpha$ \cite{TKV}. Ren, Gao, MacDonald, and Niu derived a
semiclassical WKB approximation for small twist angles \cite{RenGao}.
Zworski \cite[Open Problem~1]{ZworskiSurvey} formulates the
asymptotic quantization problem, whose first requirement is
infinitude of the real sequence. The estimate
$1.515$ for the eventual spacing is based on the computations in
\cite[Section~5]{BEWZ} and is discussed in \cite[Section~4]{GZ} and
\cite[Section~1.1]{DZZ}. Dyatlov, Zeng, and Zworski \cite{DZZ}
develop a WKB analysis for a scalar model and prove a quantization
result in a one-dimensional example. Hitrik and Zworski
\cite[Theorem~1]{HZ} prove the exponential smallness of the normalized zero
modes near the edges and vertices of the stacking hexagon as
$\alpha\to+\infty$.

Navarro-Labastida and Naumis propose rescaling arguments for spacing
$3/2$ in \cite[Section~IV]{NNPRB} and \cite[Section~3.3]{NN}.
For $z'=\alpha z$ and $U_\alpha(z')=U(z'/\alpha)$, translation
by the rescaled lattice vector $\alpha\gamma$ gives
\[
 U_\alpha(z'+\alpha\gamma)=U(z'/\alpha+\gamma)
     =e^{i\langle\gamma,K_0\rangle}U_\alpha(z').
\]
The phase is independent of $\alpha$. In particular, the translation
identity does not provide an equivalence between the Bloch problems at
$\alpha$ and $\alpha+3$, as required by the argument following
\cite[Eq.~(33)]{NN}. Determining the asymptotic spacing between
consecutive positive real magic parameters remains an open problem.

The paper is organized as follows. The boundary reduction in Section~\ref{sec:boundary} gives a lower bound on the index by comparing two weighted \(\ell^2\) norms on the coordinate axes of
the Fourier lattice. Section~\ref{sec:wall} introduces the limiting
Volterra transfer. Appendix~\ref{app:corner} constructs exact
polynomial lifts and proves the comparison with the limit by scaling
Faber polynomials at a common corner of the two trace circles.
Sections~\ref{sec:analytic} and~\ref{sec:matching} identify the signed
small-mass expansion of the limiting Cayley transform. Its moment
matrix has finite compressions of an arbitrarily large positive index,
by the Mellin residue argument of Section~\ref{sec:positive}.
Section~\ref{sec:conclusion} converts these finite compressions into
positive trial spaces and concludes the proof.

\section{Reduction to boundary operators}\label{sec:boundary}

\begin{figure}[htbp]
  \centering
  \includegraphics[width=0.9\linewidth]{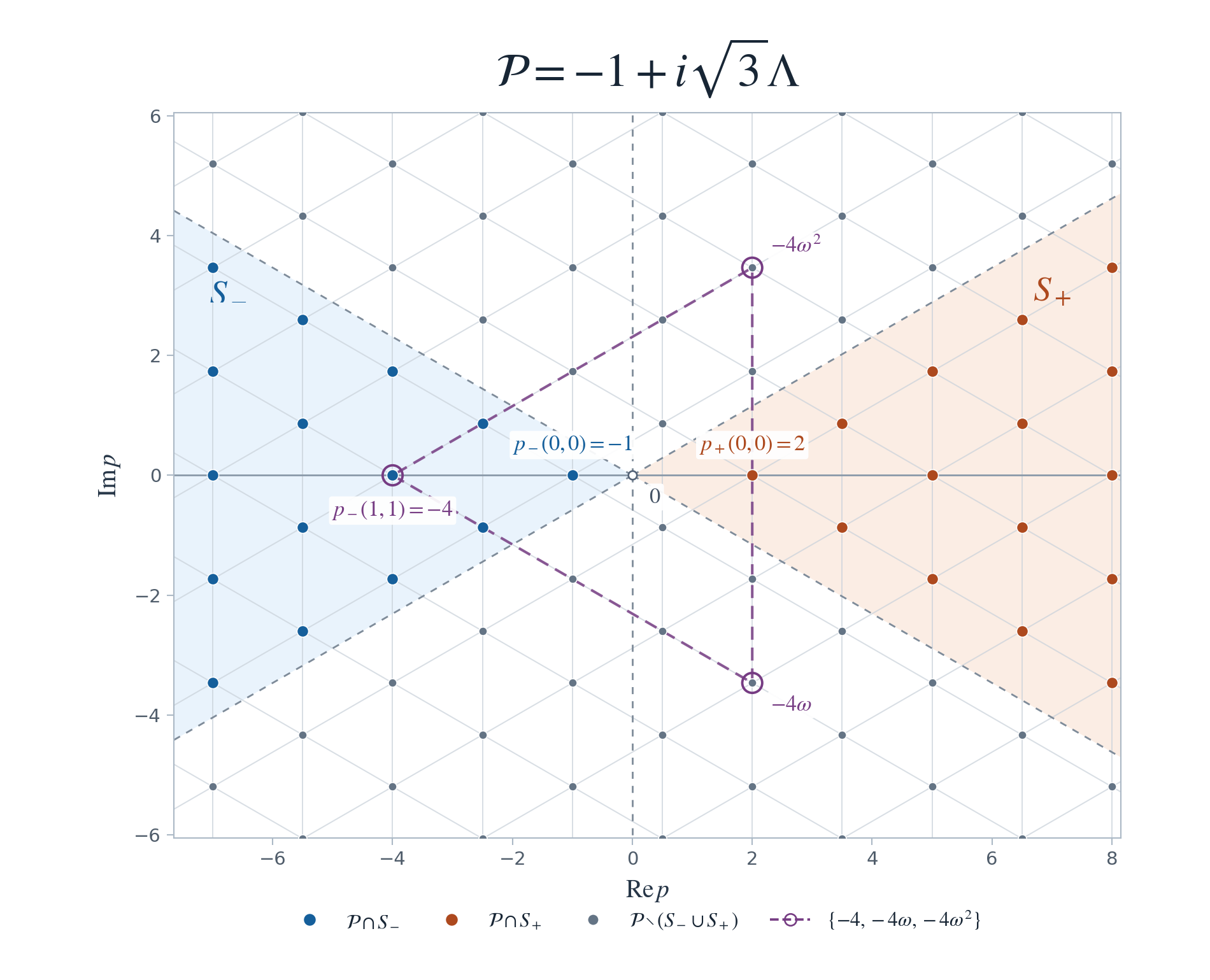}
  \caption{The Fourier lattice \(\mathcal P=-1+i\sqrt{3}\Lambda\)
    and the sectors \(S_-\) and \(S_+\) used to select orbit
    representatives. The purple circles mark the orbit
    \(\{-4,-4\omega,-4\omega^2\}\), whose representative is
    \(p_-(1,1)=-4\).}
  \label{fig:momentum-lattice}
\end{figure}

We put \(\beta=1-\omega\), and use the convention
\(\mathbb N=\{0,1,2,\ldots\}\). On \(\ell^2(\mathbb N^2)\), we define
\[
\begin{aligned}
  (Jg)(a,b)&=g(b,a),\\
  (Qg)(a,b)&=(2+\beta a+\bar\beta b)g(a,b),\\
  (Pg)(a,b)&=\bigl(\mathbf 1_{\{a=0\}}+\mathbf 1_{\{b=0\}}\bigr)g(a,b).
\end{aligned}
\]
Let \(S_a,S_b\) be the shifts
\[
  (S_ag)(a,b)=g(a-1,b),\qquad (S_bg)(a,b)=g(a,b-1),
\]
where \(g\) is extended by zero to negative indices, and set
\(A=I+\omega S_a^*+\bar\omega S_b^*\). In particular, we have
\[
  (Ag)(a,b)=g(a,b)+\omega g(a+1,b)+\bar\omega g(a,b+1).
\]
For \(h>0\), we define
\begin{equation}\label{eq:pencils}
  M_h=h\begin{pmatrix}J(I-Q)&0\\0&QJ\end{pmatrix}
        +\begin{pmatrix}0&A^*\\A&0\end{pmatrix},
  \qquad
  V=\begin{pmatrix}P&0\\0&0\end{pmatrix}.
\end{equation}
The domain of \(M_h\) in \(\ell^2(\mathbb N^2)\oplus\ell^2(\mathbb N^2)\) is
\begin{equation}\label{normofdomain}
\begin{split}
  \mathscr D=\Bigl\{(x,y)\in
   \ell^2(\mathbb N^2)\oplus\ell^2(\mathbb N^2):\
   \sum_{a,b\ge0}(1+a+b)^2
        \bigl(|x(a,b)|^2+|y(a,b)|^2\bigr)<\infty\Bigr\}.
\end{split}
\end{equation}
Since \(V\) is bounded on \(\ell^2(\mathbb N^2)\oplus\ell^2(\mathbb N^2)\), \(M_h+\xi V\) has
the same domain $\mathscr D$ for every \(\xi\in\mathbb C\).

\begin{lemma}\label{lem:lattice-reduction}
For \(\alpha>0\), set \(h=\alpha^{-1}\). The operators
\(M_h\pm V\) are self-adjoint on \(\mathscr D\). Moreover,
\begin{equation}\label{equivalentcriteria2}
  \ker(M_h+V)\oplus\ker(M_h-V)\ne\{0\}
  \quad\Longrightarrow\quad
  \alpha\in\mathcal A .
\end{equation}
\end{lemma}

\begin{proof}
The adjoint of the multiplication operator \(Q\) is \(JQJ\). Both have the domain
\[
  \{g\in\ell^2(\mathbb N^2):(1+a+b)g(a,b)\in\ell^2(\mathbb N^2)\},
\]
which is invariant under \(J\). Since \(J=J^*\) and \(J^2=I\),
\[
  (J(I-Q))^*=(I-Q^*)J=J(I-Q),\qquad
  (QJ)^*=JQ^*=QJ
\]
on this domain. The off-diagonal block in \(M_h\) and the
perturbations \(\pm V\) are bounded and self-adjoint. The bounded
perturbation theorem gives the asserted self-adjointness on
\(\mathscr D\).

Assume that $u=(u_1,u_2)^\top\in H^1_0$. The boundary conditions of $u$, together with
\(\Lambda^*/K_0=i\sqrt3\Lambda\), imply that the Fourier momenta of $u_1$ and $u_2$, divided by \(K_0\), lie in
\begin{equation}
    \mathcal P=-1+i\sqrt3\Lambda \quad \mathrm{and} \quad -\mathcal{P},
\end{equation}
respectively. With \(e_p(z)=e^{i\langle z,K_0p\rangle}\), we may write
\begin{equation}\label{fourierrepofu}
  u_1(z)=\sum_{p\in\mathcal P} f(p)e_p(z),\qquad
  u_2(z)=\sum_{p\in\mathcal P} g(p)e_{-p}(z).
\end{equation}
Under \eqref{fourierrepofu}, \(H_0^1\) corresponds to
\(\mathcal D\oplus\mathcal D\), where
\[
  \mathcal D
   =\left\{f\in\ell^2(\mathcal P):
     \sum_{p\in\mathcal P}|p|^2|f(p)|^2<\infty\right\}.
\]
By \eqref{eq:model}, it follows that
\begin{equation}\label{planewavedifferentialeq}
  \frac{2D_{\bar z}}{K_0}e_q=q e_q,\qquad
  \frac{U(\pm z)}{K_0}e_q
     =-i\sum_{j=0}^2\omega^j e_{q\pm\omega^j}.
\end{equation}
Using \eqref{fourierrepofu} and \eqref{planewavedifferentialeq}, we obtain
\begin{equation}\label{eqforfandw}
  D(\alpha)u=0
  \quad\Longleftrightarrow\quad
  \mathcal{M}_p f-i\alpha \mathcal{B} g=0,\qquad -\mathcal{M}_pg-i\alpha \mathcal{B} f=0,
\end{equation}
where
\[
  (\mathcal{M}_pf)(p)=pf(p),\qquad
  (\mathcal{B} f)(p)=\sum_{j=0}^2\omega^j f(\omega^j-p).
\]

Let \((Rf)(p)=f(\bar p)\). Since conjugation preserves \(\mathcal P\)
and \(\mathcal D\), \(R\) is a unitary involution on
\(\ell^2(\mathcal P)\). For \(s\in\{1,-1\}\), a solution of
\begin{equation}\label{functionforRintermediate}
    (R\mathcal{M}_p+s\alpha R\mathcal{B} )f=0
\end{equation}
satisfies the two equations in the right-hand side of \eqref{eqforfandw} with \(g=si f\). 

The lattice coordinates below describe the rotation sector
\[
  \mathcal H_\omega
    =\{f\in\ell^2(\mathcal P):f(\omega p)=\omega f(p)
        \text{ for every }p\in\mathcal P\}.
\]
Since \(\omega\mathcal P=\mathcal P\), the operator
\((Tf)(p)=f(\omega p)\) is unitary, and
\[
  T\mathcal{M}_p=\omega \mathcal{M}_pT,\qquad T\mathcal{B} =\omega \mathcal{B} T,\qquad TR=RT^{-1}.
\]
These identities imply that \(R\mathcal{M}_p\) maps
\(\mathcal D\cap\mathcal H_\omega\) into \(\mathcal H_\omega\)
and that \(R\mathcal{B} \) maps \(\mathcal H_\omega\) into itself.

The identities \(i\sqrt3=\bar\beta-\beta\),
\(i\sqrt3\,\omega=-\bar\beta\), and \(\beta+\bar\beta=3\) give
\begin{equation}\label{representationofP}
    i\sqrt3\Lambda=\mathbb Z\beta+\mathbb Z\bar\beta,
  \qquad
  \mathcal P=-1+i\sqrt3\Lambda=2+i\sqrt3\Lambda.
\end{equation}
Let
\[
  S_+=\{s\beta+t\bar\beta:s,t>0\},
  \qquad S_-=-S_+.
\]
Then, \(S_+\) and \(S_-\) are the open sectors
of angle \(\pi/3\) centered on the positive and negative real half-axes.
Their rotations \(\omega^k S_\pm\), \(k=0,1,2\), are pairwise disjoint
and cover the plane apart from the boundary rays and the origin.

From \eqref{representationofP}, every \(p\in\mathcal P\) has a unique representation
\[
  p=2+\beta a+\bar\beta b
   =\beta\left(a+\tfrac23\right)
     +\bar\beta\left(b+\tfrac23\right),
  \qquad a,b\in\mathbb Z.
\]
Both coefficients $a+\tfrac23$ and $b+\tfrac23$ in the \((\beta,\bar\beta)\) basis are nonzero.
Hence \(p\) lies on neither of the lines spanned by \(\beta\) and
\(\bar\beta\). Since \(\omega\mathcal P=\mathcal P\), the rotated
boundary rays also contain no point of \(\mathcal P\). It follows
that each rotation orbit $\{p,\omega p,\omega^2p\}$ meets \(S_+\cup S_-\) in exactly one point.

For \(p\in S_+\), the representation above gives
\[
  p\in S_+
  \quad\Longleftrightarrow\quad
  a+\tfrac23>0,\quad b+\tfrac23>0
  \quad\Longleftrightarrow\quad
  a,b\in\mathbb N.
\]
For $p\in S_-$, we use \(-p\in 1+i\sqrt3\Lambda\) to write
\[
  -p=1+\beta a+\bar\beta b
     =\beta\left(a+\tfrac13\right)
       +\bar\beta\left(b+\tfrac13\right),
  \qquad a,b\in\mathbb Z.
\]
The condition \(p\in S_-\) is equivalent to \(-p\in S_+\), hence to
\(a+\tfrac13>0\) and \(b+\tfrac13>0\), or equivalently \(a,b\in\mathbb N\).
Define the parametrizations
\(p_\pm\colon\mathbb N^2\to\mathcal P\cap S_\pm\) by
\begin{equation}\label{eq:orbits}
  p_-(a,b)=-1-\beta a-\bar\beta b,
  \qquad
  p_+(a,b)=2+\beta a+\bar\beta b,
  \qquad (a,b)\in\mathbb N^2.
\end{equation}
Each map is a bijection, and the union of their ranges contains exactly one point of every
rotation orbit in \(\mathcal P\).

Define
\(\Phi:\mathcal H_\omega\to
\ell^2(\mathbb N^2)\oplus\ell^2(\mathbb N^2)\) by
\[
  \Phi f=(x,y),\qquad
  x(a,b)=\sqrt3\,f(p_-(a,b)),\qquad
  y(a,b)=\sqrt3\,f(p_+(b,a)).
\]
Each orbit contains three points, on which \(f\) has the same
modulus. The values at the representatives can be extended uniquely by
\(f(\omega p)=\omega f(p)\). Hence, \(\Phi\) is unitary.
Since \(|p_\pm(a,b)|\asymp 1+a+b\), it maps
\(\mathcal D\cap\mathcal H_\omega\) onto \(\mathscr D\).

Since \(\overline{p_\pm(a,b)}=p_\pm(b,a)\) and
\((R\mathcal{M}_pf)(p)=\bar p f(\bar p)\), we have
\begin{equation}\label{eq:lattice-kinetic}
  \Phi R\mathcal{M}_p\Phi^{-1}
    =\begin{pmatrix}J(I-Q)&0\\0&QJ\end{pmatrix}.
\end{equation}
For the coupling, set \(\sigma_j(p)=\omega^j-\bar p\), so that
\((R\mathcal{B} f)(p)=\sum_{j=0}^2\omega^j f(\sigma_j(p))\).
At \(p=p_-(a,b)\), the three arguments are given by
\begin{equation}\label{eq:lattice-negative-targets}
\begin{aligned}
  \sigma_0(p)&=p_+(b,a),\\
  \sigma_1(p)&=
  \begin{cases}
    p_+(b-1,a),& b\ge1,\\
    \omega^2p_-(a,0),& b=0,
  \end{cases}\\
  \sigma_2(p)&=
  \begin{cases}
    p_+(b,a-1),& a\ge1,\\
    \omega p_-(0,b),& a=0.
  \end{cases}
\end{aligned}
\end{equation}
By \eqref{eq:lattice-negative-targets} and the rotation relation,
the \(j=1\) term contributes \(x(a,0)\) when \(b=0\), and the
\(j=2\) term contributes \(x(0,b)\) when \(a=0\). Thus, the first
component of \(\Phi R\mathcal{B} f\) is
\[
  (Px)(a,b)+y(a,b)+\bar\omega y(a-1,b)+\omega y(a,b-1)
    =(Px+A^*y)(a,b).
\]
At \(p=p_+(b,a)\), the arguments for \(j=0,1,2\) are
\(p_-(a,b)\), \(p_-(a+1,b)\), and \(p_-(a,b+1)\), respectively.
Thus, the second component is \(Ax\), and
\begin{equation}\label{eq:lattice-coupling}
  \Phi R\mathcal{B} \Phi^{-1}=\begin{pmatrix}P&A^*\\A&0\end{pmatrix}.
\end{equation}

For \(s\in\{1,-1\}\), put \(U_s=\operatorname{diag}(I,sI)\).
Equations \eqref{eq:lattice-kinetic} and
\eqref{eq:lattice-coupling} give the identity on \(\mathscr D\)
\begin{equation}\label{eq:lattice-intertwining}
  \alpha^{-1}U_s\Phi(R\mathcal{M}_p+s\alpha R\mathcal{B} )\Phi^{-1}U_s^*
   =M_h+sV.
\end{equation}
If \(0\ne g\in\ker(M_h+sV)\), then
\(f=\Phi^{-1}U_s^*g\) belongs to
\(\mathcal D\cap\mathcal H_\omega\) and satisfies
\((R\mathcal{M}_p+s\alpha R\mathcal{B} )f=0\). 
By \eqref{eqforfandw} and \eqref{functionforRintermediate}, the criterion \eqref{eq:flat-criterion}
gives \(\alpha\in\mathcal A\).
\end{proof}

\begin{lemma}\label{lem:boundary-index}
The operators $M_h\pm iV$ are invertible for $h>0$. On
$\operatorname{ran}V$, we define
\[
 C_h=V^{1/2}(M_h+iV)^{-1}V^{1/2},\qquad
 \Delta(\alpha)=\#\{j:s_j(C_{1/\alpha})>2^{-1/2}\}.
\]
Here, $s_j$ are the singular values, counted with multiplicity.
We write $V^{-1/2}$ for the inverse of $V^{1/2}$ on its closed
range $\operatorname{ran}V$, which consists of first-component data
supported on the two axes. At their common origin, the inverse weight
is $1/\sqrt2$.
Then $\Delta$ is finite, vanishes for a sufficiently small positive
$\alpha$, and is locally constant on $(0,\infty)\setminus\mathcal A$.
If $E$ is an $m$-dimensional subspace
of $\mathscr{D}$ such that $M_hu\in\operatorname{ran}V$ and
\begin{equation}\label{eq:trace-test}
 \|V^{1/2}u\|>\|V^{-1/2}M_hu\| ,\quad u\in E\setminus\{0\},
\end{equation}
then $\Delta(h^{-1})\ge m$.
\end{lemma}

\begin{proof}
Write \(M_h+iV=hL+W\), where
\[
  L=\begin{pmatrix}J(I-Q)&0\\0&QJ\end{pmatrix},
  \qquad
  W=\begin{pmatrix}0&A^*\\A&0\end{pmatrix}+iV.
\]
The multiplication operators \(I-Q\) and \(Q\) have coefficients
\(p_-(a,b)\) and \(p_+(a,b)\), respectively, satisfying \(|p_\pm(a,b)|\asymp 1+a+b\). Thus,
by the definition \eqref{normofdomain} of $\mathscr{D}$,  \(L\)
is an isomorphism from $\mathscr{D}$ onto \(\ell^2(\mathbb N^2)\oplus\ell^2(\mathbb N^2)\), with inverse
\[
  L^{-1}=\begin{pmatrix}(I-Q)^{-1}J&0\\0&JQ^{-1}\end{pmatrix}:
  \ell^2(\mathbb N^2)\oplus\ell^2(\mathbb N^2) \rightarrow \mathscr{D}.
\]
The reciprocal multipliers \(p_\pm(a,b)^{-1}\) tend to zero as
\(a+b\to\infty\). Truncating them to \(a+b\le N\) gives finite-rank
operators converging in operator norm. Hence \(L^{-1}\) is compact
as an operator on $\ell^2(\mathbb N^2)\oplus\ell^2(\mathbb N^2)$. Since \(W\) is bounded,
the factorization
\[
  M_h+iV=(hI+WL^{-1})L
\]
shows that \(M_h+iV\) is Fredholm of index zero.

To prove injectivity, let \((M_h+iV)u=0\). Taking the imaginary part
of the inner product with \(u\) gives \(\|V^{1/2}u\|^2=0\).
Consequently \(Vu=0\) and \(M_hu=0\). Write \(u=(x,Jy)\).
The identity \(Px=0\) gives \(x(0,b)=0\) for every \(b\ge0\).
Applying \(J\) to the first component of \(M_hu=0\), we obtain
\begin{equation}\label{eq:xy-equations}
  A^\top y+h(I-Q)x=0,\qquad Ax+hQy=0,
\end{equation}
where \(A^\top =JA^*J=I+\omega S_a+\bar\omega S_b\).

Extend \(y\) by zero outside \(\mathbb N^2\). We prove $u=0$ by induction. Suppose that
\(x(a,b)=0\) and \(y(a-1,b)=0\) for every \(b\ge0\). The first
equation in \eqref{eq:xy-equations} on the row \(a\) then gives
\[
  y(a,b)+\bar\omega\,y(a,b-1)=0,\qquad b\ge0.
\]
Since \(y(a,-1)=0\), induction in \(b\) gives \(y(a,b)=0\) for
every \(b\ge0\). The second equation on the row \(a\) now gives
\(\omega x(a+1,b)=0\) for every \(b\ge0\). The induction in \(a\)
starts with \(x(0,b)=y(-1,b)=0\), so \(x=y=0\). Since \(M_h+iV\)
is Fredholm of index zero, it is invertible. The adjoint
\(M_h-iV\) is also invertible.

Set \(R_h=(M_h+iV)^{-1}\). The factorization above gives
\[
  R_h=L^{-1}(hI+WL^{-1})^{-1}.
\]
In particular, \(R_h\) is compact. The bounded factor
\(hI+WL^{-1}\) depends continuously on \(h\) in operator norm
and is invertible for every \(h>0\). Hence, \(R_h\) is continuous
on \((0,\infty)\). Moreover, a Neumann series for
\((I+h^{-1}WL^{-1})^{-1}\) gives \(\|R_h\|=O(h^{-1})\) as
\(h\to\infty\). It follows that \(C_h=V^{1/2}R_hV^{1/2}\) is compact
and continuous in \(h\), with \(\|C_h\|=O(h^{-1})\). Thus,
\(\Delta(\alpha)\) is finite for every \(\alpha>0\) and vanishes
for all sufficiently small positive \(\alpha\).

Since \(R_h^*=(M_h-iV)^{-1}\), the resolvent identity yields
\[
  R_h-R_h^*=-2iR_h^*VR_h=-2iR_hVR_h^*.
\]
Multiplying these identities on the left and right by \(V^{1/2}\)
gives
\[
  C_h-C_h^*=-2iC_h^*C_h=-2iC_hC_h^*.
\]
Thus, \(C_h\) is normal. If \(\lambda\ne0\) is an eigenvalue of
\(C_h\), the first identity gives
\(\operatorname{Im}\lambda=-|\lambda|^2\). Equivalently,
\(\operatorname{Im}(\lambda^{-1})=1\), so
\(\lambda=(i-t)^{-1}\) for some \(t\in\mathbb R\).

For each \(t\in\mathbb R\), the trace map \(u\mapsto V^{1/2}u\)
is an isomorphism
\[
  \ker(M_h+tV)\longrightarrow
  \ker\bigl(C_h-(i-t)^{-1}I\bigr).
\]
Indeed, if \((M_h+tV)u=0\), then
\[
  (M_h+iV)u=(i-t)Vu,\qquad
  C_h V^{1/2}u=(i-t)^{-1}V^{1/2}u.
\]
The first equality also implies that \(V^{1/2}u=0\) forces \(u=0\).
Conversely, if \(C_h\eta=(i-t)^{-1}\eta\), then
\(u=(i-t)R_hV^{1/2}\eta\) satisfies \(V^{1/2}u=\eta\) and
\[
  (M_h+iV)u=(i-t)V^{1/2}\eta=(i-t)Vu.
\]
Hence, \((M_h+tV)u=0\).

The nonzero singular values of the compact normal operator \(C_h\)
are the moduli of its nonzero eigenvalues, with multiplicity.
Since
\[
  |(i-t)^{-1}|=(1+t^2)^{-1/2},
\]
the threshold \(2^{-1/2}\) is a singular value of \(C_h\) exactly
when one of \(M_h+V\) and \(M_h-V\) has a nontrivial kernel.
By Lemma \ref{lem:lattice-reduction}, this implies \(h^{-1}\in\mathcal A\).
Thus, at any \(\alpha_0\in(0,\infty)\setminus\mathcal A\), the
singular values of \(C_{1/\alpha_0}\) are separated from the
threshold \(2^{-1/2}\). The bound
\[
  |s_j(C_{1/\alpha})-s_j(C_{1/\alpha_0})|
  \le \|C_{1/\alpha}-C_{1/\alpha_0}\|
\]
holds uniformly in \(j\). Norm continuity therefore gives the
local constancy of \(\Delta\) on \((0,\infty)\setminus\mathcal A\).

For the final assertion, let \(E\) satisfy the stated hypotheses for
\(m=\dim E\ge1\). For \(u\in E\), we set
\[
  F_u=V^{1/2}u,\qquad
  G_u=V^{-1/2}M_hu,\qquad
  \eta_u=G_u+iF_u.
\]
Since \(M_hu\in\operatorname{ran}V\), we have
\[
  V^{1/2}\eta_u=(M_h+iV)u,\qquad C_h\eta_u=F_u.
\]
The first identity and invertibility of \(M_h+iV\) imply that the map
\(u\mapsto\eta_u\) is injective. The image
\[
  Y=\{\eta_u:u\in E\}\subset\operatorname{ran}V
\]
is therefore an \(m\)-dimensional subspace.

Since \(M_h\) is self-adjoint, $\langle F_u,G_u\rangle
  =\langle u,M_hu\rangle$ is real, so \(\|\eta_u\|^2=\|G_u\|^2+\|F_u\|^2\). For every
nonzero \(\eta_u\in Y\), the corresponding \(u\) is nonzero, and
\eqref{eq:trace-test} gives \(\|F_u\|>\|G_u\|\). Thus
\begin{equation}\label{inequalityCetaeta}
    \frac{\|C_h\eta_u\|^2}{\|\eta_u\|^2}
  =\frac{\|F_u\|^2}{\|G_u\|^2+\|F_u\|^2}
  >\frac12.
\end{equation}
The unit sphere of \(Y\) is compact because \(Y\) is finite-dimensional.
The continuous function \(\eta\mapsto\|C_h\eta\|^2\) attains its
minimum on this sphere, and inequality \eqref{inequalityCetaeta} gives
\[
  \min_{\substack{\eta\in Y\\\|\eta\|=1}}\|C_h\eta\|^2>\frac12.
\]

By the min--max principle for the positive compact operator
\(C_h^*C_h\), it follows that
\[
  s_m(C_h)^2
  =\sup_{\substack{L\subset\operatorname{ran}V\\\dim L=m}}
     \inf_{\substack{\eta\in L\\\|\eta\|=1}}\|C_h\eta\|^2
  \ge
     \min_{\substack{\eta\in Y\\\|\eta\|=1}}\|C_h\eta\|^2
  >\frac12.
\]
Since the singular values are arranged in nonincreasing order, at least \(m\) of them
are strictly larger than \(2^{-1/2}\). Hence,
\(\Delta(\alpha)\ge m\) for \(\alpha=h^{-1}\).
\end{proof}

\section{The limiting wall operator}\label{sec:wall}

The trace test \eqref{eq:trace-test} reduces the lower bound of the index $\Delta(\alpha)$
to constructing Fourier lattice vectors \(u\) with
\(M_hu\in\operatorname{ran}V\) whose weighted state trace has a larger
norm than the weighted forcing trace. To construct such vectors for
small \(h\), Appendix~\ref{app:corner} prescribes the forcing on one
coordinate axis and solves the resulting lattice equations by a
recursion for generating polynomials. The two trace norms in
\eqref{eq:trace-test} are expressed in terms of these polynomials in
\eqref{eq:corner-lattice-trace-norms}.

The recursion is then rescaled near \(q=1\), a corner of the
boundary of \(\overline{\mathbb D}\cup T(\overline{\mathbb D})\),
where \(T(z)=-\omega^2-\omega z\) is the affine map in
\eqref{eq:corner-denominators}. The rescaled Faber polynomial degree gives the
continuous variable \(t\), and a Cayley change of the transverse
variable gives the disk coordinate \(v\). In this coordinate, the
divided differences in the limiting recursion are expressed through
the backward shift on \(H^2(\mathbb D)\), and the state trace is
recovered by evaluation at \(v=0\); see
\eqref{eq:corner-hardy-word} and \eqref{eq:corner-moment-intertwining}.
We construct the resulting transfer operator \(S_\varepsilon\) below.
For the lattice comparison, \(S_1\) maps the limiting forcing profile
\(f\) to the limiting state profile \(S_1f\).
Proposition~\ref{prop:corner} transfers a strict norm gain for \(S_1\)
back to the lattice trace test.

\subsection{Construction of the wall transfer operator}

Let \(v\) denote the complex variable in \(\mathbb D=\{v\in \mathbb{C}:|v|<1\}\), and $H^2(\mathbb{D})$ be the Hardy space
\begin{equation}\label{eq:hardy-norm}
    H^2(\mathbb{D}) = \left\{F(v)=\sum_{j=0}^\infty a_j v^j: \|F\|_{H^2(\mathbb{D})}^2=\sum_{j=0}^\infty |a_j|^2<\infty\right\}.
\end{equation}
Let $S$ be the shift operator on $H^2(\mathbb{D})$, $(SF)(v)=vF(v)$, and
\begin{equation}\label{eq:hardy-mode-operators}
    M=I+S^*,\qquad B=(1-v^2)\partial_v-v.
\end{equation}

For an \(H^2(\mathbb D)\)-valued function \(t\mapsto F(t,\cdot)\), we define the operators
\begin{equation}\label{eq:hardy-time-operators}
    \begin{aligned}
        & (\mathcal{J}F)(t,\cdot)=\int_t^\infty (s-t)F(s,\cdot)\,ds,
  \qquad
  (\mathcal{G}F)(t,\cdot)=\int_t^\infty sF(s,\cdot)\,ds, \\
  &\mathcal{L}=\tfrac32 \mathcal{G}+(B-I)\mathcal{J}.
    \end{aligned}
\end{equation}

For \(\varepsilon>0\) and \(f\in C_c^\infty(0,\infty)\), we define
\begin{equation}\label{definingseriesforYf}
\begin{aligned}
    Y_f&=\sum_{n=0}^\infty
\left(-\frac{3}{\varepsilon^2}\right)^n
(M^*\mathcal{L}M\mathcal{L})^n(f), \\
X_f&=\frac{\sqrt3}{\varepsilon} \sum_{n=0}^\infty
\left(-\frac{3}{\varepsilon^2}\right)^n
\mathcal{L} (M^*\mathcal{L}M\mathcal{L})^n(f).
\end{aligned}
\end{equation}
Finally, we define
\begin{equation}\label{eq:wall-transfer}
    (S_\varepsilon f)(t)=X_f(t,0).
\end{equation}

\begin{lemma}\label{lem:hardy-iteration}
Let \(\varepsilon>0\), \(T>0\), and \(f\in C_c^\infty(0,\infty)\),
with \(f(t)=0\) for \(t>T\). Regard \(f(t)\) as constant in \(v\).
Both series in \eqref{definingseriesforYf} converge uniformly on
\([0,T]\times\overline{\mathbb D}\), together with their termwise
derivatives \(\partial_t^r\partial_v^d\) for all nonnegative
integers \(r,d\). Their sums vanish for \(t>T\) and satisfy
\begin{equation}\label{eq:hardy-wall}
  X_f=\frac{\sqrt3}{\varepsilon}\mathcal L Y_f,\qquad
  Y_f=f-\frac{\sqrt3}{\varepsilon}M^*\mathcal L MX_f.
\end{equation}
In particular, \(S_\varepsilon f\) is smooth up to \(t=0\) and
vanishes for \(t>T\).
\end{lemma}

\begin{proof}
We first estimate the terms of \eqref{definingseriesforYf} according
to the number \(k\) of occurrences of \(\mathcal L\).
The term of index \(n\) in \(Y_f\) has \(k=2n\), and the term
of index \(n\) in \(X_f\) has \(k=2n+1\).
For \(k\ge1\), expand each occurrence of \(\mathcal L\) by
\eqref{eq:hardy-time-operators}. Fix one of the resulting terms,
with \(j\) factors \((B-I)\mathcal J\) and \(k-j\) factors
\(\tfrac32\mathcal G\), and denote it by \(R(t,v)\) before
multiplication by the scalar coefficient in the series.

Since \(f\) is constant in \(v\), the factors acting in \(v\)
in \(R(t,v)\) give a single polynomial \(p(v)\). By
\eqref{eq:hardy-mode-operators}, \(B-I\) and \(M^*=I+S\) each
raise the degree by at most one, and \(M\) preserves the space
of polynomials of any fixed degree. The degree at every stage
is therefore at most \(2k\). For any polynomial \(q\) of degree
at most \(2k\), \eqref{eq:hardy-norm} gives
\[
  \|\partial_v q\|_{H^2(\mathbb D)}\le 2k\|q\|_{H^2(\mathbb D)},
  \qquad
  \|(B-I)q\|_{H^2(\mathbb D)}
      \le (4k+2)\|q\|_{H^2(\mathbb D)}.
\]
Together with \(\|M\|,\|M^*\|\le2\), these estimates give
\begin{equation}\label{eq:hardy-polynomial-bound}
  \deg p\le2k,\qquad
  \|p\|_{H^2(\mathbb D)}\le C^k(k+1)^j,
\end{equation}
where \(C\) also absorbs the factors of \(\tfrac32\).

To estimate the time derivatives, we write \(R\) as an integral over
a region independent of \(t\). For \(F\) vanishing for \(s>T\),
Fubini's theorem and \eqref{eq:hardy-time-operators} give
\[
  (\mathcal JF)(t,\cdot)=\int_t^T\int_u^T F(s,\cdot)\,ds\,du,
  \qquad 0\le t\le T.
\]
Thus, the \(j\) factors \(\mathcal J\) give two integrations each,
and the \(k-j\) factors \(\mathcal G\) give one integration and
one linear factor each. Writing \(s_i=t+u_i\) in the resulting
ordered integral, we obtain
\begin{equation}\label{eq:hardy-simplex}
  R(t,v)
  =p(v)\int_{0\le u_1\le\cdots\le u_m\le T}
       \prod_{i\in\mathcal I}(t+u_i)\,
       f(t+u_m)\,du_1\cdots du_m,
  \qquad m=k+j,\quad |\mathcal I|=k-j,
\end{equation}
where \(\mathcal I\subseteq\{1,\ldots,m\}\) records the
integration variables associated with \(\mathcal G\). The
upper bound \(u_m\le T-t\) may be replaced by \(u_m\le T\)
because \(f(t+u_m)=0\) when \(t+u_m>T\).

In \eqref{eq:hardy-simplex}, \(\partial_t^r\) acts on \(f\)
and on the \(k-j\) linear factors. The product rule gives at
most \((k+1)^r\) terms, counted with multiplicity. On the support
of each derivative of \(f(t+u_m)\), the remaining linear factors
are bounded by \(T\). Differentiating at most \(r\) of these
factors changes the bound \(T^{k-j}\) by at most
\(\max\{1,T^{-r}\}\). The simplex has volume \(T^{k+j}/(k+j)!\).
For the \(v\)-derivatives, Cauchy--Schwarz applied to the
coefficients of \(p\) gives
\[
  \sup_{|v|\le1}|\partial_v^d p(v)|
  \le (2k+1)^{d+1/2}\|p\|_{H^2(\mathbb D)}.
\]
Combining these estimates with \eqref{eq:hardy-polynomial-bound}
yields
\begin{equation}\label{eq:hardy-mixed-bound}
  \sup_{(t,v)\in[0,T]\times\overline{\mathbb D}}
    |\partial_t^r\partial_v^d R(t,v)|
  \le C_{r,d,T}(k+1)^{r+d+1/2}
     \frac{C^k(k+1)^jT^{2k}}{(k+j)!}
     \|f\|_{C^r([0,T])}.
\end{equation}

To sum \eqref{eq:hardy-mixed-bound}, we use
\((k+j)!\ge k!(k+1)^j\) and the \(\binom{k}{j}\) choices of
the \(j\) factors \((B-I)\mathcal J\). The scalar coefficient
of the original term has absolute value
\((\sqrt3/\varepsilon)^k\). Hence, the sum of the bounds for the
expanded terms, including this coefficient, is at most
\begin{equation}\label{eq:hardy-series-bound}
  C_{r,d,T}\|f\|_{C^r([0,T])}
  \frac{(k+1)^{r+d+1/2}}{k!}
  \left(\frac{2\sqrt3\,CT^2}{\varepsilon}\right)^k.
\end{equation}
For fixed \(\varepsilon,T,r,d\), \eqref{eq:hardy-series-bound}
is summable in \(k\). The Weierstrass \(M\)-test gives uniform
convergence of the two series and of their termwise mixed
derivatives. The term with \(k=0\) in \(Y_f\) is \(f\).

It remains to pass from the series to \eqref{eq:hardy-wall}.
Let \(Y_{f,N},X_{f,N}\) be the partial sums through \(n=N\) in
\eqref{definingseriesforYf}. By linearity and an index shift,
\begin{equation}\label{eq:hardy-partial-sums}
  X_{f,N}=\frac{\sqrt3}{\varepsilon}\mathcal L Y_{f,N},\qquad
  Y_{f,N+1}=f-\frac{\sqrt3}{\varepsilon}M^*\mathcal L MX_{f,N}.
\end{equation}
The time integrals in \eqref{eq:hardy-time-operators} are
bounded for uniform convergence on the common support
interval, and \(B-I\) requires one \(v\)-derivative.
To control \(MX_{f,N}\) with this derivative, use the
backward-shift formula
\begin{equation}\label{eq:hardy-backward-shift}
  (S^*F)(v)=\int_0^1\partial_v F(\theta v)\,d\theta.
\end{equation}
Indeed, \eqref{eq:hardy-norm} and
\eqref{eq:hardy-mode-operators} give
\((S^*F)(v)=(F(v)-F(0))/v\) for \(v\ne0\), which equals
\eqref{eq:hardy-backward-shift}. Thus, uniform convergence of
\(X_{f,N}\) with two \(v\)-derivatives gives uniform convergence
of \(MX_{f,N}\) with one \(v\)-derivative. Since \(M^*\) is
multiplication by \(1+v\), we may pass to the limit in both
identities of \eqref{eq:hardy-partial-sums}, obtaining
\eqref{eq:hardy-wall}.

By \eqref{eq:hardy-time-operators}, each term vanishes for
\(t>T\). The same convergence estimates apply on any larger
interval, so the sums are smooth across \(t=T\).
The smoothness and support statement for \(S_\varepsilon f\)
then follow from \eqref{eq:wall-transfer}.
\end{proof}

The iteration in \eqref{definingseriesforYf} constructs the transfer operator 
\(S_\varepsilon\). To analyze its action on Gaussian mixtures, we
rewrite relation \eqref{eq:hardy-wall} as a system on the half-line \(\{y\geq 0\}\).
We pass from the disk to the right half-plane by a Cayley
transform, and then to \(L^2(0,\infty)\) by the Laplace
transform. 

For \(\varepsilon>0\), let
\(U_\varepsilon\colon H^2(\mathbb D)\to L^2(0,\infty)\) be characterized by
\begin{equation}\label{eq:wall-laplace}
  \widehat{U_\varepsilon F}(\zeta)
  =\frac{1}{\zeta+\varepsilon}
    F\!\left(\frac{\varepsilon-\zeta}{\varepsilon+\zeta}\right),
  \qquad \Re\zeta>0,
\end{equation}
where \(\widehat g(\zeta)=\int_0^\infty e^{-\zeta y}g(y)\,dy\).
The unitary correspondences in
\cite[(2.1) and (2.3)]{GallardoPartingtonRossCesaro} give
\begin{equation}\label{eq:wall-laplace-norm}
  \|U_\varepsilon F\|_{L^2(0,\infty)}
  =(2\varepsilon)^{-1/2}\|F\|_{H^2(\mathbb D)},
  \qquad F\in H^2(\mathbb D).
\end{equation}

\begin{lemma}\label{lem:wall-system}
Let \(\varepsilon>0\) and \(f\in C_c^\infty(0,\infty)\).
Let \(X_f,Y_f\) be the sums in \eqref{definingseriesforYf}, and set
\[
  W=\begin{pmatrix}W_1\\W_2\end{pmatrix}
   =\begin{pmatrix}U_\varepsilon Y_f\\U_\varepsilon MX_f\end{pmatrix},
\]
where \(U_\varepsilon\) acts at each fixed \(t\).
For every \(t\ge0\),
\[
  W(t,\cdot)\in H^1(0,\infty;\mathbb C^2),
  \qquad
  y\partial_yW(t,\cdot)\in L^2(0,\infty;\mathbb C^2).
\]
With
\[
  K=\begin{pmatrix}0&1\\1&0\end{pmatrix},
  \qquad
  \sigma_z=\begin{pmatrix}1&0\\0&-1\end{pmatrix},
\]
the system
\begin{equation}\label{eq:ivp}
  \partial_yW+4\sqrt3\,K\mathcal J(y\partial_yW)
  =-\varepsilon\sigma_z W-3\sqrt3\,K\mathcal G W
\end{equation}
holds in \(L^2(0,\infty;\mathbb C^2)\) for every \(t\ge0\). The \(H^1\) traces at \(y=0\) satisfy
\begin{equation}\label{eq:wall-traces}
  W_1(t,0)=f(t),\qquad W_2(t,0)=(S_\varepsilon f)(t).
\end{equation}
\end{lemma}

\begin{proof}
By \eqref{eq:wall-laplace}, \(U_\varepsilon(1)=e^{-\varepsilon y}\).
The second equation in \eqref{eq:hardy-wall} therefore gives
\begin{equation}\label{eq:wall-components}
  W_1(t,y)=f(t)e^{-\varepsilon y}
     -\frac{\sqrt3}{\varepsilon}
       (U_\varepsilon M^*\mathcal L MX_f)(t,y),
  \qquad
  W_2=U_\varepsilon MX_f.
\end{equation}
To compute the traces and the \(y\)-derivatives of the two
components in \eqref{eq:wall-components}, we prove that
\(U_\varepsilon M^*F,U_\varepsilon MF\in H^1(0,\infty)\) for every
\(F\in H^2(\mathbb D)\), with
\begin{equation}\label{eq:wall-shift-identities}
\begin{aligned}
  (\partial_y+\varepsilon)U_\varepsilon M^*F
    &=2\varepsilon U_\varepsilon F,
  & (U_\varepsilon M^*F)(0)&=0,\\
  (\partial_y-\varepsilon)U_\varepsilon MF
    &=-2\varepsilon U_\varepsilon F,
  & (U_\varepsilon MF)(0)&=F(0).
\end{aligned}
\end{equation}

For the traces in \eqref{eq:wall-shift-identities}, we first take
\(F\) to be a polynomial. The ordinary Laguerre polynomials
\(L_j(x)=\sum_{k=0}^j\binom{j}{k}(-x)^k/k!\) satisfy
\[
  \bigl(U_\varepsilon(v^j)\bigr)(y)
  =(-1)^j e^{-\varepsilon y}L_j(2\varepsilon y),
  \qquad j\ge0,
\]
by \eqref{eq:wall-laplace} and
\cite[(18.5.12) and (18.17.34), with \(\alpha=0\)]{NISTDLMF}.
Since \(L_j(0)=1\), it follows that
\((U_\varepsilon F)(0)=F(-1)\) for polynomial \(F\).
The identities
\[
  (M^*F)(v)=(1+v)F(v),\qquad
  v(MF)(v)=(1+v)F(v)-F(0)
\]
give \((M^*F)(-1)=0\) and \((MF)(-1)=F(0)\).
This proves the trace formulas in \eqref{eq:wall-shift-identities}
for polynomials.

For the derivative formulas in \eqref{eq:wall-shift-identities},
put \(v=(\varepsilon-\zeta)/(\varepsilon+\zeta)\).
Using \(\widehat{\partial_y g}(\zeta)=\zeta\widehat g(\zeta)-g(0)\),
the polynomial traces above, and \eqref{eq:wall-laplace}, we obtain
\[
\begin{aligned}
  \widehat{(\partial_y+\varepsilon)U_\varepsilon M^*F}(\zeta)
  &=(M^*F)(v)
   =(1+v)F(v)
   =2\varepsilon\,\widehat{U_\varepsilon F}(\zeta),\\
  \widehat{(\partial_y-\varepsilon)U_\varepsilon MF}(\zeta)
  &=-v(MF)(v)-F(0)
   =-(1+v)F(v)
   =-2\varepsilon\,\widehat{U_\varepsilon F}(\zeta).
\end{aligned}
\]
Injectivity of the Laplace transform proves the derivative formulas
for polynomials. These formulas, \eqref{eq:wall-laplace-norm}, and
the boundedness of \(M,M^*\) on \(H^2(\mathbb D)\) bound
\(U_\varepsilon M^*F\) and \(U_\varepsilon MF\) in \(H^1(0,\infty)\)
by a constant times \(\|F\|_{H^2(\mathbb D)}\).
The polynomial approximation in \(H^2(\mathbb D)\) and the continuity of
the \(H^1\) trace now give \eqref{eq:wall-shift-identities} for
all \(F\in H^2(\mathbb D)\).

Applying \eqref{eq:wall-shift-identities} to
\eqref{eq:wall-components} gives \(W(t,\cdot)\in H^1(0,\infty;\mathbb C^2)\)
and \eqref{eq:wall-traces}, since \(X_f(t,0)=(S_\varepsilon f)(t)\).
The derivative formulas in \eqref{eq:wall-shift-identities},
together with the first equation in \eqref{eq:hardy-wall}, give
\begin{equation}\label{eq:wall-component-derivatives}
\begin{aligned}
  (\partial_y+\varepsilon)W_1
    &=-2\sqrt3\,U_\varepsilon\mathcal L MX_f,\\
  (\partial_y-\varepsilon)W_2
    &=-2\sqrt3\,U_\varepsilon\mathcal L Y_f.
\end{aligned}
\end{equation}

To express the right-hand sides of
\eqref{eq:wall-component-derivatives} in terms of \(W\), we use
\(\mathcal L=\tfrac32\mathcal G+(B-I)\mathcal J\).
The operators \(\mathcal G,\mathcal J\) act in \(t\) and commute
with \(U_\varepsilon\). For the factor \(B-I\), we need the identity
\begin{equation}\label{eq:wall-B-identity}
  U_\varepsilon(B-I)F=2y\partial_yU_\varepsilon F.
\end{equation}
For the polynomial \(F\), the Laguerre formula above shows that
\(U_\varepsilon F\) is \(e^{-\varepsilon y}\) times a polynomial in \(y\).
Integration by parts in \(y\) and differentiation in \(\zeta\)
then give
\[
\begin{aligned}
  \widehat{2y\partial_yU_\varepsilon F}(\zeta)
  &=-2\partial_\zeta
      \left(\frac{\zeta F(v)}{\zeta+\varepsilon}\right)\\
  &=\frac{(1-v^2)F'(v)-(1+v)F(v)}{\zeta+\varepsilon}
   =\widehat{U_\varepsilon(B-I)F}(\zeta).
\end{aligned}
\]
This proves \eqref{eq:wall-B-identity} for the polynomial \(F\).

For \(F=Y_f\) and \(F=MX_f\), let \(F_N\) be the corresponding
polynomial approximants from Lemma~\ref{lem:hardy-iteration}.
In the case \(F=MX_f\), apply \(M\) to the partial sums for \(X_f\).
The convergence of those sums with two \(v\)-derivatives and
\[
  (S^*F)(v)=\int_0^1 F'(\theta v)\,d\theta
\]
give convergence of the approximants to \(MX_f\) with one
\(v\)-derivative. Thus, in both cases, \(F_N\to F\) and
\((B-I)F_N\to(B-I)F\) in \(H^2(\mathbb D)\), uniformly on their
common support interval in \(t\). By \eqref{eq:wall-laplace-norm},
we can pass to the limit in \eqref{eq:wall-B-identity} in
distributions in \(y\). The right-hand side of
\[
  2y\partial_yU_\varepsilon F=U_\varepsilon(B-I)F
\]
is continuous in \(t\) with values in \(L^2(0,\infty)\) and has
bounded support in \(t\). In particular,
\(y\partial_yW(t,\cdot)\in L^2(0,\infty;\mathbb C^2)\).

Using \eqref{eq:wall-B-identity} under the time integral gives
\begin{equation}\label{eq:wall-L-identity}
  U_\varepsilon\mathcal L F
  =\tfrac32\mathcal G U_\varepsilon F
    +2\mathcal J(y\partial_yU_\varepsilon F),
  \qquad F\in\{Y_f,MX_f\}.
\end{equation}
The integrals in \eqref{eq:wall-L-identity} are Bochner integrals
in \(L^2(0,\infty)\). Substituting \eqref{eq:wall-L-identity} into
\eqref{eq:wall-component-derivatives} gives \eqref{eq:ivp}.
\end{proof}

\subsection{Comparison with the lattice traces}

The half-line system \eqref{eq:ivp} provides the starting point
for the Gaussian scale analysis below. The lattice trace comparison
leads to a norm on functions of \(t\).
Let \(\mathcal H\) be the completion of \(C_c^\infty(0,\infty)\)
in the norm
\begin{equation}\label{eq:time-metric}
  \|f\|_{\mathcal H}^2
  =
  \int_0^\infty\!\!\int_0^\infty
  \overline{f(t)}f(s)
  \left(|t-s|^{-2/3}+(t+s)^{-2/3}\right)\,ds\,dt .
\end{equation}
By the Riesz potential formula \cite[Chapter~V, Section~1]{Stein},
this is a positive constant times
\(\|f_{\mathrm{ev}}\|_{\dot H^{-1/6}(\mathbb R)}^2\), where
\(f_{\mathrm{ev}}(t)=f(|t|)\). On each bounded support interval
\([0,T]\), the Schur test gives
\[
  \|f\|_{\mathcal H}\le C T^{1/6}\|f\|_{L^2(0,T)}.
\]
By a density argument, this estimate applies to all \(L^2(0,T)\) functions
extended by zero. In particular, \(S_\varepsilon f\in\mathcal H\)
for every \(f\in C_c^\infty(0,\infty)\). The next proposition
relates the sign of \(\|S_1f\|^2_{\mathcal H}-\|f\|^2_{\mathcal H}\)
to the index of the lattice problem.

\begin{proposition}\label{prop:corner}
Suppose $E\subset C_c^\infty(0,\infty)$ is finite-dimensional and
\[
 \|S_1 f\|_{\mathcal H}^2>\|f\|_{\mathcal H}^2 ,
 \qquad  f\in E\setminus\{0\} .
\]
Then $\Delta(\alpha)\ge\dim E$ for all sufficiently large $\alpha$.
\end{proposition}

The proof of Proposition~\ref{prop:corner} is given in
Appendix~\ref{app:corner}.

\section{Gaussian representations and localized expansions}
\label{sec:analytic}

In this section, we first compute $S_\varepsilon b_Z$ for a Gaussian
\begin{equation}\label{gaussianofwidthZ}
    b_Z(t)=Z^{-1/2}e^{-t^2/(2Z)}
\end{equation}
of width \(Z>0\), with \(Z/\varepsilon\) small. The half-line system
\eqref{eq:ivp} continues the atom and the density near the input
width to the regime of large \(Z/\varepsilon\). We set
\begin{equation}
    c=3\sqrt3, \qquad d=2c/3=2\sqrt3.
\end{equation}

\subsection{The Gaussian response}

\begin{lemma}\label{lem:analytic-weak}
There are universal constants \(0<r_*<c<R_*\), \(0<\lambda_*<1\), and
\(0<\delta_0\le R_*^{-1}\) with the following properties.

\smallskip
\noindent\textup{(i) Gaussian response for narrow width.}
For real \(\nu>\delta_0^{-1}\), set
\[
  r(\nu)=\frac{c}{\nu+\sqrt{\nu^2+c^2}}.
\]
There is a function \(H\) on \((\delta_0^{-1},\infty)\times[0,1]\)
such that \(H(\nu,\cdot)\in C([0,1])\) for each such \(\nu\).
Let \(\varepsilon,Z>0\) satisfy \(Z/\varepsilon<\delta_0\) and put
\(\nu=\varepsilon/Z\). For every sequence
\(\chi_j\in C_c^\infty(0,\infty)\) satisfying \(0\le\chi_j\le1\)
and \(\chi_j(t)\to1\) for every \(t>0\), we have
\begin{equation}\label{eq:analytic-scalegraph}
  S_\varepsilon(\chi_j b_Z)
  \longrightarrow
  r(\nu)b_Z+\int_0^1 H(\nu,\lambda)b_{\lambda Z}\,d\lambda
  \qquad\text{in }\mathcal H .
\end{equation}

\smallskip
\noindent\textup{(ii) Holomorphic continuation of the coefficients.}
Define
\[
\begin{aligned}
  \Omega_0
    &=\{\nu\in\mathbb C:|\nu|<r_*\},
  &\Omega_{\mathrm{sec}}
    &=\{\nu\in\mathbb C:\Re\nu>0,\ |\arg\nu|<\pi/3\},\\
  \Omega_\infty
    &=\{\nu\in\mathbb C:\Re\nu>0,\ |\nu|>R_*\},
  &\Omega
    &=\Omega_0\cup\Omega_{\mathrm{sec}}\cup\Omega_\infty .
\end{aligned}
\]
Let \(m\) be the holomorphic square root of \(\nu^2+c^2\) on
\(\Omega\) with \(m(0)=c\). The function \(r\) in \textup{(i)}
extends to a bounded holomorphic function on \(\Omega\) given by
\[
  r(\nu)=\frac{c}{\nu+m(\nu)}.
\]
The function \(H\) in \textup{(i)} extends to a single function on
\[
  \bigl(\Omega\times[\lambda_*,1]\bigr)
  \cup
  \bigl(\Omega_\infty\times[0,1]\bigr).
\]
The two maps
\[
\begin{aligned}
  \Omega &\longrightarrow C([\lambda_*,1]),
  &\quad \nu &\longmapsto H(\nu,\cdot)\big|_{[\lambda_*,1]},\\
  \Omega_\infty &\longrightarrow C([0,1]),
  &\quad \nu &\longmapsto H(\nu,\cdot)
\end{aligned}
\]
are bounded and holomorphic with respect to the supremum norms
on their target spaces.
\end{lemma}

\begin{proof}
\emph{Convergence on narrow Gaussians.}\ 
Expand the words in the Hardy iteration as in
Lemma~\ref{lem:hardy-iteration}. In a word with \(l\ge1\) occurrences
of \(\mathcal L\), let \(j\) count the occurrences of
\((B-I)\mathcal J\). The time kernel, with a final integration variable
\(s\ge t\), is bounded by
\[
   \frac{s^{l-j}(s-t)^{l+j-1}}{(l+j-1)!}.
\]
Indeed, \(l+j-1\) intermediate variables lie in the ordered simplex
between \(t\) and \(s\), and each factor from \(\mathcal G\) is at most \(s\).
The Hardy-operator and \(\varepsilon\) factors are bounded by
\(C^l l^j\varepsilon^{-l}\). For a cutoff of \(b_Z\), use
\(e^{-s^2/(2Z)}\le e^{-t^2/(4Z)}e^{-s^2/(4Z)}\) and
\(s^{l-j}(s-t)^{l+j-1}\le s^{2l-1}\). The resulting word is bounded in
Hardy norm by
\[
  C Z^{-1/2} e^{-t^2/(4Z)}
       (CZ/\varepsilon)^l\frac{l^j(l-1)!}{(l+j-1)!}.
\]
The last quotient is at most \(1\). Summing over the placements of
the \(j\) factors only changes \(C\). Thus, for \(Z/\varepsilon\) small, the
cutoff series converge to the uncut series in both \(L^1(dt)\) and
\(L^2(dt)\) with Hardy values. The same argument applies with any
fixed number of additional Hardy derivatives, which cost only
powers of \(l\). In particular, the evaluation at \(v=0\) gives convergence
in \(\mathcal H\). In fact, applying the Riesz potential formula
\cite[Chapter~V, Section~1]{Stein} to the even extension in
\eqref{eq:time-metric} gives
\begin{equation}\label{eq:analytic-cosine-norm}
  \|f\|_{\mathcal H}^2\asymp
       \int_0^\infty |\mathcal C f(\xi)|^2\xi^{-1/3}\,d\xi,
       \qquad
       (\mathcal C f)(\xi)=\int_0^\infty f(t)\cos(\xi t)\,dt .
\end{equation}
Splitting the integral at \(\xi=1\) and using Plancherel on
\((1,\infty)\) bounds it by \(C(\|f\|_1^2+\|f\|_2^2)\).

\medskip
\noindent\emph{Scale equations and the stable solution.}\ 
The time operators in \eqref{eq:hardy-time-operators} act on
Gaussians by
\begin{equation}\label{eq:analytic-gaussian-time-operators}
  \mathcal G b_Z=Zb_Z,\qquad
  \mathcal J b_Z=\frac12\int_0^Z b_z\,dz .
\end{equation}
The first identity follows by integrating the Gaussian directly.
For the second, the Gaussian cosine transform and integration in
\(\mathcal J\) give
\[
  (\mathcal C b_z)(\xi)=\sqrt{\pi/2}\,e^{-z\xi^2/2},\qquad
  \bigl(\mathcal C(\mathcal J f)\bigr)(\xi)=
    \frac{(\mathcal C f)(0)-(\mathcal C f)(\xi)}{\xi^2}
    \quad(\xi\ne0).
\]
Applying these formulas to both sides of the second identity in
\eqref{eq:analytic-gaussian-time-operators} gives equal cosine
transforms. On measures supported at positive widths at most \(Z\),
\eqref{eq:analytic-gaussian-time-operators} represents \(\mathcal G\)
by multiplication by the width and \(\mathcal J\) by half the right
primitive, which includes the top atom. The kernel \eqref{eq:time-metric} gives
\(\|b_z\|_{\mathcal H}=z^{-1/6}\|b_1\|_{\mathcal H}\), so the Gaussian
superposition is bounded on the measure space with norm
\(\int_0^Z z^{-1/6}|d\eta(z)|\).

The \(j\)-fold right primitive has norm at most
\(\Gamma(5/6)Z^j/\Gamma(j+5/6)\) in this space, by integrating
\(z^{-1/6}(u-z)^{j-1}/(j-1)!\) for \(0<z<u\). Interleaving width
multiplications costs at most \(Z\) per factor. Since
\(l^j/\Gamma(j+5/6)\le C^l\) for \(0\le j\le l\), the scale series
converges for \(Z/\varepsilon\) small. Its terms with no primitive are
supported at \(Z\), and the remaining terms have polynomial
densities. On a fixed relative complex disk about \(Z\) containing
\([0,Z]\), the density of a term with \(j\ge1\) primitives, applied
to the top atom, has bound \((CZ)^{j-1}/(j-1)!\) before the width
multiplications are included. This follows by integrating along
the segment from \(z\) to \(Z\), on which each width multiplier costs
at most \(CZ\). The resulting densities thus converge with values
in \(H^2(\mathbb D)\), locally holomorphically in the width. They also
converge after the fixed Hardy derivatives needed in the identities
for \(U_\varepsilon\).

Apply the identities in the proof of Lemma~\ref{lem:wall-system}
to the Hardy-valued scale series. Its bounds justify the time
operators and the passage from finite words to the series. In
the scale measure, the calculation of \eqref{eq:ivp} uses width
multiplication in place of \(\mathcal G\) and half the right
primitive in place of \(\mathcal J\). It gives the unnormalized
equation
\begin{equation}
\label{eq:analytic-scale-system}
 \partial_y W(dz,y)
 +d\,yK\left(\int_{[z,Z]}\partial_y W(dz',y)\right)dz
 =(-\varepsilon\sigma_z-czK)W(dz,y).
\end{equation}
The first wall trace is \(\delta_Z\). Push the measure forward to
\(\lambda=z/Z\) and change the normal coordinate from \(y\) to \(Zy\),
denoting the new coordinate again by \(y\). The normalized equation is
\begin{equation}
\label{eq:analytic-normalized-scale-system}
 \partial_y W(d\lambda,y)
 +d\,yK\left(\int_{[\lambda,1]}\partial_y W(d\lambda',y)\right)d\lambda
 =(-\nu\sigma_z-c\lambda K)W(d\lambda,y).
\end{equation}
Here \(\nu=\varepsilon/Z\) and the first wall trace is \(\delta_1\).
The \(L^2(dy)\) bound for \(U_\varepsilon\) and the \(H^1(dy)\) bounds for
\(U_\varepsilon M\) and \(U_\varepsilon M^*\) give \(L^2(dy)\) for the atom and
each width Taylor coefficient of the density, with traces as in
Lemma~\ref{lem:wall-system}.

At \(\lambda=1\), the matrix \(-\nu\sigma_z-cK\) has eigenvectors
\(e_+=(1,r(\nu))^\top\) and \(e_-=(-r(\nu),1)^\top\), with
eigenvalues \(-m(\nu)\) and \(m(\nu)\), respectively. Since
\(\Re m(\nu)>0\), the square-integrable atom with first wall
trace \(1\) is
\[
  a_\nu(y)=e^{-m(\nu)y}e_+.
\]
For positive real \(\nu\) in the Gaussian convergence regime,
write the width density near \(\lambda=1\) as
\(\sum_{j\ge0}(1-\lambda)^j w_{\nu,j}(y)\). Comparing powers of
\(1-\lambda\) in \eqref{eq:analytic-normalized-scale-system} gives
\begin{equation}\label{eq:analytic-density-coefficients}
\begin{aligned}
  w_{\nu,0}'&=(-\nu\sigma_z-cK)w_{\nu,0}-d\,yK a_\nu',\\
  w_{\nu,j}'&=(-\nu\sigma_z-cK)w_{\nu,j}
       +cK w_{\nu,j-1}-\frac{d\,y}{j}K w_{\nu,j-1}',
       && j\ge1,\\
  \bigl(w_{\nu,j}(0)\bigr)_1&=0, && j\ge0.
\end{aligned}
\end{equation}
The right primitive contributes \(a_\nu'\) at order zero and
\(w_{\nu,j-1}'/j\) at order \(j\ge1\). The boundary condition
follows because the first wall trace consists of the atom alone.

We use \eqref{eq:analytic-density-coefficients} to construct the
continuation in \(\nu\). Set \(\tau=m(\nu)y\) and write
\begin{equation}\label{eq:analytic-density-polynomial-form}
  w_{\nu,j}(y)=e^{-m(\nu)y}
  \bigl(p_{j,+}(\tau)e_+ +p_{j,-}(\tau)e_-\bigr).
\end{equation}
After division by \(m(\nu)\), the operators acting on
\(p_{j,+}\) and \(p_{j,-}\) are \(\partial_\tau\) and
\(\partial_\tau-2\), respectively.
The inhomogeneous terms before that division, with \(K\) expressed
in this basis, are
\begin{equation}\label{eq:analytic-polynomial-sources}
    d\tau K\binom{1}{0}\quad (j=0),\qquad
    cKp_{j-1}-\frac{d\tau}{j}K(\partial_\tau-1)p_{j-1}
             \quad (j\ge1).
\end{equation}
The polynomial solution of the second equation is selected by
\(L^2(dy)\), which excludes the growing homogeneous term. The
integration constant in the first equation is fixed by
\((p_j(0))_+=r(p_j(0))_-\), the zero first wall trace condition in
physical coordinates. In particular, the polynomial solutions
coincide with the Hardy coefficients when \(Z/\varepsilon\) is small.

\medskip
\noindent\emph{Holomorphic continuation.}\ 
The principal square root of \(\nu^2+c^2\) on the open right half-plane
extends across the disk \(\Omega_0\) when \(r_*<c\). On \(\Omega\) it has
\(|m|\gtrsim 1+|\nu|\). The eigenbasis and its inverse are uniformly
bounded there, using \(1+r^2=2m/(m+\nu)\) and \(r=c/(m+\nu)\).
For a fixed \(R>1\) use the polynomial coefficient norm
\(\|\sum a_\ell \tau^\ell\|_R=\sum|a_\ell|\ell!R^\ell\).
The derivative, the primitive with zero constant, and the
polynomial inverse of \(\partial_\tau-2\) are bounded in this norm.
The last inverse is \(-\frac12\sum_{n\ge0}(\partial_\tau/2)^n\),
which terminates on each polynomial. Since \(\deg p_j\le 2j+2\),
multiplying by \(\tau\) in the recursion costs \(O_R(j+1)\).
The factor \(1/j\) in \eqref{eq:analytic-polynomial-sources}
cancels this degree loss. Including trace normalization,
whose coefficients are uniformly bounded in \(\nu\), gives
\begin{equation}\label{eq:analytic-density-majorant}
     \|p_j\|_R\le (C/|m|)^{j+1}.
\end{equation}
The coefficients are holomorphic in \(\nu\), because all
recursions are algebraic in the holomorphic parameters. Therefore, their
second wall components sum uniformly for \(\lambda\)
sufficiently close to \(1\) on \(\Omega\), and for the full interval
\([0,1]\) on \(\Omega_\infty\) after increasing \(R_*\). On the stated parameter and width domains, we define
\begin{equation}\label{eq:analytic-density-trace}
  H(\nu,\lambda)
  =\sum_{j=0}^{\infty}(1-\lambda)^j
       \bigl(w_{\nu,j}(0)\bigr)_2 .
\end{equation}
The uniform convergence furnished by
\eqref{eq:analytic-density-majorant} gives the bounded holomorphic
maps asserted in the lemma.

Near \(\nu=0\), we shrink \(r_*\) so that \(\Re m>0\) and
\(|m|/\Re m<R\). The bound
\[
 \|e^{-my}(my)^\ell\|_{L^2(dy)}
   \le (2\Re m)^{-1/2}\,\ell!(|m|/\Re m)^\ell
\]
and \eqref{eq:analytic-density-majorant} give convergence in
\(L^2(dy)\) of the density series there. Termwise \(y\) differentiation on a smaller common width interval
is justified by the same estimates with polynomial factors in
\(j\). Thus, on \(\Omega_0\), \eqref{eq:analytic-density-trace} is the
second wall trace of the continued square-integrable solution. For real \(\nu>\delta_0^{-1}\), the density obtained from the
Hardy series and the density defined by
\eqref{eq:analytic-density-trace} have the same Taylor
coefficients at \(\lambda=1\), by the uniqueness in
\eqref{eq:analytic-density-coefficients}. Analyticity in
\(\lambda\) then gives equality on \([0,1]\). The atom and the density therefore give exactly
\eqref{eq:analytic-scalegraph}. Its integral converges in
\(\mathcal H\) since \(\lambda^{-1/6}\) is integrable at zero.
\end{proof}

Let \(I=[Z_-,Z_+]\), where \(0<Z_-<Z_+\) and
\(Z_-/Z_+>\lambda_*\). Denote by \(\mathcal M(I)\) the space of
finite complex Borel measures on \(I\), equipped with the total
variation norm. For \(\varepsilon\in\mathbb C\) with
\(|\varepsilon|<r_*Z_-\), define the local scale transfer operator
\(\mathcal T_\varepsilon\colon\mathcal M(I)\to\mathcal M(I)\)
using the functions \(r\) and \(H\) from
Lemma~\ref{lem:analytic-weak}. For each \(\eta\in\mathcal M(I)\)
and each Borel set \(E\subset I\), we set
\begin{equation}\label{eq:analytic-local-scale-transfer}
  (\mathcal T_\varepsilon\eta)(E)= \int_E r(\varepsilon/z)\,d\eta(z)  + 
  \int_E \left(\int_{[z,Z_+]}\frac{H(\varepsilon/Z,z/Z)}{Z}\,d\eta(Z)\right)dz .
\end{equation}
For \(Z_-\le z\le Z\le Z_+\), we have
\(\varepsilon/z,\varepsilon/Z\in\Omega_0\) and
\(z/Z\in[\lambda_*,1]\). The bounds in
Lemma~\ref{lem:analytic-weak} and \(Z\ge Z_->0\) therefore make
\(\mathcal T_\varepsilon\) a bounded linear operator on
\(\mathcal M(I)\).
The map \(\varepsilon\mapsto\mathcal T_\varepsilon\) is holomorphic
for \(|\varepsilon|<r_*Z_-\) in the operator norm on
\(\mathcal B(\mathcal M(I))\). Indeed, Lemma~\ref{lem:analytic-weak}
gives Taylor expansions in \(\varepsilon\) for \(r(\varepsilon/z)\)
and \(H(\varepsilon/Z,z/Z)\) that converge locally uniformly in
\(\varepsilon\), uniformly for \(Z_-\le z\le Z\le Z_+\).
In \eqref{eq:analytic-local-scale-transfer}, the operator norm of
the multiplication term is bounded by the supremum norm of its
coefficient, and that of the integral term is bounded by
\((Z_+-Z_-)/Z_-\) times the supremum norm of \(H(\varepsilon/Z,z/Z)\)
on the same triangle. The Taylor expansions therefore converge in
operator norm after substitution into
\eqref{eq:analytic-local-scale-transfer}.

For a scale field \(W\) supported in \((0,Z_+]\) in the width
variable, the right primitive in \eqref{eq:analytic-scale-system}
at \(z\in I\) depends only on the restriction of \(\partial_y W\)
to \([z,Z_+]\subset I\). The width multiplier \(cz\) also commutes
with restriction to \(I\). Thus, the restricted field satisfies
\eqref{eq:analytic-scale-system} on \(I\).

At \(\varepsilon=0\), we have \(r(0)=1\) and
\(a_0(y)=e^{-cy}(1,1)^\top\) in the normalized scale equation.
The vectors \((1,1)^\top\) and \((1,-1)^\top\) are eigenvectors
of \(-cK\) with eigenvalues \(-c\) and \(c\), respectively.
By \eqref{eq:analytic-density-coefficients}, the
\((1,-1)^\top\) component of \(w_{0,0}\) satisfies the homogeneous
equation \(g'=cg\), since the forcing is proportional to
\((1,1)^\top\). Its \(L^2(dy)\) condition implies \(g=0\).
Inductively, if \(w_{0,j-1}\) takes values in
\(\operatorname{span}\{(1,1)^\top\}\), then the forcing for
\(w_{0,j}\) takes values in the same subspace. The same
\(L^2(dy)\) argument therefore eliminates its
\((1,-1)^\top\) component. Hence the two components of \(w_{0,j}\)
coincide for every \(j\ge0\). Since \((w_{0,j}(0))_1=0\),
we also have \((w_{0,j}(0))_2=0\) for every \(j\ge0\).
Equation \eqref{eq:analytic-density-trace} now gives
\(H(0,\lambda)=0\) for \(\lambda\in[\lambda_*,1]\).
Substituting \(r(0)=1\) and \(H(0,\lambda)=0\) into
\eqref{eq:analytic-local-scale-transfer} yields
\(\mathcal T_0=\mathrm{Id}_{\mathcal M(I)}\).

\begin{lemma}\label{lem:analytic-reciprocity}
There exists \(\varepsilon_0>0\) such that, for every
\(\varepsilon\in\mathbb C\) with \(|\varepsilon|<\varepsilon_0\),
\begin{equation}\label{eq:analytic-reciprocity}
  \mathcal T_0=\mathrm{Id}_{\mathcal M(I)},\qquad
  \mathcal T_{-\varepsilon}\mathcal T_\varepsilon
    =\mathcal T_\varepsilon\mathcal T_{-\varepsilon}
    =\mathrm{Id}_{\mathcal M(I)}.
\end{equation}
\end{lemma}

\begin{proof}
The identity for \(\mathcal T_0\) follows from \(r(0)=1\) and
\(H(0,\lambda)=0\) in \eqref{eq:analytic-local-scale-transfer}.
We take \(|\varepsilon|\) sufficiently small so that
\(s\,m(\pm\varepsilon/s)\) lies in a fixed narrow sector about
the positive real axis for every \(s\in I\). This choice is
uniform because \(Z_->0\).

Fix \(Z\in(Z_-,Z_+]\) and choose \(\delta>0\) sufficiently small
that \(J=[Z-\delta,Z]\subset I\). For \(s\in J\), let
\(W_{\varepsilon,s}\) be the solution of
\eqref{eq:analytic-scale-system} on \(J\) with the first wall trace
\(\delta_s\), obtained from \eqref{eq:analytic-density-coefficients}.
In the physical width variable \(z\), it has the form
\begin{equation}\label{eq:analytic-local-atom-field}
\begin{aligned}
  W_{\varepsilon,s}(dz,y)
    &=A_\varepsilon(s;y)\delta_s(dz)
      +\mathbf 1_{\{z<s\}}F_\varepsilon(z,s;y)\,dz,\\
  A_\varepsilon(s;y)&=a_{\varepsilon/s}(sy),\\
  F_\varepsilon(z,s;y)
    &=\frac1s\sum_{j=0}^\infty
      (1-z/s)^j w_{\varepsilon/s,j}(sy).
\end{aligned}
\end{equation}
The factor \(1/s\) is the Jacobian of \(\lambda=z/s\).
The upper limit in the right primitive of
\eqref{eq:analytic-scale-system} can be taken to be \(Z\) for
all \(s\in J\), since \eqref{eq:analytic-local-atom-field} is
supported in \(z\le s\). Set
\[
  k_\varepsilon(z,s)=\frac1s H(\varepsilon/s,z/s).
\]
By \eqref{eq:analytic-density-trace}, the wall trace of
\eqref{eq:analytic-local-atom-field} is
\begin{equation}\label{eq:analytic-local-atom-traces}
  W_{\varepsilon,s}(\cdot,0)
  =\begin{pmatrix}
     \delta_s\\
     r(\varepsilon/s)\delta_s+
       \mathbf 1_{\{z<s\}}k_\varepsilon(z,s)\,dz
    \end{pmatrix}
  =\begin{pmatrix}
     \delta_s\\
     (\mathcal T_\varepsilon\delta_s)|_J
    \end{pmatrix}.
\end{equation}

Since \(K^2=\mathrm{Id}_{\mathbb C^2}\) and
\(K\sigma_zK=-\sigma_z\), multiplication by \(K\) sends
\eqref{eq:analytic-scale-system} at \(\varepsilon\) to the
same equation at \(-\varepsilon\). Thus
\(KW_{\varepsilon,Z}\) solves the equation at \(-\varepsilon\)
and, by \eqref{eq:analytic-local-atom-traces}, has first trace
\((\mathcal T_\varepsilon\delta_Z)|_J\) and second trace
\(\delta_Z\). Superposing solutions at \(-\varepsilon\) against
that first trace gives the field defined by
\begin{equation}\label{eq:analytic-reversed-field}
\begin{aligned}
  \widetilde W(E,y)
    &=r(\varepsilon/Z)W_{-\varepsilon,Z}(E,y)\\
    &\quad+\int_J k_\varepsilon(s,Z)
         W_{-\varepsilon,s}(E,y)\,ds,
    \qquad E\subset J\ \text{Borel}.
\end{aligned}
\end{equation}
Substituting \eqref{eq:analytic-local-atom-field} into
\eqref{eq:analytic-reversed-field} gives the atom
\(r(\varepsilon/Z)A_{-\varepsilon}(Z;y)\delta_Z\) and the density
\begin{equation}\label{eq:analytic-reversed-density}
\begin{aligned}
  &r(\varepsilon/Z)F_{-\varepsilon}(z,Z;y)
   + k_\varepsilon(z,Z) A_{-\varepsilon}(z;y)\\
  &\qquad
   +\int_z^Z k_\varepsilon(s,Z)F_{-\varepsilon}(z,s;y)\,ds .
\end{aligned}
\end{equation}
The second term comes from integrating the atom
\(A_{-\varepsilon}(s;y)\delta_s\) against
\(k_\varepsilon(s,Z)\,ds\). The third term comes from
integrating the densities supported at widths \(z\le s\).

By \eqref{eq:analytic-density-polynomial-form} and
\eqref{eq:analytic-density-majorant}, the series in
\eqref{eq:analytic-local-atom-field} converges normally in a
complex neighborhood of \((z,s)=(Z,Z)\) with values in
\(H^1(dy)\). The series obtained by applying \(y\partial_y\)
also converges normally with values in \(L^2(dy)\), since
\(y\partial_y\) costs at most a linear factor in \(j+1\) in
the polynomial bound and the rate \(s\,m(\pm\varepsilon/s)\)
stays close to \(cZ>0\). In the integral in
\eqref{eq:analytic-reversed-density}, set
\(s=z+\theta(Z-z)\), \(0\le\theta\le1\). The resulting integral
over the fixed interval \([0,1]\) is holomorphic in \(z\) near
\(Z\) with values in \(H^1(dy)\).

These estimates justify integration of
\eqref{eq:analytic-scale-system} under the integral in
\eqref{eq:analytic-reversed-field}, with Fubini's theorem
for the right primitive. Thus, \(\widetilde W\) also solves the
equation at \(-\varepsilon\). By
\eqref{eq:analytic-local-atom-traces} and
\eqref{eq:analytic-local-scale-transfer}, its first trace is
\((\mathcal T_\varepsilon\delta_Z)|_J\) and its second trace is
\((\mathcal T_{-\varepsilon}\mathcal T_\varepsilon\delta_Z)|_J\).
The second trace calculation uses only widths in \(J\), since
\([z,Z]\subset J\) for every \(z\in J\).

Write the difference of the two fields near \(Z\) as
\[
  \widetilde W-KW_{\varepsilon,Z}
  =b(y)\delta_Z(dz)+\sum_{j=0}^\infty (Z-z)^j u_j(y)\,dz .
\]
The first traces agree, so \(b_1(0)=0\) and
\((u_j(0))_1=0\) for every \(j\ge0\). Substituting into
\eqref{eq:analytic-scale-system} at \(-\varepsilon\) and
comparing the powers of \(Z-z\) gives, with
\(L_Z=\varepsilon\sigma_z-cZK\),
\begin{equation}\label{eq:analytic-reciprocity-difference}
\begin{aligned}
  b'&=L_Z b,\\
  u_0'&=L_Zu_0-dyK b',\\
  u_j'&=L_Zu_j+cK u_{j-1}-\frac{dy}{j}K u_{j-1}',
    && j\ge1 .
\end{aligned}
\end{equation}
This is the recurrence \eqref{eq:analytic-density-coefficients}
in the physical variables, with \(b\) as the atom coefficient.
The factor \(1/j\) comes from
\(\int_z^Z(Z-s)^{j-1}\,ds=(Z-z)^j/j\).

The \(L^2(dy)\) solutions of \(v'=L_Zv\) are multiples of
\(A_{-\varepsilon}(Z;y)\), whose first component at \(y=0\)
is \(1\). Thus, \(b_1(0)=0\) forces \(b=0\). With \(b=0\),
the second equation in \eqref{eq:analytic-reciprocity-difference}
and \((u_0(0))_1=0\) give \(u_0=0\). The third equation gives
\(u_j=0\) inductively. The density series therefore vanishes
near \(Z\). Taking second wall traces gives
\[
  (\mathcal T_{-\varepsilon}\mathcal T_\varepsilon\delta_Z)|_J
  =\delta_Z
\]
after shrinking \(J\) if necessary.

By \eqref{eq:analytic-local-scale-transfer}, the density of
\(\mathcal T_{-\varepsilon}\mathcal T_\varepsilon\delta_Z\) on
\([Z_-,Z]\) is
\begin{equation}\label{eq:analytic-reciprocity-trace-density}
\begin{aligned}
  &r(\varepsilon/Z)k_{-\varepsilon}(z,Z)
   +r(-\varepsilon/z)k_\varepsilon(z,Z)\\
  &\qquad+\int_z^Z k_\varepsilon(s,Z)k_{-\varepsilon}(z,s)\,ds .
\end{aligned}
\end{equation}
By \eqref{eq:analytic-density-majorant}, the trace series
\eqref{eq:analytic-density-trace} converges normally on
\(|1-\lambda|<1-\lambda_*\). For \(Z_-\le z\le s\le Z\),
both \(z/s\) and \(s/Z\) lie in \((\lambda_*,1]\).
Consequently, substituting \(s=z+\theta(Z-z)\) in
\eqref{eq:analytic-reciprocity-trace-density} extends the
density holomorphically to a neighborhood of \([Z_-,Z]\).
It vanishes near \(Z\), so the identity theorem gives its
vanishing throughout \([Z_-,Z]\). We have proved
\(\mathcal T_{-\varepsilon}\mathcal T_\varepsilon\delta_Z=\delta_Z\)
on \(I\). For \(Z=Z_-\), the same identity follows directly
from the atom multiplier, since
\(r(\nu)r(-\nu)=c^2/(m(\nu)^2-\nu^2)=1\).

Finally, \eqref{eq:analytic-local-scale-transfer} and Fubini's
theorem give, for each \(\eta\in\mathcal M(I)\) and Borel set
\(E\subset I\),
\[
  (\mathcal T_{-\varepsilon}\mathcal T_\varepsilon\eta)(E)
  =\int_I
     (\mathcal T_{-\varepsilon}\mathcal T_\varepsilon\delta_Z)(E)
     \,d\eta(Z)
  =\eta(E).
\]
Replacing \(\varepsilon\) by \(-\varepsilon\) gives the
identity in the reverse order.
\end{proof}

Write \(\mathrm{Id}=\mathrm{Id}_{\mathcal M(I)}\).
By \eqref{eq:analytic-reciprocity},
\(\mathrm{Id}+\mathcal T_0=2\mathrm{Id}\), so
\(\mathrm{Id}+\mathcal T_\varepsilon\) is invertible near zero
by operator-norm continuity. For first and second wall traces
\(\eta_1\) and \(\eta_2=\mathcal T_\varepsilon\eta_1\), respectively,
\begin{equation}\label{eq:analytic-cayley-wall-traces}
  \frac{\eta_1-\eta_2}{2}
  =(\mathrm{Id}-\mathcal T_\varepsilon)
   (\mathrm{Id}+\mathcal T_\varepsilon)^{-1}
   \frac{\eta_1+\eta_2}{2}.
\end{equation}
By \eqref{eq:analytic-reciprocity}, the pair
\((\eta_2,\eta_1)\) satisfies the trace relation at
\(-\varepsilon\). Its half-sum equals that of
\((\eta_1,\eta_2)\), while its half-difference is negative.
Hence, the operator in \eqref{eq:analytic-cayley-wall-traces}
is odd in \(\varepsilon\). In Section~\ref{sec:matching}
we write it in terms of \(\mu=\varepsilon/c\).

\subsection{Energy variables and the finite-index reduction}

The kernel in \eqref{eq:time-metric} is the kernel of the
one-dimensional Riesz potential of order \(1/3\) on even functions,
up to normalization. Its factorization yields an \(L^2\)
representation of \(\mathcal H\). For \(f\in C_c^\infty(0,\infty)\),
define the weighted right-sided Erd\'elyi--Kober integral
\begin{equation}\label{eq:analytic-abel}
  (V_0f)(t)=\frac{\sqrt{C_*}(2t)^{-1/6}}{\pi}
       \int_t^\infty x(x^2-t^2)^{-5/6}f(x)\,dx,
  \qquad
  C_*=\sqrt3\,\Gamma(1/3)\Gamma(5/6)^2.
\end{equation}

\begin{lemma}\label{lem:analytic-abel-isometry}
The operator \(V_0\) extends to a unitary map from
\(\mathcal H\) onto \(L^2(0,\infty;dt)\). For every \(T>0\),
it maps the closure of \(C_c^\infty(0,T)\) in \(\mathcal H\)
onto \(L^2(0,T;dt)\), viewed as a subspace of \(L^2(0,\infty;dt)\)
by extension by zero.
\end{lemma}

\begin{proof}
Use the Erd\'elyi--Kober operators \(I_2^{\eta,\alpha}\) and
\(K_2^{\eta,\alpha}\) in the normalization of
\cite[(3.5)--(3.6)]{LambSchiavone1994}. Let \(R_1^{1/3}\)
be the Riesz potential of order \(1/3\) acting on even functions,
written on the positive half-line. Its integral kernel is
\[
  C_{1,1/3}\bigl(|t-x|^{-2/3}+(t+x)^{-2/3}\bigr),
  \qquad
  C_{1,1/3}=\frac{2^{-1/3}\Gamma(1/3)}{\sqrt\pi\,\Gamma(1/6)},
\]
by \cite[(1.1)--(1.2) and (2.1)--(2.2)]{LambSchiavone1994}.
Taking \(n=1\), \(\alpha=1/6\), \(p=2\), and \(\mu=0\) in
\cite[Corollary~3.5, (3.12)]{LambSchiavone1994} gives
\begin{equation}\label{eq:analytic-riesz-factorization}
  R_1^{1/3}
    =2^{-1/3}t^{1/3}I_2^{-1/2,\,1/6}K_2^{-1/6,\,1/6},
\end{equation}
where \(t^\gamma\) denotes multiplication by that function.

The kernel in \cite[(3.6)]{LambSchiavone1994} and the Gamma
reflection and duplication formulas
\cite[(5.5.3) and (5.5.5)]{NISTDLMF} give
\[
  V_0=2^{-1/6}C_{1,1/3}^{-1/2}\,t^{1/6}K_2^{-1/6,\,1/6}.
\]
The definition in \cite[(3.5)]{LambSchiavone1994} gives
\[
  I_2^{-2/3,\,1/6}t^{1/3}=t^{1/3}I_2^{-1/2,\,1/6}.
\]
Together with the adjoint relation
\cite[(4.2)]{LambSchiavone1994}, this yields
\[
  \bigl\|t^{1/6}K_2^{-1/6,\,1/6}f\bigr\|_{L^2(dt)}^2
  =\bigl\langle f,t^{1/3}I_2^{-1/2,\,1/6}
                    K_2^{-1/6,\,1/6}f\bigr\rangle_{L^2(dt)}.
\]
Both sides are absolutely convergent for the compactly supported
smooth function \(f\). By \eqref{eq:analytic-riesz-factorization} and
\eqref{eq:time-metric}, it follows that
\begin{equation}\label{eq:analytic-abel-isometry}
  \|V_0f\|_{L^2(dt)}^2
  =C_{1,1/3}^{-1}\langle f,R_1^{1/3}f\rangle_{L^2(dt)}
  =\|f\|_{\mathcal H}^2 .
\end{equation}
Thus, \(V_0\) extends by continuity to \(\mathcal H\).
By \eqref{eq:analytic-abel}, \(V_0f\) vanishes for \(t>T\)
whenever \(f\in C_c^\infty(0,T)\). Consequently, the image of the
closure of \(C_c^\infty(0,T)\) is a closed subspace of \(L^2(0,T;dt)\).

To prove surjectivity on this support interval, let \(q=t^2\),
\(F(q)=f(\sqrt q)\), and write
\[
  (I_-^\gamma F)(q)
    =\frac{1}{\Gamma(\gamma)}
      \int_q^\infty (s-q)^{\gamma-1}F(s)\,ds,
  \qquad \gamma>0.
\]
The substitution \(s=x^2\) in \eqref{eq:analytic-abel} gives
\begin{equation}\label{eq:analytic-abel-fractional}
  (V_0f)(\sqrt q)=c_0 q^{-1/12}(I_-^{1/6}F)(q),
  \qquad
  c_0=\frac{\sqrt{C_*}\,2^{-1/6}\Gamma(1/6)}{2\pi}.
\end{equation}
For \(g\in C_c^\infty(0,T)\), set
\[
  F=c_0^{-1}I_-^{5/6}
      \bigl[-\partial_q(q^{1/12}g(\sqrt q))\bigr],
  \qquad f(x)=F(x^2).
\]
The function inside square brackets is smooth and compactly
supported in \((0,T^2)\), so \(F\) is smooth and bounded on
\([0,\infty)\) and vanishes for \(q\ge T^2\).
Hence, \(f\) belongs to the closure of \(C_c^\infty(0,T)\) in
\(\mathcal H\), by the Schur estimate for \eqref{eq:time-metric}.
For this \(f\), the integral in \eqref{eq:analytic-abel}
represents the extended operator. Indeed, smooth cutoffs of \(f\)
in \((0,T)\) converge to \(f\) in \(L^2(0,T)\) and hence in
\(\mathcal H\). Their images converge in \(L^2(dt)\) by
\eqref{eq:analytic-abel-isometry}, and the integrals converge
pointwise for \(t>0\) by dominated convergence.

On functions supported in \([0,T^2]\), the right endpoint can
be taken to be \(T^2\). Thus, the semigroup identity
\(I_-^{1/6}I_-^{5/6}=I_-^1\)
\cite[Section~2.3, (2.21)]{Samko} gives
\[
  I_-^{1/6}F(q)=c_0^{-1}q^{1/12}g(\sqrt q).
\]
Together with \eqref{eq:analytic-abel-fractional}, this gives
\(V_0f=g\). The closed image therefore contains the dense
subspace \(C_c^\infty(0,T)\) of \(L^2(0,T;dt)\), proving
surjectivity on each support interval. The full image of \(V_0\)
is closed by \eqref{eq:analytic-abel-isometry} and contains all
compactly supported smooth functions, so it is equal to \(L^2(0,\infty;dt)\).
\end{proof}

Let \(\mathcal V\colon\mathcal H\to L^2(0,\infty;dq)\) be \(V_0\)
followed by the unitary change of variable \(q=t^2\), namely
\[
  (\mathcal V f)(q)=(2\sqrt q)^{-1/2}(V_0f)(\sqrt q).
\]
By \eqref{eq:analytic-cosine-norm}, smooth compactly supported
cutoffs of \(b_Z\) converge to \(b_Z\) in \(\mathcal H\), since
they converge in \(L^1(dt)\) and \(L^2(dt)\). Therefore, the dominated convergence in \eqref{eq:analytic-abel}  identifies the integral
formula with the extended \(V_0 b_Z\).
In \eqref{eq:analytic-abel-fractional}, use
\(F(s)=Z^{-1/2}e^{-s/(2Z)}\) and
\[
  I_-^{1/6}\bigl(e^{-\cdot/(2Z)}\bigr)(q)
  =(2Z)^{1/6}e^{-q/(2Z)}.
\]
This gives
\begin{equation}\label{eq:analytic-gaussian-energy}
  (\mathcal V b_Z)(q)
   =\frac{\sqrt{C_*}\Gamma(1/6)}{2\sqrt2\pi}
     Z^{-1/3}q^{-1/3}e^{-q/(2Z)}.
\end{equation}
Thus, the width change \(Z\mapsto\lambda Z\) multiplies the
prefactor in \eqref{eq:analytic-gaussian-energy} by
\(\lambda^{-1/3}\) and replaces \(q\) by \(q/\lambda\) in the
exponential.

For \(\varepsilon>0\), define the Hermitian form
\begin{equation}\label{eq:analytic-wall-form}
  \mathfrak q_\varepsilon(f,g)
  =\langle S_\varepsilon f,S_\varepsilon g\rangle_{\mathcal H}
   -\langle f,g\rangle_{\mathcal H},
  \qquad f,g\in C_c^\infty(0,\infty).
\end{equation}
Its positive index is the supremum of \(\dim E\) over subspaces
\(E\subset C_c^\infty(0,\infty)\) on which \(\mathfrak q_\varepsilon\)
is positive definite.

For \(\rho>0\), the dilation
\[
  (D_\rho f)(t)=\rho^{-1/3}f(t/\sqrt\rho)
\]
is unitary on \(\mathcal H\) by \eqref{eq:time-metric} and maps
\(C_c^\infty(0,\infty)\) onto itself. A change of variables in
\eqref{eq:hardy-time-operators} gives
\[
  D_\rho^{-1}\mathcal J D_\rho=\rho\mathcal J,\qquad
  D_\rho^{-1}\mathcal G D_\rho=\rho\mathcal G.
\]
The operators in the Hardy variable commute with \(D_\rho\).
Each occurrence of \(\mathcal L\) in
\eqref{definingseriesforYf} therefore contributes a factor \(\rho\)
under conjugation, which replaces the parameter \(\varepsilon\)
by \(\varepsilon/\rho\). Evaluating the conjugated series for
\(X_f\) at \(v=0\) gives
\begin{equation}\label{eq:analytic-dilation}
  D_\rho^{-1}S_\varepsilon D_\rho=S_{\varepsilon/\rho}
  \qquad\text{on }C_c^\infty(0,\infty).
\end{equation}
It follows from \eqref{eq:analytic-wall-form} and
\eqref{eq:analytic-dilation} that the positive index is independent
of \(\varepsilon>0\).

\begin{lemma}\label{lem:analytic-finite-index}
If the common positive index of \eqref{eq:analytic-wall-form}
is \(k<\infty\) for every $\varepsilon>0$, then for every \(\varepsilon>0\) there are a bounded
operator \(A_\varepsilon\) on \(L^2(0,\infty;dq)\) and a subspace
\(\mathcal M_\varepsilon\subset L^2(0,\infty;dq)\) such that
\begin{equation}\label{eq:analytic-finite-index}
\begin{aligned}
  &\|A_\varepsilon\|_{L^2\to L^2}\le1,\qquad
   \dim\mathcal M_\varepsilon\le k,\\
  &(S_\varepsilon-A_\varepsilon)f\in\mathcal M_\varepsilon
  \qquad\bigl(f\in\mathcal V C_c^\infty(0,\infty)\bigr).
\end{aligned}
\end{equation}
In \eqref{eq:analytic-finite-index} and in the energy
representation below, \(S_\varepsilon\) denotes
\(\mathcal V S_\varepsilon\mathcal V^{-1}\) on
\(\mathcal V C_c^\infty(0,\infty)\).
\end{lemma}

\begin{proof}
Fix \(\varepsilon>0\), and choose a \(k\)-dimensional positive subspace
\(E\) for \(\mathfrak q_\varepsilon\). Let
\[
  F=\{f\in C_c^\infty(0,\infty):
          \mathfrak q_\varepsilon(e,f)=0\ \text{for all }e\in E\}.
\]
Positive definiteness on \(E\) gives the algebraic direct sum
\(C_c^\infty(0,\infty)=E\oplus F\).
If some \(f\in F\) satisfied \(\mathfrak q_\varepsilon(f,f)>0\),
then \(E\oplus\operatorname{span}\{f\}\) would be positive, in
contradiction with the definition of \(k\). Hence
\(\|S_\varepsilon f\|_{\mathcal H}\le\|f\|_{\mathcal H}\)
for every \(f\in F\), here with \(S_\varepsilon\) in the time variable.

The conjugated operator \(S_\varepsilon\) is therefore a contraction on
\(\mathcal V F\) in \(L^2(dq)\). Extend its restriction to
\(\mathcal V F\) by continuity to the \(L^2(dq)\)-closure of
\(\mathcal V F\), and set it equal to zero on the orthogonal
complement of that closure. The resulting \(A_\varepsilon\) has
norm at most \(1\). Since \(S_\varepsilon-A_\varepsilon\)
vanishes on \(\mathcal V F\), its range on
\(\mathcal V C_c^\infty(0,\infty)=\mathcal V E\oplus\mathcal V F\)
equals
\[
  \mathcal M_\varepsilon
  =(S_\varepsilon-A_\varepsilon)(\mathcal V E).
\]
In particular, \(\dim\mathcal M_\varepsilon\le k\), proving
\eqref{eq:analytic-finite-index}.
\end{proof}

\subsection{Projected expansions on an energy interval}

\begin{lemma}\label{lem:heat}
Assume \eqref{eq:analytic-finite-index}. There exists \(\theta_0>0\),
depending only on the constants in Lemma~\ref{lem:analytic-weak},
with the following property. Let \(a>0\), \(0<\ell<\theta_0 a\), and
\(J=[a,a+\ell]\). For each integer \(n\ge0\), define the Taylor
coefficients at \(\nu=0\) by
\[
  r_n=\frac{r^{(n)}(0)}{n!},\qquad
  H_n(\lambda)=\frac{\partial_\nu^n H(0,\lambda)}{n!},
  \qquad \lambda\in[\lambda_*,1].
\]
For \(f\in C_c^\infty(a,a+\ell)\), let \(u(s)=s^{1/3}f(s)\)
on \((a,a+\ell)\) and extend \(u\) by zero to \(\mathbb R\).
For \(q\in J\), set
\begin{equation}\label{eq:analytic-coefficients}
  (C_nf)(q)=(-2)^n q^{-1/3}
  \left[
    r_nu^{(n)}(q)+
    \int_{\lambda_*}^1 \lambda^{-1/3}H_n(\lambda)
                 u^{(n)}(q/\lambda)\,d\lambda
  \right].
\end{equation}
For every integer \(N\ge0\) and every finite-dimensional subspace
\(E\subset C_c^\infty(a,a+\ell)\), there exist constants
\(C_{N,E,J}>0\) and \(\varepsilon_0>0\) such that
\begin{equation}\label{eq:analytic-error}
  \left|\left\langle g,A_\varepsilon f
             -\sum_{n=0}^N\varepsilon^n C_nf\right\rangle\right|
  \le C_{N,E,J}\,\varepsilon^{N+1}\|f\|_2\|g\|_2
\end{equation}
for \(0<\varepsilon<\varepsilon_0\), \(f\in E\), and
\(g\in L^2(J)\cap\mathcal M_\varepsilon^\perp\).
The inner product and norms are those of \(L^2(0,\infty;dq)\),
with functions on \(J\) extended by zero.
\end{lemma}

\begin{proof}
Let \(P_\varepsilon^\perp\) denote the orthogonal projection onto
\(\mathcal M_\varepsilon^\perp\), and for \(\Re\zeta>0\) let
\(\phi_\zeta(q)=q^{-1/3}e^{-\zeta q}\). For real \(\zeta>0\) with
\(Z=(2\zeta)^{-1}\) and \(Z/\varepsilon<\delta_0\), apply
\(P_\varepsilon^\perp S_\varepsilon=P_\varepsilon^\perp A_\varepsilon\)
on the domain in \eqref{eq:analytic-finite-index} to the energy
representatives of the Gaussian cutoffs in
\eqref{eq:analytic-scalegraph}. Passing to the limit by
\eqref{eq:analytic-cosine-norm}, \eqref{eq:analytic-scalegraph},
and the boundedness of \(A_\varepsilon\), and then using
\eqref{eq:analytic-gaussian-energy}, gives
\begin{equation}\label{eq:analytic-bromwich}
\begin{aligned}
  B_\varepsilon(\zeta)
    &=r(2\varepsilon\zeta)\phi_\zeta+
      \int_0^1 \lambda^{-1/3}H(2\varepsilon\zeta,\lambda)
                  \phi_{\zeta/\lambda}\,d\lambda,\\
  P_\varepsilon^\perp A_\varepsilon\phi_\zeta
    &=P_\varepsilon^\perp B_\varepsilon(\zeta).
\end{aligned}
\end{equation}
The norm of the vector multiplying \(H\) in this integral is
\[
  \|\lambda^{-1/3}\phi_{\zeta/\lambda}\|_2
     =\Gamma(1/3)^{1/2}(2\Re\zeta)^{-1/6}\lambda^{-1/6}.
\]
Since \(\lambda^{-1/6}\) is integrable on \((0,1)\),
Lemma~\ref{lem:analytic-weak} gives an \(L^2(dq)\)-valued
holomorphic function \(B_\varepsilon\) on
\(\{\Re\zeta>0:2\varepsilon|\zeta|>R_*\}\).
The left-hand side of the second line of
\eqref{eq:analytic-bromwich} is holomorphic there as well.
The identity theorem therefore gives
\eqref{eq:analytic-bromwich} throughout this connected domain.

Fix \(N\) and \(E\) as in the statement. All fixed-order derivative
norms of \(u\) in \(L^1\) or \(L^2\) are bounded by a constant
times \(\|f\|_2\), by finite dimensionality. Fix
\(\gamma>R_*/2\) and \(1/\sqrt3<\kappa<1\), and choose \(b>0\)
such that \(2b\sqrt{1+\kappa^2}<r_*/2\) and \(\kappa b<\gamma\).
Set
\[
  \tau=\frac{a(\lambda_*^{-1}-1)}{4\gamma},
  \qquad
  \theta_0=(\lambda_*^{-1}-1)
       \min\!\left\{\frac14,\frac{(1-\kappa^2)b}{8\gamma\kappa}\right\}.
\]
Then \(\ell<\theta_0a\) implies both
\(\ell<a(\lambda_*^{-1}-1)/4\) and
\(\ell<\tau(1-\kappa^2)b/(2\kappa)\).

On \(\mathbb R\), we set
\[
  u_\varepsilon=e^{\tau\varepsilon\partial_s^2}
       \sum_{j=0}^N\frac{(-\tau\varepsilon)^j}{j!}u^{(2j)},
  \qquad
  E_N(w)=e^w\sum_{j=0}^N\frac{(-w)^j}{j!}.
\]
The identity \(E_N'(w)=(-1)^N e^w w^N/N!\) yields
\begin{equation}\label{eq:analytic-heat-multiplier}
  |E_N(w)-1|
  \le \frac{|w|^{N+1}}{(N+1)!}\,e^{\max\{0,\Re w\}} .
\end{equation}
The Fourier multiplier of the regularization is
\(E_N(-\tau\varepsilon\xi^2)\) in the convention with
\(e^{i\xi s}\). By \eqref{eq:analytic-heat-multiplier} and
Plancherel \cite[(1.14.8)]{NISTDLMF},
\[
  \|u_\varepsilon-u\|_{L^2(\mathbb R)}
    \le \frac{(\tau\varepsilon)^{N+1}}{(N+1)!}
        \|u^{(2N+2)}\|_{L^2(\mathbb R)} .
\]
On \(q\ge a/2\) the factor \(q^{-1/3}\) is bounded. On
\(0<q<a/2\) we have \(u(q)=0\), and every
\(u^{(2j)}\) is supported at a distance for at least \(a/2\) from \(q\).
The heat kernel therefore gives, for \(0<\varepsilon\le1\),
\[
  |u_\varepsilon(q)|
    \le C\varepsilon^{-1/2}e^{-a^2/(16\tau\varepsilon)}
                          \|f\|_2 .
\]
Since \(q^{-2/3}\) is integrable near zero, these estimates imply that
\begin{equation}\label{eq:analytic-heat-error}
  \|q^{-1/3}u_\varepsilon-f\|_2
    \le C\varepsilon^{N+1}\|f\|_2 .
\end{equation}

Use the bilateral Laplace transform
\(\widehat u(\zeta)=\int_{\mathbb R}u(s)e^{\zeta s}\,ds\).
The transform of \(u_\varepsilon\) is
\(E_N(\tau\varepsilon\zeta^2)\widehat u(\zeta)\), by the
Gaussian integral and integration by parts. The Fourier inversion
of \(e^{\gamma q/\varepsilon}u_\varepsilon(q)\)
\cite[(1.14.4)]{NISTDLMF} gives
\begin{equation}\label{eq:analytic-heat-inversion}
  q^{-1/3}u_\varepsilon(q)
   =\frac{1}{2\pi i}\int_{\Re\zeta=\gamma/\varepsilon}
      \phi_\zeta(q)E_N(\tau\varepsilon\zeta^2)
                      \widehat u(\zeta)\,d\zeta.
\end{equation}
The right-hand side is a Bochner integral in \(L^2(dq)\).
On this line \(\|\phi_\zeta\|_2\) and \(|\widehat u(\zeta)|\)
are bounded for fixed \(\varepsilon\), and
\(E_N(\tau\varepsilon\zeta^2)\) decays, up to a polynomial,
as \(e^{-\tau\varepsilon(\Im\zeta)^2}\).
Since \(2\gamma>R_*\), we can use
\eqref{eq:analytic-bromwich} on the entire line. For
\(g\in L^2(J)\cap\mathcal M_\varepsilon^\perp\), applying
\(A_\varepsilon\) to \eqref{eq:analytic-heat-inversion} and
pairing with \(g\) gives
\begin{equation}\label{eq:analytic-local-inversion}
  \langle g,A_\varepsilon(q^{-1/3}u_\varepsilon)\rangle
   =\left\langle g,\frac{1}{2\pi i}
      \int_{\Re\zeta=\gamma/\varepsilon}
      B_\varepsilon(\zeta) E_N(\tau\varepsilon\zeta^2)
                      \widehat u(\zeta)\,d\zeta\right\rangle.
\end{equation}

Write \(\zeta=x+iy\). The support of \(u\) gives
\(|\widehat u(x+iy)|\le C\|f\|_2e^{(a+\ell)x}\) for \(x>0\).
For \(q\in J\) and \(0<\lambda\le1\), it follows that
\begin{equation}\label{eq:analytic-inversion-bound}
\begin{aligned}
  &|e^{-\zeta q/\lambda}E_N(\tau\varepsilon\zeta^2)
                                \widehat u(\zeta)|\\
  &\quad\le C\|f\|_2 (1+\varepsilon|\zeta|^2)^N
     \exp\!\bigl(\tau\varepsilon(x^2-y^2)
                         +(a+\ell-q/\lambda)x\bigr).
\end{aligned}
\end{equation}
The atom corresponds to \(\lambda=1\) in this bound.
For \(0<\lambda<\lambda_*\), one has \(q/\lambda\ge a/\lambda_*\).
On \(x=\gamma/\varepsilon\), the choices of \(\tau,\ell\)
therefore bound the exponent in
\eqref{eq:analytic-inversion-bound} by
\[
  -\frac{\gamma a(\lambda_*^{-1}-1)}{2\varepsilon}
   -\tau\varepsilon y^2 .
\]
The boundedness of \(H\) on the exterior domain and the
integrability of \(\lambda^{-1/3}\) show that the contribution
of \(0<\lambda<\lambda_*\) to the output in
\eqref{eq:analytic-local-inversion} is bounded on \(J\) by
\(C e^{-c/\varepsilon}\|f\|_2\) for some \(c>0\). In this
estimate the polynomial in \eqref{eq:analytic-inversion-bound}
and its Gaussian integral contribute at most a fixed power
of \(\varepsilon^{-1}\), which is absorbed by decreasing \(c\).

For the atom and \(\lambda\in[\lambda_*,1]\), we deform the
integration line as follows. For \(|y|\le b/\varepsilon\)
use \(x=1\). At \(y=\pm b/\varepsilon\) join the endpoints
horizontally to \(x=\kappa b/\varepsilon\). We follow the segments
\(x=\kappa |y|\) for
\(b/\varepsilon\le |y|\le\gamma/(\kappa\varepsilon)\).
For \(|y|\ge\gamma/(\kappa\varepsilon)\), we retain the original
line. We orient the path from the negative to the positive imaginary part.
For sufficiently small \(\varepsilon\), these pieces meet in
the stated order.

This deformation takes place in the domain of holomorphy
given by Lemma~\ref{lem:analytic-weak}. Indeed, for
\(|y|\le b/\varepsilon\), the points between the old and new
paths with \(x\le\kappa|y|\) satisfy
\(|2\varepsilon\zeta|\le2b\sqrt{1+\kappa^2}<r_*\).
Those with \(x\ge\kappa|y|\) lie in the sector
\(|\arg\zeta|<\pi/3\), since \(\kappa>1/\sqrt3\).
For \(b/\varepsilon\le |y|\le\gamma/(\kappa\varepsilon)\),
all points between the paths satisfy \(x\ge\kappa|y|\).
Cauchy's theorem on this bounded region therefore applies
to the atom and the integral over \([\lambda_*,1]\).

On the horizontal joins, the slanted segments, and the
retained vertical tails, we have \(x\le\kappa|y|\) and
\(|y|\ge b/\varepsilon\). Since \(a+\ell-q/\lambda\le\ell\),
the exponent in \eqref{eq:analytic-inversion-bound} is at most
\[
  -\tau(1-\kappa^2)\varepsilon y^2+\ell\kappa|y|
  \le -\tfrac12\tau(1-\kappa^2)\varepsilon y^2 .
\]
Hence, these pieces contribute \(O(e^{-c/\varepsilon}\|f\|_2)\)
uniformly for \(q\in J\). Here, the joins have length
\(O(\varepsilon^{-1})\), while the slanted and vertical pieces
are bounded by Gaussian integrals over \(|y|\ge b/\varepsilon\).

It remains to evaluate the integral over
\(x=1\), \(|y|\le b/\varepsilon\). For every integer \(m\ge0\),
integration by parts gives
\[
  |\widehat u(1+iy)|\le C_m(1+|y|)^{-m}\|f\|_2.
\]
On this line, \(\Re(\tau\varepsilon\zeta^2)\le\tau\varepsilon\).
Consequently, \eqref{eq:analytic-heat-multiplier} and the
rapid decay of \(\widehat u\) show that replacing
\(E_N(\tau\varepsilon\zeta^2)\) by \(1\) changes the integral
by at most \(C\varepsilon^{N+1}\|f\|_2\), uniformly on \(J\).

The remaining segment has \(2\varepsilon\zeta\) in a strictly
smaller disk than \(\Omega_0\) for sufficiently small
\(\varepsilon\). Cauchy's estimates applied to the holomorphic
functions in Lemma~\ref{lem:analytic-weak} bound the Taylor
remainders of \(r(2\varepsilon\zeta)\) and
\(H(2\varepsilon\zeta,\lambda)\) through order \(N\) by
\(C_N\varepsilon^{N+1}|\zeta|^{N+1}\), uniformly for
\(\lambda\in[\lambda_*,1]\). Thus, their integrals are bounded
by \(C\varepsilon^{N+1}\|f\|_2\) on \(J\).
The rapid decay bound also allows the integrals of the Taylor
terms to be extended to the full line \(x=1\), with an error
of the same order. For each \(n\le N\), the tail after
multiplication by \(\varepsilon^n\) is
\(O(\varepsilon^{m-1}\|f\|_2)\) for \(m>n+1\).

Finally, Fourier inversion on the line \(x=1\) gives, for
\(s\in\mathbb R\),
\[
  \frac{1}{2\pi i}\int_{\Re\zeta=1}
      e^{-\zeta s}\zeta^n\widehat u(\zeta)\,d\zeta
    =(-1)^n u^{(n)}(s).
\]
Taking \(s=q\) in the atom term and \(s=q/\lambda\) in the
density term gives \eqref{eq:analytic-coefficients}.
Thus, the output integral in
\eqref{eq:analytic-local-inversion} differs on \(J\) from
\(\sum_{n=0}^N\varepsilon^n C_nf\) by
\(O(\varepsilon^{N+1}\|f\|_2)\) uniformly in \(q\).
Pairing with \(g\), using
\(\|g\|_{L^1(J)}\le\ell^{1/2}\|g\|_2\), and applying
\eqref{eq:analytic-heat-error} and \(\|A_\varepsilon\|\le1\)
proves \eqref{eq:analytic-error}.
\end{proof}

\subsection{Local composition of the coefficients}

Let \(J=[a,a+\ell]\) be an energy interval as in Lemma~\ref{lem:heat}
with \(a/(a+\ell)>\lambda_*\). Choose a scale interval
\(I=[Z_-,Z_+]\subset(0,\infty)\) such that
\begin{equation}\label{eq:analytic-composition-intervals}
  \lambda_*<\frac{Z_-}{Z_+}<\frac{a}{a+\ell}.
\end{equation}
We use smooth functions on \(J\) that vanish near \(a+\ell\).
For such a function \(f\), set \(u(q)=q^{1/3}f(q)\) on \(J\)
and extend \(u\) by zero for \(q>a+\ell\).

Consider a formal series
\(\mathcal R_\varepsilon=\sum_{n\ge0}\varepsilon^n\mathcal R_n\)
of operators on \(\mathcal M(I)\). We assume that each
\(\mathcal R_n\) is represented by a finite complex Borel measure
\(\kappa_n\) on \([\lambda_*,1]\), in the sense that
\begin{equation}\label{eq:analytic-scale-coefficient}
  (\mathcal R_n\eta)(B)
  =\int_I Z^{-n}\int_{[\lambda_*,1]}
        \mathbf 1_B(\lambda Z)\,d\kappa_n(\lambda)\,d\eta(Z)
\end{equation}
for every \(\eta\in\mathcal M(I)\) and Borel set \(B\subset I\).
For the Taylor series of \(\mathcal T_\varepsilon\) in
\eqref{eq:analytic-local-scale-transfer}, the measures are
\[
  d\kappa_n(\lambda)
    =r_n\,d\delta_1(\lambda)+H_n(\lambda)\,d\lambda,
\]
where \(r_n\) and \(H_n\) are defined in Lemma~\ref{lem:heat}.
This follows by expanding the coefficients in \(\varepsilon/Z\)
and changing variables from the output width \(z\) to \(\lambda=z/Z\).

Define the corresponding formal series on the energy interval by
\[
  \mathfrak E_J(\mathcal R_\varepsilon)
    =\sum_{n\ge0}\varepsilon^n C_n^{\mathcal R},
\]
where
\begin{equation}\label{eq:analytic-energy-conversion}
  (C_n^{\mathcal R} f)(q)
  =(-2)^n q^{-1/3}\int_{[\lambda_*,1]}
       \lambda^{-1/3}u^{(n)}(q/\lambda)\,d\kappa_n(\lambda),
  \qquad q\in J .
\end{equation}
By \eqref{eq:analytic-gaussian-energy}, the change of width
\(Z\mapsto\lambda Z\) gives the weight \(\lambda^{-1/3}\)
and replaces \(q\) by \(q/\lambda\) in the exponential.
Under the inversion used in Lemma~\ref{lem:heat}, the factor
\(Z^{-n}\) gives \((-2)^n u^{(n)}(s)\) before evaluation at
\(s=q/\lambda\). In particular,
for \(\mathcal R_\varepsilon=\mathcal T_\varepsilon\),
\eqref{eq:analytic-energy-conversion} gives
\eqref{eq:analytic-coefficients}.
Each \(C_n^{\mathcal R}f\) is smooth on \(J\) by differentiation
under the integral. It vanishes near \(a+\ell\), since the
arguments \(q/\lambda\) are at least \(q\).

The series \(\mathfrak E_J(\mathcal R_\varepsilon)\) depends only on
the operators \(\mathcal R_n\) on \(\mathcal M(I)\). Indeed,
\(\mathcal R_n\delta_{Z_+}\) determines the restriction of \(\kappa_n\)
to \([Z_-/Z_+,1]\) by \eqref{eq:analytic-scale-coefficient}.
For \(\lambda<Z_-/Z_+\) and \(q\in J\),
\eqref{eq:analytic-composition-intervals} gives
\(q/\lambda>a+\ell\), so such fractions contribute zero to
\eqref{eq:analytic-energy-conversion}.

\begin{lemma}\label{lem:analytic-local-composition}
The class of formal series represented by
\eqref{eq:analytic-scale-coefficient} is closed under composition.
For two such series \(\mathcal R_\varepsilon\) and
\(\widetilde{\mathcal R}_\varepsilon\), one has
\begin{equation}\label{eq:analytic-local-composition}
  \mathfrak E_J(\widetilde{\mathcal R}_\varepsilon
                         \mathcal R_\varepsilon)
  =\mathfrak E_J(\widetilde{\mathcal R}_\varepsilon)\,
     \mathfrak E_J(\mathcal R_\varepsilon),
  \qquad
  \mathfrak E_J(\mathrm{Id})=\mathrm{Id}.
\end{equation}
These identities hold coefficientwise on smooth functions on \(J\)
that vanish near \(a+\ell\).
\end{lemma}

\begin{proof}
Let \(\kappa_n\) represent the inner coefficient \(\mathcal R_n\)
and let \(\widetilde\kappa_m\) represent the outer coefficient
\(\widetilde{\mathcal R}_m\). At input width \(Z\), the successive
widths are \(\lambda Z\) and \(\lambda'\lambda Z\). The two
weights multiply to
\[
  Z^{-n}(\lambda Z)^{-m}=\lambda^{-m}Z^{-(n+m)}.
\]
If the final width belongs to \(I\), then the intermediate width
also belongs to \(I\), since \(Z\ge\lambda Z\ge\lambda'\lambda Z\).
By Fubini's theorem, \(\widetilde{\mathcal R}_m\mathcal R_n\)
is therefore represented at order \(m+n\) by the measure
\begin{equation}\label{eq:analytic-composition-measure}
  \kappa_{m,n}(B)=\int_{[\lambda_*,1]^2}
        \mathbf 1_B(\lambda\lambda')\,\lambda^{-m}\,
        d\kappa_n(\lambda)\,d\widetilde\kappa_m(\lambda'),
  \qquad B\subset[\lambda_*,1]\ \text{Borel}.
\end{equation}
The fractions \(\lambda\lambda'<\lambda_*\) do not give an output in \(I\)
by \eqref{eq:analytic-composition-intervals}.
At each order \(k\), the coefficient of the product series is a
finite sum over \(m+n=k\). This proves closure under composition.

In the variable \(u=q^{1/3}f\), write
\((T_\lambda u)(q)=u(q/\lambda)\). The chain rule gives
\begin{equation}\label{eq:analytic-composition-chain-rule}
  T_{\lambda'}\partial_q^m T_\lambda\partial_q^n
   =\lambda^{-m}T_{\lambda\lambda'}\partial_q^{m+n}.
\end{equation}
The two fractional-width weights in
\eqref{eq:analytic-energy-conversion} have the product
\((\lambda\lambda')^{-1/3}\).
Together with \((-2)^n(-2)^m=(-2)^{n+m}\),
\eqref{eq:analytic-composition-chain-rule} gives the energy
coefficient associated with \eqref{eq:analytic-composition-measure}.
When \(\lambda\lambda'<\lambda_*\), the energy term vanishes,
since \(q/(\lambda\lambda')>a+\ell\).
The differentiation under the integrals is justified by the boundedness of
the derivatives of the extended test function and by
\(\lambda,\lambda'\ge\lambda_*>0\).
Summing over \(m+n=k\) proves the composition identity in
\eqref{eq:analytic-local-composition} at each order \(k\).
The identity operator corresponds to \(\kappa_0=\delta_1\) and
\(\kappa_n=0\) for \(n\ge1\), so \eqref{eq:analytic-energy-conversion}
also gives \(\mathfrak E_J(\mathrm{Id})=\mathrm{Id}\).
\end{proof}

Formula \eqref{eq:analytic-composition-measure} also preserves the
decomposition into an atom at \(1\) and an analytic density near
\(1\). Fix \(\lambda_0\in(\lambda_*,1)\) and suppose that on
\([\lambda_0,1]\), the measures \(\kappa_n\) and
\(\widetilde\kappa_m\) have atoms \(a_n\delta_1\) and
\(\widetilde a_m\delta_1\) and densities \(h_n\) and
\(\widetilde h_m\), respectively. For a product fraction
\(\rho\in[\lambda_0,1]\), both factors lie in \([\lambda_0,1]\).
The substitution \(\rho=\lambda\lambda'\) in
\eqref{eq:analytic-composition-measure} gives the atom
\(a_n\widetilde a_m\delta_1\) and the density
\begin{equation}\label{eq:analytic-composition-density}
\begin{aligned}
  &a_n\widetilde h_m(\rho)
    +\widetilde a_m\rho^{-m}h_n(\rho)\\
  &\qquad+\int_\rho^1 \lambda^{-m-1}
       h_n(\lambda)\widetilde h_m(\rho/\lambda)\,d\lambda .
\end{aligned}
\end{equation}
If \(h_n\) and \(\widetilde h_m\) extend holomorphically to
a neighborhood of \([\lambda_0,1]\), then so does
\eqref{eq:analytic-composition-density}. For the integral,
write \(\lambda=\rho+\theta(1-\rho)\) with \(0\le\theta\le1\).
For real \(\rho\in[\lambda_0,1]\), both \(\lambda\) and
\(\rho/\lambda\) lie in \([\lambda_0,1]\). By compactness, both
arguments remain in the respective holomorphy domains for
\(\rho\) in a sufficiently small complex neighborhood of
\([\lambda_0,1]\).

By \eqref{eq:analytic-reciprocity},
\(\mathcal T_\varepsilon-\mathrm{Id}\) has zero constant term.
Therefore, the Neumann series
\begin{equation}\label{eq:analytic-cayley-inverse-series}
  (\mathrm{Id}+\mathcal T_\varepsilon)^{-1}
    =\frac12\sum_{j=0}^\infty
           \left(-\frac{\mathcal T_\varepsilon-\mathrm{Id}}2\right)^j
\end{equation}
has only finitely many contributions at each order
in \(\varepsilon\). By Lemma~\ref{lem:analytic-local-composition},
the coefficients of \eqref{eq:analytic-cayley-inverse-series}
and those of the Cayley operator
\eqref{eq:mt:cayley-definition} have the form
\eqref{eq:analytic-scale-coefficient}. Their densities inherit
the width analyticity of the trace series
\eqref{eq:analytic-density-trace} by
\eqref{eq:analytic-composition-density}. Thus,
\eqref{eq:analytic-local-composition} applies to the Cayley
relation used in \eqref{eq:formal-cayley}.

\section{Signed coefficients of the local transfer}\label{sec:matching}

Let \(I=[Z_-,Z_+]\), where \(0<Z_-<Z_+\) and
\(Z_-/Z_+>\lambda_*\), and let \(\mathcal T_\varepsilon\)
be the operator in \eqref{eq:analytic-local-scale-transfer}.
Put \(\mu=\varepsilon/c\) and write \(\mathrm{Id}\) for the
identity on \(\mathcal M(I)\). Since \(\mathcal T_0=\mathrm{Id}\) by
\eqref{eq:analytic-reciprocity}, operator-norm holomorphy of
\(\mathcal T_\varepsilon\) gives the holomorphic family
\begin{equation}\label{eq:mt:cayley-definition}
  \mathcal D(\mu)
    =(\mathrm{Id}-\mathcal T_{c\mu})
      (\mathrm{Id}+\mathcal T_{c\mu})^{-1}
\end{equation}
for complex \(\mu\) near zero. In fact, for \(\eta\in\mathcal M(I)\),
put \(\eta_1=2(\mathrm{Id}+\mathcal T_{c\mu})^{-1}\eta\) and
\(\eta_2=\mathcal T_{c\mu}\eta_1\). Then
\begin{equation}\label{eq:mt:cayley-data}
  \frac{\eta_1+\eta_2}{2}=\eta,\qquad
  \frac{\eta_1-\eta_2}{2}=\mathcal D(\mu)\eta .
\end{equation}
By \eqref{eq:analytic-reciprocity},
\(\mathcal T_{-c\mu}=\mathcal T_{c\mu}^{-1}\).
For parameter \(-\mu\), the ordered pair
\((\eta_2,\eta_1)\) therefore has the same half-sum and the opposite
half-difference. Applying \eqref{eq:mt:cayley-data} to this pair
gives
\begin{equation}\label{eq:mt:cayley-oddness}
  \mathcal D(-\mu)=-\mathcal D(\mu).
\end{equation}

Let \(\mathcal D_n=\mathcal D^{(n)}(0)/n!\).
By Lemma~\ref{lem:analytic-local-composition} and
\eqref{eq:analytic-cayley-inverse-series}, \(\mathcal D_n\) has the
scale representation \eqref{eq:analytic-scale-coefficient}.
Equivalently, on input \(\delta_Z\) with \(Z\in I\), its output
has the atom \(Z^{-n}r_n^{\mathrm{Cay}}\delta_Z\) and, in the coordinate
\(\lambda=z/Z\), the density \(Z^{-n}H_n^{\mathrm{Cay}}(\lambda)\,d\lambda\)
for \(\lambda Z\in I\). The coefficient measures are independent
of the choice of \(I\) before restriction to \(\lambda Z\in I\),
since they come from \eqref{eq:analytic-composition-measure} in
the finite products of \eqref{eq:analytic-cayley-inverse-series}.
The density is analytic near \(\lambda=1\)
by \eqref{eq:analytic-density-trace} and
\eqref{eq:analytic-composition-density}. We first compute these two
coefficients and then apply
\eqref{eq:analytic-energy-conversion}.

\subsection{Identification of the endpoint coefficients}

Fix \(Z>0\) and set \(I_Z=[L,Z]\), choosing \(L/Z<1\)
sufficiently close to \(1\). In \eqref{eq:mt:cayley-data}, we
take \(I=I_Z\) and \(\eta=\delta_Z\). For \(w\in I_Z\), we let
\(W_{\varepsilon,w}(dz,y)\) be the two-component measure that solve
\eqref{eq:analytic-scale-system} on \(I_Z\) with the first boundary
measure \(\delta_w\). The solution used here is specified by
the atom and density from \eqref{eq:analytic-density-coefficients}.
In the original scale variable, they are given by
\begin{equation}\label{eq:mt:stable-atom-field}
\begin{aligned}
  W_{\varepsilon,w}(dz,y)
   &=A_\varepsilon(w,y)\delta_w(dz)
       +\mathbf 1_{\{z<w\}}\Psi_\varepsilon(z,w,y)\,dz,\\
  A_\varepsilon(w,y)&=a_{\varepsilon/w}(wy),\\
  \Psi_\varepsilon(z,w,y)
   &=\frac1w\sum_{j=0}^{\infty}
          (1-z/w)^j w_{\varepsilon/w,j}(wy).
\end{aligned}
\end{equation}
Here, \(a_\nu\) is the normalized atom in the proof of
Lemma~\ref{lem:analytic-weak}. The factor \(1/w\) converts the
density in \(z/w\) to a density in \(z\).
The bounds in \eqref{eq:analytic-density-polynomial-form} and
\eqref{eq:analytic-density-majorant} give normal convergence of
the density series and its \(y\)-derivatives on bounded \(y\)-sets,
for \(L/Z\) close enough to \(1\) and \(\varepsilon\) small.
The same estimates give holomorphy in the width variables near
the real triangle \(L\le z\le w\le Z\).
Its second boundary measure is
\(\mathcal T_\varepsilon\delta_w\) by
\eqref{eq:analytic-density-trace} and
\eqref{eq:analytic-local-scale-transfer}.

Define the field with the first boundary measure \(\eta_1\) by
\begin{equation}\label{eq:mt:stable-superposition}
  W(B,y;\mu)=\int_{I_Z}W_{c\mu,w}(B,y)\,d\eta_1(w),
  \qquad B\subset I_Z\ \text{Borel}.
\end{equation}
The bounds for \eqref{eq:mt:stable-atom-field} justify
differentiation in \(y\) and Fubini in the right primitive of
\eqref{eq:analytic-scale-system}. Hence, \(W\) solves that equation
with \(\varepsilon=c\mu\), and its two measures at \(y=0\) are
\(\eta_1\) and \(\eta_2\).
For \(x\in\mathbb C\) define
\begin{equation}\label{eq:mt:truncated-transform}
\begin{aligned}
  F(x,y;\mu)
    &=\begin{pmatrix}F_1(x,y;\mu)\\F_2(x,y;\mu)\end{pmatrix}
      =\int_{I_Z} e^{-zx}W(dz,y;\mu),\\
  U&=\frac{F_1+F_2}{2},\qquad V=\frac{F_1-F_2}{2}.
\end{aligned}
\end{equation}
For \(x=\xi^2/2\) with \(\xi\in\mathbb R\), \(F\) is the cosine
transform of the Gaussian mixture with width measure \(W\),
divided by \(\sqrt{\pi/2}\), since
\(\mathcal C b_z(\xi)=\sqrt{\pi/2}\,e^{-z\xi^2/2}\).
In particular, \eqref{eq:mt:cayley-data} gives
\begin{equation}\label{eq:mt:transformed-boundary}
  U(x,0;\mu)=e^{-Zx},\qquad
  V(x,0;\mu)=\int_{I_Z} e^{-zx}\,d(\mathcal D(\mu)\delta_Z)(z).
\end{equation}

For \(x\ne0\) and any finite measure \(\eta\) on \(I_Z\),
Fubini's identity gives
\[
  \int_L^Z e^{-zx}\int_{[z,Z]}d\eta(w)\,dz
  =\frac1x\int_{I_Z}(e^{-Lx}-e^{-wx})\,d\eta(w).
\]
In the transform of \eqref{eq:analytic-scale-system}, the
width multiplier becomes \(-\partial_x\) by differentiation
in \eqref{eq:mt:truncated-transform}. The identity for the right
primitive then gives
\begin{equation}\label{eq:mt:truncated}
  (I_2-dyK/x)F_y
  =-\varepsilon\sigma_z F+cKF_x
     -\frac{dy}{x}K e^{-Lx}F_y(0,y;\mu),
\end{equation}
where \(I_2\) is the identity on \(\mathbb C^2\), and the \(0\)
in \(F_y(0,y;\mu)\) means \(x=0\).

We use expansions at each fixed Taylor order in \(\mu\).
Write \(a_0(y;\mu)\delta_Z+h(z,y;\mu)\,dz\) for the atom and
the density of \(W\), with this notation interpreted coefficientwise.
Repeated integration by parts gives
\begin{equation}\label{eq:mt:physical-endpoint}
  F(x,y;\mu)\sim e^{-Zx}
     \left(a_0(y;\mu)
      -\sum_{j=0}^{\infty}x^{-j-1}\partial_z^j h(Z,y;\mu)\right),
       \qquad x\longrightarrow-\infty .
\end{equation}
All powers in \eqref{eq:mt:physical-endpoint} are powers of \(x\).
The endpoint \(L<Z\) contributes terms exponentially small
relative to \(e^{-Zx}\). After retaining the density terms
through \(x^{-p}\), the remaining integral is
\(O(e^{-Zx}|x|^{-p-1})\) on bounded real \(y\)-sets, by boundedness
of the \(p\)-th width derivative. Integration by parts applied
to the transforms of \(-zW\) and \(\partial_y W\) gives the
termwise \(x\)- and \(y\)-derivatives of
\eqref{eq:mt:physical-endpoint}.

For later use, the \(\mu^n\) coefficient of every coefficient
of \(e^{-Zx}x^{-j}\) in \eqref{eq:mt:physical-endpoint} is
\(e^{-cZy}\) times a vector polynomial in \(y\).
To see this, write the first boundary measure as
\(\eta_1=\alpha(\mu)\delta_Z+p(z;\mu)\,dz\), coefficientwise.
Its density is analytic near \(Z\) by
\eqref{eq:analytic-cayley-inverse-series} and
\eqref{eq:analytic-composition-density}.
The density in \eqref{eq:mt:stable-superposition} is then
\begin{equation}\label{eq:mt:superposed-density}
  h(z,y;\mu)=\alpha(\mu)\Psi_\varepsilon(z,Z,y)
        +p(z;\mu)A_\varepsilon(z,y)
        +\int_z^Z p(w;\mu)\Psi_\varepsilon(z,w,y)\,dw .
\end{equation}
In the last integral, we use \(w=z+\theta(Z-z)\),
\(0\le\theta\le1\). Each derivative at \(z=Z\) depends on
finitely many derivatives at \(z=w=Z\).
By \eqref{eq:mt:stable-atom-field} and
\eqref{eq:analytic-density-polynomial-form}, these derivatives
are obtained by differentiating polynomials in \(y\) times
\(e^{-w m(\varepsilon/w)y}\), then setting \(w=Z\).
Taking any Taylor coefficient in \(\mu\) of the resulting
expressions gives \(e^{-cZy}\) times a polynomial in \(y\),
since \(m(0)=c\). The atom in \eqref{eq:mt:stable-superposition}
has the same property.

We construct an auxiliary solution of the homogeneous part of
\eqref{eq:mt:truncated}, as a formal series in \(\mu\). If its
two channels are written as \(U^{\mathrm{aux}}+V^{\mathrm{aux}}\)
and \(U^{\mathrm{aux}}-V^{\mathrm{aux}}\), then the homogeneous
equations are the following:
\[
\begin{aligned}
  (1-dy/x)\partial_y U^{\mathrm{aux}}
    &=c\partial_x U^{\mathrm{aux}}-\varepsilon V^{\mathrm{aux}},\\
  (1+dy/x)\partial_y V^{\mathrm{aux}}
    &=-c\partial_x V^{\mathrm{aux}}-\varepsilon U^{\mathrm{aux}}.
\end{aligned}
\]
For \(a>0\) and \(0\le b\le a\), we use the coordinates
\begin{equation}\label{eq:mt:characteristic-coordinates}
  x=\frac{(a+b)^3}{16},\qquad
  y=\frac{(a+b)^2(a-b)}{16\sqrt3}.
\end{equation}
Since \(c=3\sqrt3\) and \(d=2\sqrt3\), the chain rule gives
\[
\begin{aligned}
  \partial_b&=\frac{(a+b)^2}{16\sqrt3}
          \bigl(c\partial_x-(1-dy/x)\partial_y\bigr),\\
  \partial_a&=\frac{(a+b)^2}{16\sqrt3}
          \bigl(c\partial_x+(1+dy/x)\partial_y\bigr).
\end{aligned}
\]
Consequently, the equations in \((a,b)\) are
\begin{equation}\label{eq:mt:goursat}
  \partial_b U^{\mathrm{aux}}=\frac{3\mu}{16}(a+b)^2V^{\mathrm{aux}},
  \qquad
  \partial_a V^{\mathrm{aux}}=-\frac{3\mu}{16}(a+b)^2U^{\mathrm{aux}}.
\end{equation}
We set \(U^{\mathrm{aux}}=\sum_{n\ge0}\mu^n U_n\) and
\(V^{\mathrm{aux}}=\sum_{n\ge0}\mu^n V_n\). We impose
\(U^{\mathrm{aux}}(a,a)=e^{-Za^3/2}\) and
\(\lim_{a\to\infty}V_n(a,b)=0\) for each fixed \(b\) and \(n\).
At order zero, this gives \(U_0(a,b)=e^{-Za^3/2}\) and \(V_0=0\).
For \(n\ge1\), integrating \eqref{eq:mt:goursat} with these
conditions gives
\begin{equation}\label{eq:mt:goursat-recursion}
\begin{aligned}
  U_n(a,b)&=\frac{3}{16}\int_a^b (a+t)^2 V_{n-1}(a,t)\,dt,\\
  V_n(a,b)&=\frac{3}{16}\int_a^\infty(t+b)^2 U_{n-1}(t,b)\,dt.
\end{aligned}
\end{equation}
Thus, \(U_n=0\) for odd \(n\), and \(V_n=0\) for even \(n\).

For \(n\ge1\), the coefficient in the remaining channel is
\begin{equation}\label{eq:mt:goursat-integral}
  \int_a^\infty \widetilde P_n(a,b,s)e^{-Zs^3/2}\,ds,
\end{equation}
where \(\widetilde P_1(a,b,s)=(3/16)(s+b)^2\).
For even \(n\ge2\) the kernel is
\((3/16)\int_a^b(a+t)^2\widetilde P_{n-1}(a,t,s)\,dt\),
and for odd \(n\ge3\) it is
\((3/16)\int_a^s(t+b)^2\widetilde P_{n-1}(t,b,s)\,dt\).
These formulas follow from \eqref{eq:mt:goursat-recursion} by
substitution and, in the odd case, Fubini. Inductively, the kernels
are polynomials, so the exponential in \eqref{eq:mt:goursat-integral}
ensures absolute convergence at every step and gives the imposed
limit of \(V_n\) for fixed \(b\).
\(\widetilde P_n\) is homogeneous of degree \(3n-1\).
Moreover, when it is expressed in \(a,s-a,b-a\), every monomial
has a total degree of at least \(n-1\) in \(s-a,b-a\).
Indeed, after writing \(t=a+\tau\), the previous differences
are linear in \(s-a,b-a,\tau\), and integration in \(\tau\) from
\(0\) to \(b-a\) or \(s-a\) increases their total degree
by at least one.

Inverting \eqref{eq:mt:characteristic-coordinates} for \(x>0\)
gives \(a=(2x)^{1/3}(1+\sqrt3\,y/x)\) and
\(b=(2x)^{1/3}(1-\sqrt3\,y/x)\). In particular,
\[
  a^3/2=x+cy+9y^2/x+3\sqrt3\,y^3/x^2 .
\]
In \eqref{eq:mt:goursat-integral}, we set \(s=a(1+v)^{1/3}\).
The result is \(e^{-Za^3/2}(a^{3n}/3)\) times the Laplace integral
with parameter \(Za^3/2\) and amplitude
\[
  (1+v)^{-2/3}
    \widetilde P_n\bigl(1,b/a,(1+v)^{1/3}\bigr).
\]
The amplitude is analytic near \((b/a,v)=(1,0)\).
Its Taylor monomials \((b/a-1)^r v^k\) have \(r+k\ge n-1\),
by the degree property above. Since \(b/a-1=O(x^{-1})\),
the contribution of such a monomial after Laplace integration
and multiplication by \(a^{3n}\) has order \(x^{n-r-k-1}\),
which is nonpositive. Thus, the nonzero coefficient of order
\(n\) has the following expansion:
\begin{equation}\label{eq:mt:topaux}
  e^{-Zx-cZy}\sum_{j=0}^\infty x^{-j}p_{j,n}(y),
  \qquad x\longrightarrow+\infty ,
\end{equation}
where \(p_{j,n}\) are polynomials in \(y\).
The order-zero term \(U_0\) has the same form by the formula
for \(a^3/2\).

For the uniform remainder in \eqref{eq:mt:topaux}, we take bounded
complex \(y\) and \(x\) in a sufficiently small closed sector
about the positive real axis, using the branch of
\((2x)^{1/3}\) positive for \(x>0\). Then
\(\Re(Za^3/2)\ge c_1|x|\) for large \(|x|\) and some \(c_1>0\).
Taylor expansion of the amplitude on a fixed interval
\(0\le v\le v_0\), followed by
\(\int_0^\infty v^k e^{-(Za^3/2)v}\,dv=k!(Za^3/2)^{-k-1}\),
gives Watson's expansion
\cite[Sections~2.3(ii) and~2.4(i)]{NISTDLMF}.
A Taylor remainder of a total degree \(M+1\) is bounded by
\(C(|x|^{-1}+v)^{M+1}\) on this interval. After integration
and multiplication by \(a^{3n}\), it is
\(O(|x|^{n-M-2})\) relative to \(e^{-Za^3/2}\).
The part \(v\ge v_0\) is exponentially small because the
amplitude has polynomial growth. These estimates give the
expansion to any finite order. Applying Cauchy's estimates
to the remainders after factoring out \(e^{-Zx-cZy}\)
on smaller sectors and \(y\)-disks justifies termwise
\(x\)- and \(y\)-differentiation.

\begin{lemma}\label{lem:mt:endpoint-matching}
In the original two components, the formal coefficients of
\(\mu^n e^{-Zx}x^{-j}\) in \eqref{eq:mt:physical-endpoint}
and in the auxiliary expansion \eqref{eq:mt:topaux} agree
for all integers \(j,n\ge0\).
\end{lemma}

\begin{proof}
Write both expansions in the common form
\(e^{-Zx}\sum_{j\ge0}x^{-j}a_j(y;\mu)\), using
\((U^{\mathrm{aux}}+V^{\mathrm{aux}},
U^{\mathrm{aux}}-V^{\mathrm{aux}})^\top\) for the auxiliary
field. Substituting into \eqref{eq:mt:truncated} gives
\begin{equation}\label{eq:mt:toprec}
  a_j'=(-\varepsilon\sigma_z-cZK)a_j
      +dyK a_{j-1}'-c(j-1)K a_{j-1},\qquad a_{-1}=0.
\end{equation}
For the physical expansion, the term involving \(e^{-Lx}\)
in \eqref{eq:mt:truncated} does not contribute to any power
of \(x^{-1}\) as \(x\to-\infty\). For the auxiliary expansion,
this term is absent by construction.
Both arrays have the half-sum boundary value \(e^{-Zx}\), by
\eqref{eq:mt:transformed-boundary} and the condition on
\(U^{\mathrm{aux}}(a,a)\).

For either array, we write
\(a_j(y;\mu)=e^{-cZy}\sum_{n\ge0}\mu^n\mathbf p_{j,n}(y)\),
where \(\mathbf p_{j,n}\) is a polynomial vector. Put
\(\mathbf p_{j,n}=0\) if either index is negative.
By \eqref{eq:mt:toprec}, these vectors satisfy
\begin{equation}\label{eq:mt:polynomial-recurrence}
\begin{aligned}
 \bigl(\partial_y+cZ(K-I_2)\bigr)\mathbf p_{j,n}
  &=-c\sigma_z\mathbf p_{j,n-1}
    +dyK(\partial_y-cZ)\mathbf p_{j-1,n}\\
  &\quad-c(j-1)K\mathbf p_{j-1,n}.
\end{aligned}
\end{equation}
All terms on the right have smaller \(j+n\).
In half-sum and half-difference coordinates, the two operators
on the left are \(\partial_y\) and \(\partial_y-2cZ\),
respectively. The latter is invertible on polynomials.
In the half-sum coordinate, the value at \(y=0\) is \(1\)
for \((j,n)=(0,0)\) and \(0\) otherwise, which determines the
constant of integration. Thus, \eqref{eq:mt:polynomial-recurrence}
determines the same polynomial vectors for both arrays,
by induction on \(j+n\).
\end{proof}

\subsection{The auxiliary wall kernel and the Cayley width coefficients}

Let \(n=2m+1\). The recursion \eqref{eq:mt:goursat-recursion}
gives the wall value
\begin{equation}\label{eq:mt:wall-kernel}
 \begin{aligned}
 V_n(a,a)&=\left(\frac{3}{16}\right)^n
   \int_a^\infty K_n(a,s)e^{-Zs^3/2}\,ds,\\
 K_n(a,s)&=\sum_{D=0}^{3n-1}R_{n,D}a^Ds^{3n-1-D}.
 \end{aligned}
\end{equation}
For \(m=0\) the kernel is \(K_1(a,s)=(a+s)^2\).
For \(m\geq1\), we take \(A_1,\ldots,A_m\) as the successive
intermediate first coordinates in the recursion, and
\(B_1,\ldots,B_m\) as the intermediate second coordinates.
The first coordinates increase from \(a\) towards \(s\).
The second coordinate at step \(i\) ranges between its previous
value and \(A_i\), beginning at \(a\). Reversing the limits of
those \(m\) integrals gives the sign \((-1)^m\).
Put
\[
 A_i=a+(s-a)u_i,\qquad B_i=a+(s-a)v_i,\qquad A_{m+1}=s.
\]
After changing the order of integration to make \(s\) the
outer variable, the intermediate domain is
\[
 \begin{aligned}
 &0\leq u_1\leq\cdots\leq u_m\leq1,
 \qquad 0\leq v_1\leq\cdots\leq v_m\leq1,\\
 &v_i\leq u_i\quad(1\leq i\leq m).
 \end{aligned}
\]
The kernel \(K_n(a,s)\) is \((-1)^m(s-a)^{2m}\) times the
integral on this domain of
\[
 (A_1+a)^2\prod_{i=1}^m(A_i+B_i)^2(A_{i+1}+B_i)^2.
\]
The product and the Jacobian give a total degree
\(2(2m+1)+2m=3n-1\), and the integral is a polynomial in \(a,s\).
Each change of order is justified by absolute convergence, since
the polynomial weights are bounded by a power of \(s\) for
\(a\leq A_i,B_i\leq s\) and the exterior integral has the factor
\(e^{-Zs^3/2}\).

The same formula shows that \(K_n\) is divisible by
\((s-a)^{n-1}\). To see its symmetry, exchange \(a\) and \(s\)
and change variables by
\[
 (u_i,v_i)\longmapsto
 (1-v_{m+1-i},1-u_{m+1-i}),\qquad 1\leq i\leq m.
\]
This is a measure-preserving involution of the ordered domain.
Under the two changes together, \(A_i\) and \(B_i\) become
\(B_{m+1-i}\) and \(A_{m+1-i}\), respectively, and
\(A_{m+1}\) becomes \(a\). The factors in the product are
therefore reversed, including its initial and final factors.
The even power \((s-a)^{2m}\) is unchanged. Hence,
\begin{equation}\label{eq:mt:wall-symmetry}
 K_n(a,s)=K_n(s,a),\qquad
 R_{n,D}=R_{n,3n-1-D}\quad(0\leq D\leq3n-1).
\end{equation}

Set
\[
 \gamma_n=\frac{2^n}{3}\left(\frac3{16}\right)^n,\qquad
 P_n(\lambda)=\sum_{D=0}^{3n-1}
              R_{n,D}\lambda^{n-1-D/3}.
\]
On the wall \(x=a^3/2\), the substitution \(s=a\lambda^{1/3}\)
gives
\[
 V_n(a,a)=\gamma_n x^n
             \int_1^\infty P_n(\lambda)e^{-Zx\lambda}\,d\lambda.
\]
The factor \((s-a)^{n-1}\) in \(K_n\) implies that \(P_n\) vanishes
to order at least \(n-1\) at \(\lambda=1\). When \(x>0\), integrating
by parts \(n\) times therefore gives
\[
 V_n(a,a)=Z^{-n}\gamma_n\left[
   P_n^{(n-1)}(1)e^{-Zx}+
   \int_1^\infty P_n^{(n)}(\lambda)e^{-Zx\lambda}\,d\lambda
   \right].
\]
All boundary terms at infinity vanish by exponential decay.

Write the coefficient of \(\mu^n\) in the physical wall transform
\(V(x,0)\), in fractional widths \(\lambda=z/Z\), as
\[
 Z^{-n}\left[
 r_n^{\mathrm{Cay}}e^{-Zx}+
 \int_{L/Z}^1 H_n^{\mathrm{Cay}}(\lambda)
                         e^{-Zx\lambda}\,d\lambda\right].
\]
For \(x\to+\infty\), expand the auxiliary integral at its lower
endpoint \(\lambda=1\). Factoring out \(e^{-Zx}\), the successive
contributions are
\[
 Z^{-n}\gamma_nP_n^{(n+j)}(1)(Zx)^{-j-1},\qquad j\geq0.
\]
For \(x\to-\infty\), the physical integral is expanded at its
upper endpoint \(\lambda=1\). By \eqref{eq:mt:physical-endpoint},
the corresponding contributions are
\[
 -Z^{-n}(H_n^{\mathrm{Cay}})^{(j)}(1)(Zx)^{-j-1},\qquad j\geq0.
\]
The minus sign results from evaluating
\(-e^{-Zx\lambda}/(Zx)\) at the upper limit. Lemma~\ref{lem:mt:endpoint-matching} identifies the atom
coefficients and equates all these terms. The physical density is analytic
near \(1\), so the equality of its derivatives gives the local identity
\begin{equation}\label{eq:mt:physical-width}
 r_n^{\mathrm{Cay}}=\gamma_n P_n^{(n-1)}(1),\qquad
 H_n^{\mathrm{Cay}}(\lambda)=-\gamma_nP_n^{(n)}(\lambda).
\end{equation}
The even orders vanish by \eqref{eq:mt:cayley-oddness}.

\subsection{The signed energy matrix}

\begin{proposition}\label{prop:moments}
There exists \(\lambda_0\in(\lambda_*,1)\) such that the following
holds on every interval \(J=[a,a+\ell]\subset(0,\infty)\) with
\(a/(a+\ell)>\lambda_0\). We choose the scale interval \(I\) as in
\eqref{eq:analytic-composition-intervals}. We write \(D_n\) for the
energy operator corresponding to the width coefficient \(\mathcal D_n\),
so that \(\mathfrak E_J(\mathcal D(\mu))=\sum_{n\ge1}\mu^n D_n\).
The even coefficients are zero. For odd \(n\), \(D_n\) is the sum of a
differential operator \(L_n=\sum_{k=0}^n a_{n,k}q^{k-n}\partial_q^k\)
and a right-Volterra integral operator with kernel
\(\sum_{i+j=n+1}b_{ij}q^{-i}s^{-j}\) on \(q<s\). The coefficients
are real, \(b_{ij}=b_{ji}\), and \(L_n\) is formally skew-adjoint
in \(L^2(dq)\).

For \(f\in C_c^\infty(a,a+\ell)\), extended by zero outside \(J\),
let \(m_i(f)=\int_0^\infty q^{-i}f(q)\,dq\) for \(i\ge1\).
Then, with the sums taken over the positive indices \(i,j\), we have
\begin{equation}\label{eq:mt:signed-moments}
 \begin{aligned}
  -\operatorname{Re}\langle f,D_n f\rangle
   &=\sum_{i+j=n+1}G_{ij}\overline{m_i(f)}m_j(f),\\
  G_{ij}&=d_i d_j R_{n,3i-2},\qquad
  d_i=\frac{(3i-2)!}{6\sqrt2\,36^{i-1}(i-1)!},
                  \qquad n\ \text{odd}.
 \end{aligned}
\end{equation}
The pairing is in \(L^2(J,dq)\). We set \(G_{ij}=0\) when \(i+j\) is odd.
\end{proposition}

\begin{proof}
The vanishing of the even coefficients follows from
\eqref{eq:mt:cayley-oddness}. Take
\(\max\{\lambda_*,(1+\theta_0)^{-1}\}<\lambda_0<1\), with
\(\theta_0\) from Lemma~\ref{lem:heat}, so that the intervals in
the statement also satisfy \(\ell<\theta_0 a\). By
\eqref{eq:analytic-density-trace} and
\eqref{eq:analytic-density-majorant}, the density coefficients
of \(\mathcal T_\varepsilon\) are analytic in a neighborhood of
\([\lambda_0,1]\). At each order, the Cayley density is a finite
sum of coefficient products by
\eqref{eq:analytic-cayley-inverse-series}. Formula
\eqref{eq:analytic-composition-density} gives analyticity on
a neighborhood of the same real interval for each product.
Thus, the identity \eqref{eq:mt:physical-width} extends to
\([\lambda_0,1]\) at every order.

Let \(J=[a,a+\ell]\), with \(a>0\) and \(a/(a+\ell)>\lambda_0\).
For \(q\in J\) and \(\lambda<\lambda_0\), the argument \(q/\lambda\)
lies to the right of \(J\). For \(f\in C_c^\infty(a,a+\ell)\),
extend \(f\) by zero and put \(u(q)=q^{1/3}f(q)\). The conversion
\eqref{eq:analytic-energy-conversion} and the composition rule
\eqref{eq:analytic-local-composition} give
\begin{equation}\label{eq:mt:energy}
 D_n f(q)=(-2)^n q^{-1/3}\left[
    r_n^{\mathrm{Cay}}u^{(n)}(q)
    +\int_{\lambda_0}^1
      \lambda^{-1/3}H_n^{\mathrm{Cay}}(\lambda)
                    u^{(n)}(q/\lambda)\,d\lambda
                    \right],\qquad q\in J.
\end{equation}
Extend the finite power expression
\(H_n^{\mathrm{Cay}}=-\gamma_nP_n^{(n)}\) to \(0<\lambda\leq1\),
and let \(D_n^{\mathrm{alg}}\) denote the formula
\eqref{eq:mt:energy} with this expression and lower limit zero.
It is defined on \(C_c^\infty(0,\infty)\), and its value on \(J\)
coincides with \(D_n f\) for the given tests by the support condition.

For a term \(h\lambda^{-\kappa/3}\) in the extended density,
the substitution \(s=q/\lambda\) gives the contribution
\[
 (-2)^n h q^{(1-\kappa)/3}
     \int_q^\infty s^{(\kappa-5)/3}u^{(n)}(s)\,ds .
\]
Integrating \(n\) times by parts yields the interior kernel
\begin{equation}\label{eq:mt:monomial-kernel}
  2^n h\bigl((\kappa-5)/3\bigr)_{\underline n}
             q^{(1-\kappa)/3}s^{(\kappa-4)/3-n},
             \qquad q<s,
\end{equation}
where \((v)_{\underline n}=\prod_{j=0}^{n-1}(v-j)\).
The endpoint at infinity gives zero by compact support. Each
term at \(s=q\) is a constant times
\(q^{-4/3-j}u^{(n-1-j)}(q)\), with \(0\leq j<n\).
Expanding \(u=q^{1/3}f\) by the product rule gives monomials
\(q^{k-n}\partial_q^k f\). The atom term in
\eqref{eq:mt:energy} has the same homogeneous form.

The term indexed by \(D\) in \(P_n\) gives the density term
\[
 -\gamma_n R_{n,D}(n-1-D/3)_{\underline n}\lambda^{-1-D/3}.
\]
For \(D\equiv0\pmod3\), the falling factorial vanishes.
For \(D=3i-1\), the factor in \eqref{eq:mt:monomial-kernel}
is \((i-1)_{\underline n}=0\), so only differential terms remain.
For \(D=3i-2\), put \(j=n+1-i\). Here \(\kappa=D+3=3i+1\),
so the two powers in \eqref{eq:mt:monomial-kernel} are
\(q^{-i}s^{-j}\). The coefficient is
\[
 b_{ij}=-2^n\gamma_n R_{n,3i-2}
       (i-4/3)_{\underline n}(j-4/3)_{\underline n}.
\]
The reflection \(D\mapsto 3n-1-D\) sends \(3i-2\) to
\(3j-2\), so \eqref{eq:mt:wall-symmetry} gives \(b_{ij}=b_{ji}\).
If \(g_i=\Gamma(i-1/3)/\Gamma(2/3-i)\), then \(i+j=n+1\) gives
\[
 (i-4/3)_{\underline n}(j-4/3)_{\underline n}=g_i g_j .
\]
In fact, the denominator in the gamma ratio for the first falling
factorial is \(\Gamma(2/3-j)\), and conversely for the second.
The recurrence for \(\Gamma\) \cite[(5.5.1)]{NISTDLMF} gives
\(g_1=-1/3\) and
\(g_{i+1}=-(i^2-1/9)g_i\). Hence \(\operatorname{sgn}g_i=(-1)^i\),
and \(g_i g_j=|g_i||g_j|\) because \(i+j\) is even. Using
\(2^{n-1}\gamma_n=(3/4)^n/6\), we obtain
\begin{equation}\label{eq:mt:matching}
 G_{ij}=-\frac{b_{ij}}2=d_i d_j R_{i+j-1,3i-2},
 \qquad
 d_i=\frac{(3/4)^{i-1/2}|g_i|}{\sqrt6}
     =\frac{(3i-2)!}{6\sqrt2\,36^{i-1}(i-1)!}.
\end{equation}
The last two formulas for \(d_i\) have the same value
\(1/(6\sqrt2)\) at \(i=1\) and the same successive ratio
\((9i^2-1)/12\).

To check the formal adjoint of \(L_n\), we compute the homogeneous
Mellin multiplier of \(D_n^{\mathrm{alg}}\). For the power
\(f(q)=q^{-\rho}\) with \(\Re\rho\) large, the integrals converge
and the output is a scalar multiple of \(q^{-\rho-n}\).
Put \(p=\rho+n-2/3\). The scalar is
\[
 (-2)^n(1/3-\rho)_{\underline n}
  \left[r_n^{\mathrm{Cay}}
        -\gamma_n\int_0^1\lambda^pP_n^{(n)}(\lambda)\,d\lambda
  \right].
\]
The boundary values \(P_n^{(j)}(1)\) vanish for \(j<n-1\).
For \(\Re\rho\) large, the lower boundary terms at zero vanish as
well. Thus, the \(n\)-fold integration by parts is
\[
\begin{aligned}
 \int_0^1\lambda^pP_n^{(n)}(\lambda)\,d\lambda
 &=P_n^{(n-1)}(1)\\
 &\quad+(-1)^n(p)_{\underline n}
         \int_0^1\lambda^{p-n}P_n(\lambda)\,d\lambda .
\end{aligned}
\]
The first term cancels the atom by \eqref{eq:mt:physical-width}.
The multiplier of the algebraic extension is therefore the rational
function
\begin{equation}\label{eq:mt:mellin-multiplier}
 -2^n\gamma_n(1/3-\rho)_{\underline n}
          (\rho+n-2/3)_{\underline n}
     \sum_{D=0}^{3n-1}
       \frac{R_{n,D}}{\rho+n-2/3-D/3}.
\end{equation}
This is odd under \(\rho\mapsto1-n-\rho\). The two falling
factorials exchange, and relabeling \(D\) by \(3n-1-D\) changes
the sign of the denominator while preserving the coefficient.
The Volterra multiplier \(\sum_{i+j=n+1}b_{ij}/(\rho+j-1)\)
is odd under the same reflection, by symmetry of \(b_{ij}\).
The difference is the polynomial multiplier of \(L_n\), so it
also changes sign under this reflection.

The formal adjoint of \(q^{k-n}\partial_q^k\) has multiplier
\[
 (-1)^k(k-n-\rho)_{\underline k}
    =(n+\rho-1)_{\underline k},
\]
the reflection of the original multiplier
\((-\rho)_{\underline k}\). These polynomials are linearly
independent as \(k\) varies, so oddness implies that
\(L_n^*=-L_n\) formally on compact smooth tests. Consequently,
the differential term has zero real quadratic form. The real
part of the integral over \(q<s\) is one half of the integral
over all \((q,s)\), by conjugating and interchanging \(q,s\).
The latter integral is
\(\sum_{i+j=n+1} b_{ij}\overline{m_i(f)}m_j(f)\).
Applying \eqref{eq:mt:matching} gives
\eqref{eq:mt:signed-moments}.
\end{proof}

At first order, \(K_1(a,s)=(a+s)^2\) gives
\(P_1(\lambda)=1+2\lambda^{-1/3}+\lambda^{-2/3}\).
Hence \eqref{eq:mt:physical-width} yields
\(r_1^{\mathrm{Cay}}=1/2\) and
\(H_1^{\mathrm{Cay}}(\lambda)
 =(\lambda^{-4/3}+\lambda^{-5/3})/12\).
For the tests in Proposition~\ref{prop:moments}, one integration by parts
in \eqref{eq:mt:energy} gives
\[
 D_1f(q)=-f'(q)-\frac{1}{18q}\int_q^\infty\frac{f(s)}s\,ds,
 \qquad
 -\Re\langle f,D_1f\rangle=\frac{|m_1(f)|^2}{36}.
\]
Thus, the first diagonal entry in \eqref{eq:mt:signed-moments}
is \(G_{11}=1/36\).

\section{Unbounded positive index of the signed energy matrix}
\label{sec:positive}

\begin{proposition}\label{prop:positive}
For each integer \(r\ge1\), let \(G^{(r)}=(G_{ij})_{1\le i,j\le r}\)
be the leading \(r\times r\) principal submatrix of the real symmetric
matrix \(G\) in Proposition~\ref{prop:moments}. For every integer
\(M\ge1\), there exists \(r\) such that \(G^{(r)}\) has at least
\(M\) strictly positive eigenvalues, counted with multiplicity.
\end{proposition}

\begin{proof}
For \(i,j\ge0\), set
\[
 \nu_j=6j+1,\qquad s_i=2i+\tfrac23,\qquad
 N_{ij}=2(i+j)+1,\qquad R^{\mathrm{odd}}_{ij}=R_{N_{ij},\nu_j}.
\]
Since \(\nu_i+\nu_j=3N_{ij}-1\), the symmetry
\eqref{eq:mt:wall-symmetry} gives
\(R_{N_{ij},\nu_i}=R_{N_{ij},\nu_j}\). Therefore, formula
\eqref{eq:mt:matching} yields
\begin{equation}\label{eq:mt:odd-block}
 G_{2i+1,2j+1}=d_{2i+1}d_{2j+1}R^{\mathrm{odd}}_{ij}.
\end{equation}
For an array \(B\) indexed by nonnegative integers, write
\(B_{[0,L]}=(B_{ij})_{0\le i,j\le L}\). By
\eqref{eq:mt:odd-block}, the odd-indexed principal submatrix
of \(G^{(2L+1)}\) is congruent to \(R^{\mathrm{odd}}_{[0,L]}\)
by an invertible diagonal matrix.

\medskip
In the characteristic recursion \eqref{eq:mt:goursat-recursion},
we use the boundary datum \(a^{-3S}\) in place of \(e^{-Za^3/2}\),
with \(S\in\mathbb C\). We divide the coefficient of \(\mu^n\)
by \((3/16)^n\). In the \(U\) component for even \(n\) and
the \(V\) component for odd \(n\), we write the resulting
coefficient as \(a^{3n-3S}f_n(S,x)\), where \(x=b/a\).
This scaling follows by changing the integration variable
in \eqref{eq:mt:goursat-recursion} to \(t/a\).
With \(w(x)=(1+x)^2\), the recurrence is
\begin{equation}\label{eq:mt:mellin-recursion}
\begin{aligned}
 f_0(S,x)&=1,\\
 f_{2\ell}(S,x)&=\int_1^x w(t)f_{2\ell-1}(S,t)\,dt,
   &&\ell\ge1,\\
 \bigl(x\partial_x+3(S-n)\bigr)f_n(S,x)
   &=w(x)f_{n-1}(S,x),
   && n\ge1\ \text{odd}.
\end{aligned}
\end{equation}
The odd-stage inverse is determined by the integral from \(a\)
to \(\infty\) in \eqref{eq:mt:goursat-recursion}. Indeed, a monomial
\(x^p\) in the numerator leads to the integral
\[
 \int_a^\infty t^{3n-3S-1}(b/t)^p\,dt
 =\frac{a^{3n-3S}(b/a)^p}{p+3(S-n)}.
\]
For every fixed \(N\), these integrals converge absolutely through
order \(N\) when \(\Re S>N\). The formulas then define \(f_n\)
as a polynomial in \(x\) with rational coefficients in \(S\).

The polynomial kernel in \eqref{eq:mt:wall-kernel} is determined
by the characteristic integrations, so the same kernel applies
when the Gaussian boundary datum is replaced by \(s^{-3S}\).
Since
\[
 \int_a^\infty a^D s^{3n-1-D-3S}\,ds
   =\frac{a^{3n-3S}}{3(S-n)+D}
\]
for \(\Re S>n\), it follows that, for odd \(n\),
\begin{equation}\label{eq:mt:mellin-wall}
 f_n(S,1)=\sum_{D=0}^{3n-1}\frac{R_{n,D}}{3(S-n)+D}.
\end{equation}
This equality extends as an identity of rational functions.

\medskip
Fix \(i\ge0\) and take residues in the variable
\(\zeta=3(S-s_i)\). At every odd order \(n<2i+1\), the
denominators \(p+3(s_i-n)\) are positive for \(p\ge0\).
At odd order \(N_{ij}\), the denominator for the coefficient
of \(x^p\) is \(p-\nu_j+\zeta\). Thus, the only division
at this order that can create a pole is the one at degree
\(\nu_j\).

Between consecutive odd orders, the even integration in
\eqref{eq:mt:mellin-recursion} increases degree by at most
three, and the next multiplication by \(w\) increases it by
at most two. Thus, a residue introduced at degree \(\nu_k\)
has degree at most \(\nu_k+5(j-k)<\nu_j\) in the numerator
at relative order \(j>k\). By induction, the numerator
at order \(N_{ij}\) has at most a simple pole, and its
residue polynomial has degree less than \(\nu_j\).
In particular, the coefficient of \(x^{\nu_j}\) in
\(w f_{N_{ij}-1}(S,x)\) is holomorphic at \(s_i\).
Denote its value there by \(H_{ij}\).
Division by \(\zeta\) at that degree introduces the residue
\(H_{ij}x^{\nu_j}\). At all other degrees, the Euler divisors
are nonzero at \(\zeta=0\), so the previous residues propagate
without increasing the pole order.

For each \(k\ge0\), we define the polynomials \(p_h^{(k)}\) for \(h\ge k\) by
\begin{equation}\label{eq:mt:residue-propagation}
\begin{aligned}
 p_k^{(k)}(x)&=x^{\nu_k},\\
 (x\partial_x-\nu_h)p_h^{(k)}(x)
    &=w(x)\int_1^x w(t)p_{h-1}^{(k)}(t)\,dt,\qquad h>k,
\end{aligned}
\end{equation}
where the inverse is taken on polynomials of a degree less than
\(\nu_h\). The degree bound above ensures that this inverse exists.
Put \(T_{jk}=p_j^{(k)}(1)\) for \(j\ge k\), and \(T_{jk}=0\)
for \(j<k\). In particular, \(T_{kk}=1\).
The recurrence \eqref{eq:mt:residue-propagation} describes the
propagation of the residue created at the relative order \(k\)
and is independent of \(i\). Hence, the residue of \(f_{N_{ij}}(S,1)\)
in the variable \(\zeta\) is \(\sum_{k=0}^j H_{ik}T_{jk}\).
Taking the same residue in \eqref{eq:mt:mellin-wall} gives
\begin{equation}\label{eq:mt:residue-factorization}
 R^{\mathrm{odd}}_{ij}=\sum_{k=0}^j H_{ik}T_{jk}.
\end{equation}

\medskip
Let \(f_n^0(S,x)\) be defined by \eqref{eq:mt:mellin-recursion}
with the lower integration limit \(1\) replaced by \(0\) in
each even step, and put \(\beta_\ell(S)=f_{2\ell}(S,0)\).
Then
\begin{equation}\label{eq:mt:mellin-restarts}
 f_n(S,x)=\sum_{\ell=0}^{\lfloor n/2\rfloor}
     \beta_\ell(S)f_{n-2\ell}^0(S-2\ell,x).
\end{equation}
For even \(n\), this follows from the identity at order \(n-1\)
by integrating from \(0\) to \(x\) and adding \(f_n(S,0)\).
For odd \(n\), the Euler inverse is unchanged when \(S\) and \(n\)
are both shifted by \(2\ell\), which gives the identity from
the preceding even order. The starting case is \(\beta_0=1\).

Define \(H^0_{ij}\) as the value at \(S=s_i\) of the coefficient
of \(x^{\nu_j}\) in \(w f^0_{N_{ij}-1}(S,x)\). The same
degree argument used for \(H_{ij}\) shows that this coefficient
is holomorphic there. Iterating the degree bound in
\eqref{eq:mt:mellin-recursion} gives
\(\deg(w f_{2a}^0)\le5a+2\) for integers \(a\ge0\).
In \eqref{eq:mt:mellin-restarts} at \(n=N_{ij}-1\), each term
with \(\ell>i\), after multiplication by \(w\), therefore has
a degree at most \(5(i+j-\ell)+2<\nu_j\). Its coefficient of
\(x^{\nu_j}\) vanishes identically before evaluation at \(S=s_i\).
For \(\ell\le i\), the coefficient \(\beta_\ell(S)\) is
holomorphic at \(s_i\), since it involves only odd steps before
\(2i+1\), and \(s_i-2\ell=s_{i-\ell}\). Consequently,
\begin{equation}\label{eq:mt:anchor-factorization}
 H_{ij}=\sum_{\ell=0}^i \beta_\ell(s_i)H^0_{i-\ell,j}.
\end{equation}

For \(k\le i\), we claim that \(\beta_{i-k}(s_i)=T_{ik}\).
Fix \(k\), and abbreviate \(p_h=p_h^{(k)}\).
Since \(\deg p_h<\nu_h\) for \(h>k\), integrating
\eqref{eq:mt:residue-propagation} with
\(\lim_{x\to\infty}x^{-\nu_h}p_h(x)=0\) gives
\[
 p_h(x)=-x^{\nu_h}\int_x^\infty t^{-\nu_h-1}w(t)
           \int_1^t w(s)p_{h-1}(s)\,ds\,dt,\qquad x\ge1.
\]
Let \(g_h(u)=u^{\nu_h}p_h(1/u)\) for \(0<u\le1\), extended
to \(u=0\) as a polynomial. The substitutions \(t=1/v\)
and \(s=1/z\), together with \(\nu_h-\nu_{h-1}=6\) and
\(w(1/u)=u^{-2}w(u)\), yield
\begin{equation}\label{eq:mt:residue-integrals}
 g_h(u)=-\int_0^u v^{\nu_h-3}w(v)
          \int_v^1 z^{-\nu_h+2}w(z)g_{h-1}(z)\,dz\,dv,
 \qquad g_k=1.
\end{equation}
Here, \(T_{ik}=g_i(1)\). For bounded \(g_{h-1}\), the inner
integral in \eqref{eq:mt:residue-integrals} is
\(O(v^{-\nu_h+3})\) as \(v\downarrow0\), since \(\nu_h>3\).
This makes the outer integrand bounded near zero.

To compute \(\beta_{i-k}(s_i)\), apply the first \(i-k\)
pairs of odd and even steps of \eqref{eq:mt:mellin-recursion}
to \(f_0=1\), then evaluate at \(x=0\). In the \(\ell\)-th pair,
put \(h=i-\ell+1\). The odd Euler constant is
\(3(s_i-(2\ell-1))=\nu_h-2>0\), and its inverse on
polynomials is given by integration from \(0\).
The following even step is the integral from \(1\) to \(x\).
Thus, each pair applies the map
\begin{equation}\label{eq:mt:anchor-integrals}
 F(x)\longmapsto
 -\int_x^1 z^{-\nu_h+2}w(z)
            \int_0^z v^{\nu_h-3}w(v)F(v)\,dv\,dz,
\end{equation}
with \(h=i,i-1,\ldots,k+1\), in that order.
The inner integral is \(O(z^{\nu_h-2})\) for bounded \(F\),
so these maps preserve boundedness.

Expanding \eqref{eq:mt:residue-integrals} at \(u=1\) gives
nested variables \(v_i,z_i,v_{i-1},z_{i-1},\ldots\)
from the outermost integral to the innermost.
Expanding the successive maps \eqref{eq:mt:anchor-integrals}
at \(x=0\) gives the opposite order, starting with
\(z_{k+1},v_{k+1},z_{k+2},v_{k+2},\ldots\).
Both expressions have integrand
\[
 (-1)^{i-k}\prod_{h=k+1}^i
 v_h^{\nu_h-3}w(v_h)\,z_h^{-\nu_h+2}w(z_h)
\]
and the same integration region
\[
\begin{aligned}
 0\le v_h\le z_h\le1&\qquad(k+1\le h\le i),\\
 v_h\le z_{h+1}&\qquad(k+1\le h<i).
\end{aligned}
\]
After the common sign is factored out, the integrand is
nonnegative. The bounds for \eqref{eq:mt:residue-integrals}
and \eqref{eq:mt:anchor-integrals} give convergence. Therefore,
Tonelli's theorem yields \(\beta_{i-k}(s_i)=T_{ik}\).
For \(i=k\), both sides are equal to \(1\).

Changing the summation index in \eqref{eq:mt:anchor-factorization}
now gives \(H_{ij}=\sum_{k=0}^i T_{ik}H^0_{kj}\).
Together with \eqref{eq:mt:residue-factorization}, this yields
the finite matrix identity
\begin{equation}\label{eq:mt:sparsecong}
 R^{\mathrm{odd}}_{[0,L]}
   =T_{[0,L]}H^0_{[0,L]}T_{[0,L]}^\top,\qquad L\ge0 .
\end{equation}
The products stay within the indicated principal submatrices
because \(T\) is lower triangular. It has unit diagonal,
so each \(T_{[0,L]}\) is invertible. In particular,
the symmetry of \(R^{\mathrm{odd}}_{[0,L]}\) implies the
symmetry of \(H^0_{[0,L]}\).

\medskip
To prove positivity on the diagonal of \(H^0\), fix \(i\).
In the recursion with zero lower integration limit, the numerator
\(w f_{2i}^0(s_i,x)\) at the first possible pole has strictly
positive coefficients exactly in the degrees \(i,\ldots,5i+2\).
Indeed, the starting numerator is \(w\), every earlier odd
division has positive denominator, and the operation
\[
 P(x)\longmapsto w(x)\int_0^x w(t)P(t)\,dt
\]
takes a polynomial with positive coefficients exactly in the
degrees \(A,\ldots,B\) to one with positive coefficients exactly
in the degrees \(A+1,\ldots,B+5\).

At relative order \(j\), we record the coefficient of degree
\(\nu_j\) and remove all numerator terms of degree at most
\(\nu_j\) before advancing to the next order. This removal
does not change any subsequent recorded coefficient.
Indeed, a removed term can have degree at most
\(\nu_j+5(h-j)<\nu_h\) in the numerator at any later
relative order \(h>j\). The argument holds before taking
\(S=s_i\), since the Euler division acts separately on
each degree. The retained terms can thus be evaluated at
\(S=s_i\), where their Euler divisors \(p-\nu_j\) are
strictly positive.

More explicitly, let \(Q_0=w f_{2i}^0(s_i,\cdot)\), and for
\(Q_j(x)=\sum_p q_{j,p}x^p\) set
\begin{equation}\label{eq:mt:retained-numerator}
 Q_{j+1}(x)=w(x)\int_0^x w(t)
      \sum_{p>\nu_j}\frac{q_{j,p}}{p-\nu_j}t^p\,dt .
\end{equation}
By the removal argument, \(H^0_{ij}\) is the coefficient of
\(x^{\nu_j}\) in \(Q_j\). Let \(A_j,B_j\) be the smallest
and largest degrees with positive coefficients in \(Q_j\).
For \(0\le j<i\), the largest degree \(B_j=5(i+j)+2\)
is greater than \(\nu_j\). Hence \eqref{eq:mt:retained-numerator}
gives
\[
 A_{j+1}=\max\{A_j,\nu_j+1\}+1,\qquad B_{j+1}=B_j+5,
 \qquad A_0=i,\quad B_0=5i+2.
\]
All coefficients between the two endpoints are strictly positive.
For \(1\le j\le i\), this gives
\(A_j=\max\{i+j,\nu_{j-1}+2\}\) and \(B_j=5(i+j)+2\).
In particular, \(\nu_i\) lies between \(A_i\) and \(B_i\),
so \(H^0_{ii}>0\). For \(i=0\), the same conclusion follows
from the coefficient of \(x\) in \(w(x)\).
Also, for any \(j>5i+1\), the bound
\(\deg(w f^0_{N_{ij}-1})\le5(i+j)+2<\nu_j\) implies
\(H^0_{ij}=0\). We have proved that
\begin{equation}\label{eq:mt:sparse-positive}
 H^0_{ii}>0,\qquad H^0_{ij}=0\quad\text{if }j>5i+1.
\end{equation}

Given \(M\ge1\), we choose \(0\le i_1<\cdots<i_M\) so that
\(i_{k+1}>5i_k+1\) for \(1\le k<M\).
By \eqref{eq:mt:sparse-positive} and symmetry, the principal
submatrix of \(H^0\) on \(\{i_1,\ldots,i_M\}\) is diagonal
with strictly positive diagonal. Thus, the quadratic form of
\(H^0_{[0,i_M]}\) is positive definite on the \(M\)-dimensional
coordinate subspace with these indices. An invertible
congruence transports a positive subspace to one of the same
dimension. Applying first \eqref{eq:mt:sparsecong} and then
\eqref{eq:mt:odd-block} gives an \(M\)-dimensional positive
subspace for the odd-indexed principal submatrix of
\(G^{(2i_M+1)}\). Extending vectors by zero in the other
coordinates gives such a subspace for \(G^{(2i_M+1)}\)
itself. The spectral theorem then gives at least \(M\)
strictly positive eigenvalues.
\end{proof}

\section{Proof of infinitude}\label{sec:conclusion}

\begin{proposition}\label{prop:unbounded-wall}
The quadratic form
\[
  u\longmapsto
    \|S_1u\|_{\mathcal H}^2-\|u\|_{\mathcal H}^2
\]
has infinite positive index on \(C_c^\infty(0,\infty)\).
\end{proposition}

\begin{proof}
Suppose that the positive index is \(k<\infty\). By
\eqref{eq:analytic-dilation} it has the same value for every
\(\varepsilon>0\). Therefore, Lemma~\ref{lem:analytic-finite-index}
gives a contraction \(A_\varepsilon\) on \(L^2(0,\infty;dq)\)
and a subspace \(\mathcal M_\varepsilon\) of dimension at most \(k\)
as in \eqref{eq:analytic-finite-index}.

Fix an interval \(J=[a,a+\ell]\), with \(a>0\), such that
\[
  0<\frac{\ell}{a}<\min\{\theta_0,\lambda_0^{-1}-1\},
\]
where \(\theta_0\) is from Lemma~\ref{lem:heat} and
\(\lambda_0\) is from Proposition~\ref{prop:moments}.
Let \(\mathscr X(J)\) be the space of smooth functions on \(J\)
that vanish near \(a+\ell\). In applying the coefficient operators
\(C_n\) and \(D_n\) on this space, we extend the input by zero to
the right of \(J\). By \eqref{eq:analytic-energy-conversion},
these operators preserve \(\mathscr X(J)\) and preserve upper
support bounds. For each integer \(p\ge0\), their \(C^p(J)\)
norms are bounded by a constant times the \(C^{p+n}(J)\) norm
of the input, by differentiation under the finite measure integral.
In the proof below, inner products and norms are those of
\(L^2(0,\infty;dq)\), with functions on \(J\) extended by zero
for these pairings.

We set \(\mu=\varepsilon/c\) and write
\[
  C(\mu)=\sum_{n\ge0}\mu^n c^n C_n,\qquad
  D(\mu)=\sum_{n\ge1}\mu^n D_n
\]
for the formal energy representations of \(\mathcal T_{c\mu}\)
and \(\mathcal D(\mu)\), respectively. By
\eqref{eq:mt:cayley-definition}, we have
\(\mathcal T_{c\mu}(\mathrm{Id}+\mathcal D(\mu))
=\mathrm{Id}-\mathcal D(\mu)\).
The composition rule \eqref{eq:analytic-local-composition}
therefore yields
\begin{equation}\label{eq:formal-cayley}
  C(\mu)(\mathrm{Id}+D(\mu))=\mathrm{Id}-D(\mu)
\end{equation}
coefficientwise on \(\mathscr X(J)\).
A superscript \([N]\) denotes truncation through order \(N\)
in \(\mu\).

By Proposition~\ref{prop:positive}, there exist an integer \(r\ge1\)
and a subspace \(E\subset\mathbb C^r\) of dimension greater than \(k\)
on which the quadratic form of the leading principal submatrix
\(G^{(r)}\) is positive definite. Fix
\(J_0=[a_0,b_0]\) with \(a<a_0<b_0<a+\ell\).
There exist \(\varphi_i\in C_c^\infty(a_0,b_0)\),
\(1\le i\le r\), with \(m_j(\varphi_i)=\delta_{ij}\) for
\(1\le i,j\le r\), where \(m_j\) is defined in
Proposition~\ref{prop:moments}. Indeed, a linear dependence of
the moment functionals on \(C_c^\infty(a_0,b_0)\) would imply
a linear dependence of \(q^{-1},\ldots,q^{-r}\) on
\((a_0,b_0)\). Multiplication by \(q^r\) shows that these
functions are linearly independent. Hence, their joint moment
map is onto \(\mathbb C^r\).

For \(x=(x_1,\ldots,x_r)\in E\) and \(0<\mu<1\), set
\begin{equation}\label{eq:gain-trial-data}
 N=2r-1,\qquad
 u_\mu=\sum_{i=1}^r\mu^{r-i}x_i\varphi_i .
\end{equation}
Then \(m_i(u_\mu)=\mu^{r-i}x_i\) for \(1\le i\le r\), and
\(|m_j(u_\mu)|\le C_j|x|\) for each fixed \(j\), uniformly
in \(\mu\). Here, \(|x|\) is the Euclidean norm.
By \eqref{eq:mt:signed-moments}, the contribution of \(G_{ij}\)
to \(-\Re\langle u_\mu,D^{[N]}u_\mu\rangle\) is
\(\mu^{i+j-1}G_{ij}\overline{m_i(u_\mu)}m_j(u_\mu)\) for
\(i+j-1\le N\). The terms with \(1\le i,j\le r\) sum to
\(\mu^{2r-1}x^*G^{(r)}x\), since
\(i+j-1+(r-i)+(r-j)=2r-1\).
If \(j>r\) and \(i+j-1\le N\), then \(i\le r\), and the
term is \(O(\mu^{r+j-1}|x|^2)=O(\mu^{2r}|x|^2)\). The same
bound holds when \(i>r\). Thus,
\begin{equation}\label{eq:gain-asymptotic}
  -\Re\langle u_\mu,D^{[N]}u_\mu\rangle
  =\mu^{2r-1}x^*G^{(r)}x+O(\mu^{2r}|x|^2),
\end{equation}
uniformly for \(x\in E\).

Define, on \(J\),
\[
  \widetilde f=\tfrac12(\mathrm{Id}+D^{[N]})u_\mu,\qquad
  \widetilde g=\tfrac12(\mathrm{Id}-D^{[N]})u_\mu .
\]
Choose a real-valued \(\chi\in C_c^\infty(a,a+\ell)\) equal to
one on a neighborhood of \(J_0\), and put
\(f=\chi\widetilde f\), \(g=\chi\widetilde g\).
Since \(\chi^2u_\mu=u_\mu\),
\begin{equation}\label{eq:gain-cutoff}
  \|g\|^2-\|f\|^2
    =-\Re\langle u_\mu,D^{[N]}u_\mu\rangle .
\end{equation}
The positive definiteness on \(E\) gives \(c_E>0\) such that
\(x^*G^{(r)}x\ge2c_E|x|^2\) for all \(x\in E\).
By \eqref{eq:gain-asymptotic} and \eqref{eq:gain-cutoff},
for sufficiently small \(\mu>0\), we have
\begin{equation}\label{eq:gain-lower-bound}
  \|g\|^2-\|f\|^2\ge c_E\mu^{2r-1}|x|^2
  \qquad(x\in E).
\end{equation}

The cutoff preserves the relation between the two trial functions
up to a higher-order error in the pairing with \(g\).
First, put \(J_-=[a,a_0]\).
For \(q\in J_-\), the differential part of \(D_nu_\mu\)
vanishes. For odd \(n\), the integral part from
Proposition~\ref{prop:moments} is
\[
  D_nu_\mu(q)=\sum_{i+j=n+1} b_{ij}q^{-i}m_j(u_\mu).
\]
Every index \(j\) in this sum satisfies \(j\le n\). If \(j\le r\),
then \(\mu^n m_j(u_\mu)=\mu^{n+r-j}x_j=O(\mu^r|x|)\).
If \(j>r\), the same bound follows from \(n\ge j>r\) and the
uniform moment bound. As \(q\ge a>0\), these estimates give,
for every fixed integer \(p\ge0\),
\begin{equation}\label{eq:gain-left-tail}
 \|\widetilde f\|_{C^p(J_-)}+\|\widetilde g\|_{C^p(J_-)}
   \le C_p\mu^r |x|.
\end{equation}
Both functions vanish for \(q\ge b_0\) in \(J\), by upper
support preservation.

Next, \eqref{eq:formal-cayley} gives the finite remainder
\begin{equation}\label{eq:gain-uncut-remainder}
 C^{[N]}\widetilde f-\widetilde g
   =\frac12
     \sum_{\substack{0\le p\le N,\ 1\le n\le N\\p+n>N}}
       \mu^{p+n}c^p C_pD_nu_\mu .
\end{equation}
The functions \(u_\mu\) lie in the fixed span of the
\(\varphi_i\), with coefficients bounded by \(|x|\).
Consequently, \eqref{eq:gain-uncut-remainder} is
\(O(\mu^{N+1}|x|)\) in each fixed \(C^p(J)\) norm.
The cutoff error can be written as
\begin{equation}\label{eq:gain-cutoff-commutator}
\begin{aligned}
 C^{[N]}f-g
   &=\bigl(C^{[N]}\widetilde f-\widetilde g\bigr)
      +(1-\chi)\widetilde g\\
   &\qquad+C^{[N]}\bigl((\chi-1)\widetilde f\bigr).
\end{aligned}
\end{equation}
The last two terms are supported in \(J_-\), since \(\chi=1\)
near \(J_0\) and \(C_n\) preserves upper support bounds.
They are \(O(\mu^r|x|)\) in \(L^2(J_-)\) by
\eqref{eq:gain-left-tail} and the \(C^N(J)\) to \(C^0(J)\)
bounds for \(C_0,\ldots,C_N\).
The same tail estimate gives \(\|g\|_{L^2(J_-)}=O(\mu^r|x|)\),
while \(\|g\|+\|f\|\le C|x|\) on the fixed interval \(J\).
Pairing \eqref{eq:gain-cutoff-commutator} with \(g\), and
using \(N+1=2r\), yields
\begin{equation}\label{eq:gain-pairing}
 \Re\langle g,C^{[N]}f\rangle
   =\|g\|^2+O(\mu^{2r}|x|^2).
\end{equation}

For each sufficiently small \(\mu>0\), we choose \(x\in E\setminus\{0\}\)
so that \(g\perp\mathcal M_\varepsilon\), where \(\varepsilon=c\mu\).
Such an \(x\) exists because \(g\) depends linearly on \(x\) and
the projection of \(g\) onto \(\mathcal M_\varepsilon\) has a rank
at most \(k<\dim E\).
The corresponding inputs \(f\) belong to the fixed
finite-dimensional subspace of \(C_c^\infty(a,a+\ell)\)
spanned by \(\chi\varphi_i\) and \(\chi D_n\varphi_i\),
\(1\le i\le r\), \(1\le n\le N\).
Since \(C^{[N]}=\sum_{n=0}^N\varepsilon^n C_n\), the projected
estimate \eqref{eq:analytic-error} and \eqref{eq:gain-pairing}
give
\begin{equation}\label{eq:gain-projected-pairing}
  \Re\langle g,A_\varepsilon f\rangle
   =\|g\|^2+O(\mu^{2r}|x|^2)
\end{equation}
uniformly for these tests. By contractivity,
\[
  \Re\langle g,A_\varepsilon f\rangle
    \le \|g\|\|f\|
    \le \tfrac12\bigl(\|g\|^2+\|f\|^2\bigr).
\]
Combining this with \eqref{eq:gain-projected-pairing} gives
\(\|g\|^2-\|f\|^2\le C\mu^{2r}|x|^2\), which contradicts
\eqref{eq:gain-lower-bound} for sufficiently small \(\mu>0\).
\end{proof}

\begin{proof}[Proof of Theorem~\ref{thm:main}]
By Proposition~\ref{prop:unbounded-wall}, the wall form has a
positive subspace of every finite dimension \(m\ge1\).
Applying Proposition~\ref{prop:corner} to such a subspace gives
\(\Delta(\alpha)\ge m\) for all sufficiently large \(\alpha\).
Hence
\begin{equation}\label{eq:boundary-index-divergence}
  \lim_{\alpha\to\infty}\Delta(\alpha)=+\infty.
\end{equation}
If \(\mathcal A\cap(0,\infty)\) were bounded, then
Lemma~\ref{lem:boundary-index} would make \(\Delta\) constant
on a connected interval \((A,\infty)\) disjoint from
\(\mathcal A\). Its constant value would be finite, in
contradiction with \eqref{eq:boundary-index-divergence}.
Thus \(\mathcal A\cap(0,\infty)\) is unbounded.

The analytic Fredholm argument following
\eqref{eq:flat-criterion} gives local finiteness of
\(\mathcal A\). In particular, at each \(\alpha_0\in
\mathcal A\cap(0,\infty)\) the one-sided limits
\(\Delta(\alpha_0-)\) and \(\Delta(\alpha_0+)\) exist by
Lemma~\ref{lem:boundary-index}.
Call \(\alpha_0\) an upward jump if
\(\Delta(\alpha_0+)>\Delta(\alpha_0-)\).
If there were only finitely many upward jumps, choose
\(\alpha_*>0\) outside \(\mathcal A\) and above all of them.
For every \(\alpha>\alpha_*\) outside \(\mathcal A\),
the interval \([\alpha_*,\alpha]\) contains only finitely many
magic parameters. Local constancy between those parameters
and the absence of upward jumps imply
\(\Delta(\alpha)\le\Delta(\alpha_*)\).
The complement of the locally finite set \(\mathcal A\)
contains arbitrarily large positive numbers. This again
contradicts \eqref{eq:boundary-index-divergence}, so upward
jumps occur at infinitely many positive magic parameters.
\end{proof}

\section*{Statements and declarations}

\hfill

\noindent\textbf{Competing interests.}
The authors have no competing interests to declare.

\hfill

\noindent\textbf{Data availability.}
No external datasets were used.

\subsection*{Declaration of AI use}
The authors interacted with and guided ChatGPT~6 while developing the proofs and then wrote the paper. The authors take full responsibility for the accuracy and integrity of all content in this paper.

\appendix

\section{Proof of Proposition~\ref{prop:corner}}\label{app:corner}

We prove Proposition~\ref{prop:corner}. The strategy is as follows. 

Put \(\chi=e^{i\pi/6}\), and
write \(E_{2/3}(\xi)=\sum_{n=0}^\infty \xi^n/\Gamma(1+2n/3)\)
for the Mittag--Leffler function of order \(2/3\). For each \(a\in L^2(0,\infty)\) of bounded support, define the entire function
\begin{equation}\label{eq:corner-profile}
  p_a(s)=\int_0^\infty a(t)E_{2/3}(\chi s t^{2/3})\,dt,
  \qquad s\in\mathbb C.
\end{equation}
For \(a\in C_c^\infty(0,\infty)\) with a fixed upper bound of supports, we
construct a finitely supported vector \(u_h(a)\) depending linearly on
\(a\) and satisfying \(M_hu_h(a)\in\operatorname{ran}V\). As \(h\to0^+\),
the squared norm of the weighted forcing satisfies
\begin{equation}\label{highfrequencylimitofforcing}
    \lim_{h\to0^+}
  \bigl\|V^{-1/2}M_hu_h(a)\bigr\|^2
  =
  \int_{\mathbb R}
  \left(
    |p_a(i\eta)|^2+|p_a(-i\omega\eta)|^2
  \right)\frac{d\eta}{2\pi}.
\end{equation}
On the other hand, by \eqref{eq:corner-lattice-trace-norms},
\(\|V^{1/2}u_h(a)\|^2\) is the sum of two nonnegative integrals
over the full trace circles. For any $R>0$, restricting both integrals to the
arcs parametrized by \(\theta=h^{1/3}\eta\), \(|\eta|\le R\), gives a lower bound for \(\|V^{1/2}u_h(a)\|^2\).
By \eqref{eq:corner-state-arc-limit}, the sum of the two
restricted integrals converges as \(h\to0^+\) to
\[
  \int_{-R}^{R}
  \left(
    |p_{S_1a}(i\eta)|^2+|p_{S_1a}(-i\omega\eta)|^2
  \right)\frac{d\eta}{2\pi}.
\]
Taking the limit inferior as \(h\to0^+\) and then letting \(R\to\infty\) gives
\begin{equation}\label{highfrequencylimitofstate}
    \liminf_{h\to0^+}\|V^{1/2}u_h(a)\|^2
  \ge
  \int_{\mathbb R}
  \left(
    |p_{S_1a}(i\eta)|^2+|p_{S_1a}(-i\omega\eta)|^2
  \right)\frac{d\eta}{2\pi}.
\end{equation}

Applying Lemma~\ref{lem:corner-two-line-norm} to \(a\) and
\(S_1a\), and using \eqref{highfrequencylimitofforcing} and \eqref{highfrequencylimitofstate}, we obtain
\[
  \begin{aligned}
  \liminf_{h\to0^+}
  \left(
    \|V^{1/2}u_h(a)\|^2
    -\|V^{-1/2}M_hu_h(a)\|^2
  \right)
  &\ge
  \frac{\sqrt3}{2\Gamma(1/3)}
  \left(
    \|S_1a\|_{\mathcal H}^2-\|a\|_{\mathcal H}^2
  \right).
  \end{aligned}
\]
Thus, for each \(a\) with
\(\|S_1a\|_{\mathcal H}^2>\|a\|_{\mathcal H}^2\), the vector
\(u_h(a)\) satisfies \eqref{eq:trace-test} for all sufficiently
small \(h>0\).

\subsection{Polynomial lifts and their trace equations}\label{app:lifts}

To apply the comparison in \eqref{eq:trace-test}, we first
construct finitely supported vectors \(u\) for which
\(M_hu\in\operatorname{ran}V\). Fix \(h>0\) and a finitely
supported sequence \((G_a)_{a\geq1}\). We seek a finitely
supported lattice vector \(u\) satisfying
\begin{equation}\label{eq:corner-prescribed-forcing}
  \begin{aligned}
  (M_hu)_2(a,b)&=0 &&(a,b\geq0),\\
  (M_hu)_1(a,b)&=0 &&(a,b\geq1),\\
  \bigl(J((M_hu)_1)\bigr)(a,0)&=G_a &&(a\geq1).
  \end{aligned}
\end{equation}
The first two conditions are equivalent to
\(M_hu\in\operatorname{ran}V\). Set \(f=J((M_hu)_1)\).
The last condition prescribes \(f\) on the axis \(b=0\)
away from the origin. The values \(f(0,b)\) for \(b\geq0\),
including the value at the origin, are determined by the
solution \(u\).

To solve \eqref{eq:corner-prescribed-forcing}, we encode the
lattice sequences as generating polynomials. This turns the
shift operators into algebraic operations, as in the generating-function
method for quarter-plane walks \cite{BousquetMelou2005}. The generating-polynomial representation also connects the lattice vector norm with the Hardy norm, and gives
formulas for the traces used in the norm comparison \eqref{eq:trace-test} as \(h\to0\).

For a finitely supported sequence \(r=(r(a,b))_{a,b\geq0}\), its generating polynomial \(\mathbf r\) is given by
\[
  \mathbf r(q,z)=\sum_{a,b\geq0}r(a,b)q^az^b,
  \qquad (q,z)\in\mathbb C^2.
\]
We write \(u=(x,Jy)\) and denote the generating polynomials of the
lattice sequences \(x,y\) by \(\mathbf x,\mathbf y\), respectively.
We choose an integer \(A\geq1\) such that \(G_a=0\) for \(a>A\), and set
\[
  P(q)=\sum_{a=1}^A G_aq^a,
  \qquad
  G_0(z)=\sum_{b\geq0}f(0,b)z^b.
\]
Under \eqref{eq:corner-prescribed-forcing}, the generating
polynomial of \(f=J((M_hu)_1)\) is 
\[
  \mathbf f(q,z)=P(q)+G_0(z).
\]
Here, \(P\) is the prescribed input, and \(G_0\) is an unknown
polynomial to be determined. Define
\[
  Q_j=j+\beta q\partial_q+\bar\beta z\partial_z,\qquad
  F_h(q)=\mathbf x(q,0),\qquad F_{0,h}(z)=\mathbf x(0,z).
\]
For \(u=(x,Jy)\), since
\[
  J((M_hu)_1)=A^\top y+h(I-Q)x,
  \qquad
  (M_hu)_2=Ax+hQy,
\]
where \(A^\top=JA^*J\) as in \eqref{eq:xy-equations}, \eqref{eq:corner-prescribed-forcing} is equivalent to
\begin{equation}\label{eq:corner-forced-components}
\left\{
\begin{aligned}
    & A^\top y+h(I-Q)x=f,\qquad Ax+hQy=0, \\
    & \mathbf f(q,z)=P(q)+G_0(z),
\end{aligned}\right.
\end{equation}
where $P$ is the input, and $(x,y,G_0)$ is the unknown.

We now express \eqref{eq:corner-forced-components} in terms of
\(\mathbf x,\mathbf y\). The forward shifts \(S_a,S_b\)
correspond to multiplication by \(q,z\), respectively.
Hence, \(A^\top y\) has generating polynomial
\((1+\omega q+\omega^2z)\mathbf y\). The coordinate
multipliers \(a,b\) correspond to \(q\partial_q,z\partial_z\),
so \(Qy\) and \((I-Q)x\) have generating polynomials
\(Q_2\mathbf y\) and \(-Q_1\mathbf x\), respectively.
For the second equation in \eqref{eq:corner-forced-components},
the backward shifts \(S_a^*x\) and \(S_b^*x\) have generating
polynomials
\[
  \frac{\mathbf x(q,z)-F_{0,h}(z)}{q},
  \qquad
  \frac{\mathbf x(q,z)-F_h(q)}{z},
\]
respectively. Hence, \eqref{eq:corner-forced-components} is equivalent to
\begin{align}
  (1+\omega q+\omega^2z)\mathbf y-hQ_1\mathbf x
    &=P(q)+G_0(z),\label{eq:upper-poly}\\
  (qz+\omega z+\omega^2q)\mathbf x+hqzQ_2\mathbf y
    &=\omega zF_{0,h}(z)+\omega^2qF_h(q).
      \label{eq:lower-poly}
\end{align}
It remains to solve the above equations for the unknown $(\mathbf{x},\mathbf{y},G_0)$ with the prescribed input $P$.

To solve \eqref{eq:upper-poly}--\eqref{eq:lower-poly}, we set
\begin{equation}
\label{eq:corner-denominators}
  \begin{aligned}
  T(z)&=-\omega^2-\omega z,&
  g(q)&=1+\omega q^{-1},\\
  Z(q)&=-\omega^2/g(q),&
  D(q,z)&=1-q^{-1} T(z) .
  \end{aligned}
\end{equation}
The map \(T\) is the clockwise rotation through angle \(\pi/3\) about the point \(1\). The map $Z$ is a M\"{o}bius transform mapping $\mathbb{D}$ onto a half-plane with $Z(1)=1$, $Z(\omega)=-\omega^2/2$, and $Z(0)=0$.

Starting from $U_0=\omega^2q^{-1}P(q)$, we define the recursion 
\begin{equation}\label{eq:unprojected-corner}
  \begin{aligned}
  Y_j&=D^{-1}U_j,&
  B_j&=zQ_2Y_j,\\
  X_j&=-\frac{h}{g(q)}\,\frac{B_j(q,z)-B_j(q,Z(q))}{z-Z(q)},&
  U_{j+1}&=h\omega^2q^{-1}Q_1X_j,
  \qquad j\geq0 .
  \end{aligned}
\end{equation}

\begin{lemma}\label{lem:corner-polynomial-lift}
Let \(\Pi_\infty\) denote the Laurent projection
\[
  \sum_{k=-\infty}^{N} r_k(z)q^k \mapsto \sum_{k=0}^{N}r_k(z)q^k.
\]
The system \eqref{eq:upper-poly}--\eqref{eq:lower-poly} has a unique
polynomial solution \((\mathbf{x},\mathbf{y},G_0)\) depending
linearly on \(P\). The associated lattice vector \(u=(x,Jy)\)
satisfies \(M_hu\in\operatorname{ran}V\), and
\begin{equation}\label{eq:traces-corner}
  \begin{aligned}
  \mathbf{x}&=\sum_{j=0}^{A-1}\Pi_\infty X_j,\qquad
  \mathbf{y}=\sum_{j=0}^{A-1}\Pi_\infty Y_j,\\
  F_h(q)&=\omega^{-2}\sum_{j=0}^{A-1}
                 \Pi_\infty\bigl(hB_j(q,Z(q))\bigr),\\
  G_0(z)&=-P(T(z))-h\sum_{j=0}^{A-1}
                 (\Pi_\infty Q_1X_j)(T(z),z).
  \end{aligned}
\end{equation}
All projected summands vanish for \(j\geq A\). The two norms in
\eqref{eq:trace-test} satisfy
\begin{equation}\label{eq:corner-lattice-trace-norms}
  \begin{aligned}
  \|V^{1/2}u\|^2
    &=\|F_h\|_{H^2(\mathbb D)}^2+\|F_{0,h}\|_{H^2(\mathbb D)}^2,\\
  \|V^{-1/2}M_hu\|^2
    &=\|P\|_{H^2(\mathbb D)}^2+\|G_0\|_{H^2(\mathbb D)}^2
      -\tfrac12|G_0(0)|^2 .
  \end{aligned}
\end{equation}
\end{lemma}

\begin{proof}
\emph{Construction of the solution.}
Write
\[
  \mathbf{x}(q,z)=\sum_{a\geq0}\mathbf{x}_a(z)q^a,\qquad
  \mathbf{y}(q,z)=\sum_{a\geq0}\mathbf{y}_a(z)q^a,
\]
and set \(z_0=-\omega^2\) and
\(Q_{j,a}=j+\beta a+\bar\beta z\partial_z\).
Set \(\mathbf{x}_a=0\) for \(a>A\) and \(\mathbf{y}_a=0\) for
\(a\geq A\). Given \(\mathbf{x}_{a+1}\) and \(\mathbf{y}_a\),
the coefficient of \(q^{a+1}\) in \eqref{eq:lower-poly}, $a\geq 0$, gives
\begin{equation}\label{eq:corner-row-equation}
  \begin{aligned}
  (z-z_0)\mathbf{x}_a(z)+H_a(z)&=\omega^2\mathbf{x}_a(0),\\
  H_a(z)&=z\bigl(\omega\mathbf{x}_{a+1}(z)
                  +h(Q_{2,a}\mathbf{y}_a)(z)\bigr).
  \end{aligned}
\end{equation}
Evaluating at \(z_0\) and solving for \(\mathbf{x}_a\) gives
\[
  \mathbf{x}_a(z)=-\frac{H_a(z)-H_a(z_0)}{z-z_0}.
\]
This is a polynomial. Since \(H_a(0)=0\), it satisfies
\(\mathbf{x}_a(0)=\omega^{-2}H_a(z_0)\).
For \(a>0\), the coefficient of \(q^a\) in \eqref{eq:upper-poly}
then determines
\[
  \mathbf{y}_{a-1}(z)=\omega^{-1}
  \bigl(G_a+h(Q_{1,a}\mathbf{x}_a)(z)
             -(1+\omega^2z)\mathbf{y}_a(z)\bigr).
\]
Starting at \(a=A\) and descending to \(a=0\) gives
\(\mathbf{x}\) and \(\mathbf{y}\). The constant coefficient in
\(q\) of \eqref{eq:lower-poly} holds because
\(F_{0,h}=\mathbf{x}_0\). The constant coefficient in \(q\) of
\eqref{eq:upper-poly} determines
\[
  G_0(z)=(1+\omega^2z)\mathbf{y}_0(z)
                     -h(Q_{1,0}\mathbf{x}_0)(z).
\]
For any polynomial solution, the same recursion can be started
at an index \(a\geq A\) with
\(\mathbf{x}_{a+1}=\mathbf{y}_a=0\). The coefficients of \(P\)
above degree \(A\) are zero, so the recursion reaches \(a=A\)
with \(\mathbf{x}_{A+1}=\mathbf{y}_A=0\). This proves uniqueness,
and each step is linear in \(P\). The generating polynomial
\(P(q)+G_0(z)\) has coefficients supported on the two axes.
Since \(J\) preserves their union and \((M_hu)_2=0\), it follows
that \(M_hu\in\operatorname{ran}V\).

\emph{Laurent representation.} Write \(R_1\equiv R_2\) if \(\Pi_{\infty}(R_1-R_2)=0\). Define
\[
  \Delta_Z R
   =\frac{1}{g(q)}\frac{R(q,z)-R(q,Z(q))}{z-Z(q)}.
\]
Divide \eqref{eq:upper-poly} by \(\omega qD(q,z)\).
In \eqref{eq:lower-poly}, divide by \(q\), subtract the value at
\(z=Z(q)\), and divide by \(g(q)(z-Z(q))\). The respective
remainder terms \(\omega^2q^{-1}D^{-1}G_0(z)\) and
\(\omega q^{-1}\Delta_Z(zF_{0,h}(z))\) are \(O(q^{-1})\) at
infinity. Indeed, \(D^{-1},g^{-1},Z\) are bounded there for fixed
\(z\), and the divided difference of the polynomial
\(zF_{0,h}(z)\) is polynomial in its two arguments. Hence
\begin{equation}\label{two_congruence}
    \mathbf{y}\equiv D^{-1}
          \bigl(U_0+h\omega^2q^{-1}Q_1\mathbf{x}\bigr),\qquad
  \mathbf{x}\equiv-h\Delta_Z(zQ_2\mathbf{y}).
\end{equation}
Let \(\mathcal K\) be the linear operator defined by the recursion
step \(U_j\mapsto U_{j+1}\) in \eqref{eq:unprojected-corner}.
The Laurent coefficients of the iterates at infinity are polynomials
in \(z\). Since \(D^{-1},g^{-1},Z\) are holomorphic in \(q^{-1}\)
at zero for fixed \(z\), substitution at \(Z(q)\) and the polynomial
divided difference preserve the lower bound on the powers of
\(q^{-1}\). The explicit factor \(q^{-1}\) in \(\mathcal K\) raises
this bound by one. With
\[
  \widetilde U=U_0+h\omega^2q^{-1}Q_1\mathbf{x},
\]
the two congruences in \eqref{two_congruence} give
\(\widetilde U\equiv U_0+\mathcal K\widetilde U\).
Since \(\deg_q\mathbf{x}\leq A\), the powers of \(q^{-1}\) in
\(\widetilde U\) are bounded below by \(1-A\).
Thus \(\mathcal K^A\widetilde U\equiv0\), and iteration yields
\[
  \widetilde U\equiv\sum_{j=0}^{A-1}U_j.
\]
Substituting into the congruences \eqref{two_congruence} for \(\mathbf{x},\mathbf{y}\)
and applying \(\Pi_\infty\) gives their formulas in
\eqref{eq:traces-corner}. The same power count for \(U_0\)
shows that all the projected summands vanish for \(j\geq A\).

Evaluating \eqref{eq:lower-poly} after division by \(q\) at
\(z=Z(q)\) gives
\[
  \omega^2F_h(q)=h(zQ_2\mathbf{y})(q,Z(q))
       -\omega q^{-1}Z(q)F_{0,h}(Z(q)).
\]
The second term has strictly negative powers of \(q\).
Projecting this identity and substituting the formula for
\(\mathbf{y}\) gives the formula for \(F_h\).
Finally, setting \(q=T(z)\) in \eqref{eq:upper-poly} gives
\[
  G_0(z)=-P(T(z))-h(Q_1\mathbf{x})(T(z),z).
\]
Since \(Q_1\) commutes with \(\Pi_\infty\), substituting the
formula for \(\mathbf{x}\) gives the last identity in
\eqref{eq:traces-corner}.

\emph{Norm identities.}
By \eqref{eq:hardy-norm}, the sum of the squared Hardy norms
of \(F_h\) and \(F_{0,h}\) counts each axis point away from the
origin once and the origin twice. These are the weights in
\(\|V^{1/2}u\|^2\). For the forcing norm, \(J\) interchanges
the axes and fixes the origin, so it preserves the weights.
Since \(P(0)=0\), the origin contributes \(|G_0(0)|^2\) to
the sum of the squared Hardy norms of \(P\) and \(G_0\), and
\(\tfrac12|G_0(0)|^2\) to \(\|V^{-1/2}M_hu\|^2\).
This proves \eqref{eq:corner-lattice-trace-norms}.
\end{proof}

\subsection{Uniform estimates on exterior collars}\label{app:collars}

Fix \(h>0\) and a polynomial \(P\) with \(P(0)=0\) and
\(\deg P\leq A\), and let \(u=u_h(P)\) be the lift from
Section~\ref{app:lifts}. To control the two norms in
Lemma~\ref{lem:corner-polynomial-lift}, we estimate the following
Laurent polynomial parts, evaluated after projection in \(q\):
\begin{equation}\label{fourquantitiestoestimate}
 \bigl(\Pi_\infty[B_j(\cdot,Z(\cdot))]\bigr)(q),\quad
 (\Pi_\infty X_j)(0,z),\quad
 (\Pi_\infty Q_1 X_j)(T(z),z),\quad
 (\Pi_\infty Y_j)(q,z),
\end{equation}
for \(q,z\in\mathbb D\).
For fixed \(z\), let \(H(q,z)\) be holomorphic on and outside
a positively oriented, piecewise smooth simple closed curve
\(\Gamma\), except possibly for a pole at infinity. For \(q_0\) inside \(\Gamma\),
\begin{equation}\label{eq:corner-cauchy-projection}
 (\Pi_\infty H)(q_0,z)
   =\frac{1}{2\pi i}\int_\Gamma\frac{H(q,z)}{q-q_0}\,dq.
\end{equation}
To apply \eqref{eq:corner-cauchy-projection}, we identify the
finite \(q\)-poles of the rational functions before projection
in \eqref{fourquantitiestoestimate}.

\begin{lemma}\label{lem:corner-rational-poles}
For each \(0\leq j\leq A-1\) and each fixed \(z\in\mathbb C\),
all finite \(q\)-poles of
\[
  X_j(q,z),\qquad (Q_1X_j)(q,z),\qquad Y_j(q,z)
\]
lie in \(\{0,1,-\omega,T(z)\}\). All finite poles of
\(q\mapsto B_j(q,Z(q))\) lie in \(\{0,1,-\omega\}\).
\end{lemma}

\begin{proof}
From \eqref{eq:corner-denominators}, $D(q,Z(q))=(q-1)^2q^{-1}(q+\omega)^{-1}$. Let 
\begin{equation}
    \mathscr R=\mathbb C[q,q^{-1},(q-1)^{-1},(q+\omega)^{-1}].
\end{equation}
The elements of \(\mathscr R[z,D^{-1}]\) can be written as
\(N(q,z)/D(q,z)^m\), where \(N\in\mathscr R[z]\) and \(m\geq0\).
Since \(U_0=\omega^2q^{-1}P(q)\) belongs to \(\mathscr R\),
we show by induction that each step of
\eqref{eq:unprojected-corner} stays in
\(\mathscr R[z,D^{-1}]\). The operators \(Q_1,Q_2\) preserve
this ring by the product rule and the identity
\[
  \partial_\tau(D^{-1})=-D^{-2}\partial_\tau D,
  \qquad \tau\in\{q,z\}.
\]
Multiplication by \(z\), \(q^{-1}\), or \(D^{-1}\) also preserves
the ring. Thus, if \(U_j\in \mathscr R[z,D^{-1}]\), so do \(Y_j\) and \(B_j\).
To verify the step from \(B_j\) to \(X_j\), write
\(B_j(q,z)=N_j(q,z)/D(q,z)^m\) with \(N_j\in\mathscr R[z]\).
Both \(Z(q)\) and $D(q,Z(q))^{-1}$ belong to \(\mathscr R\), so \(B_j(q,Z(q))\in\mathscr R\).
We obtain
\[
  X_j=
  \frac{-h}{(1+\omega q^{-1})D(q,z)^m}
  \frac{N_j(q,z)-B_j(q,Z(q))D(q,z)^m}{z-Z(q)} \in \mathscr R[z,D^{-1}].
\]
It follows that \(X_j\), \(Q_1X_j\), and \(U_{j+1}\) belong
to \(\mathscr R[z,D^{-1}]\), completing the induction.

For fixed \(z\), the coefficients in \(\mathscr R\) can have
finite poles only at \(0,1,-\omega\), and a power of
\(D(q,z)^{-1}=q/(q-T(z))\) can add only \(T(z)\).
The desired conclusion follows from \(B_j(q,Z(q))\in\mathscr R\) and \(X_j,Q_1X_j,Y_j \in \mathscr R[z,D^{-1}]\).
\end{proof}

Let
\[
 \mathcal D=\overline{\mathbb D}\cup T(\overline{\mathbb D}).
\]
The fixed candidate poles \(0,1,-\omega\) belong to \(\mathcal D\).
For \(q_0,T(z)\in\mathcal D\), any positively oriented contour
\(\Gamma\) enclosing \(\mathcal D\) encloses the candidate poles. Applying
\eqref{eq:corner-cauchy-projection} to \eqref{eq:traces-corner}
gives
\begin{align}
 F_h(q_0)
 &=\frac{h\omega^{-2}}{2\pi i}\sum_{j=0}^{A-1}
       \int_\Gamma\frac{B_j(q,Z(q))}{q-q_0}\,dq,
       \label{eq:corner-first-trace-integral}\\
 F_{0,h}(z)
 &=\frac{1}{2\pi i}\sum_{j=0}^{A-1}
       \int_\Gamma\frac{X_j(q,z)}{q}\,dq,
       \label{eq:corner-second-trace-integral}\\
 G_0(z)
 &=-P(T(z))-\frac{h}{2\pi i}\sum_{j=0}^{A-1}
       \int_\Gamma\frac{(Q_1X_j)(q,z)}{q-T(z)}\,dq,
       \label{eq:corner-forcing-integral}\\
 \mathbf{y}(q_0,z)
 &=\frac{1}{2\pi i}\sum_{j=0}^{A-1}
       \int_\Gamma\frac{Y_j(q,z)}{q-q_0}\,dq.
       \label{eq:corner-y-integral}
\end{align}
It remains to estimate the integrands
on \(\Gamma\) and the distances from \(\Gamma\) to the evaluation points.

\begin{figure}[t]
  \centering
  \includegraphics[width=0.95\linewidth]{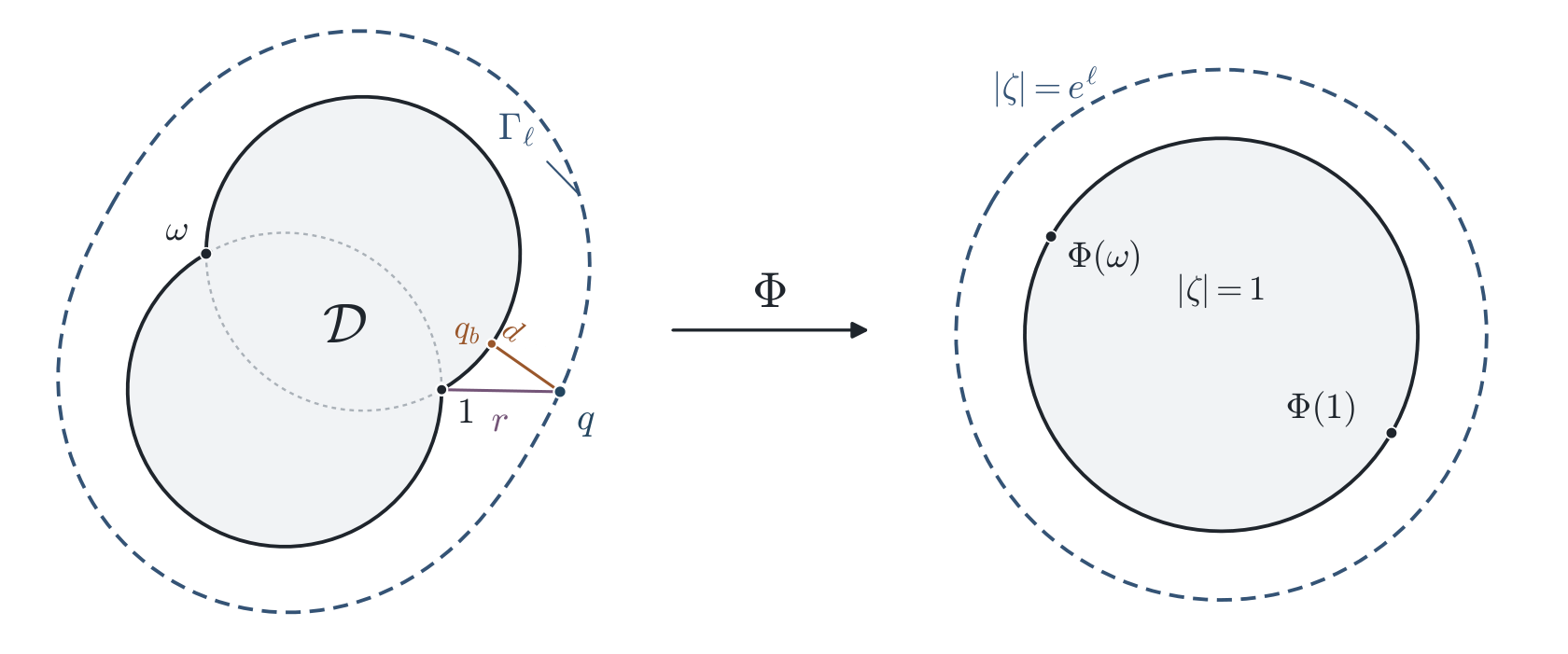}
  \caption{The exterior conformal map \(\Phi\) sends
  \(\partial\mathcal D\) to the unit circle and \(\Gamma_\ell\)
  to the circle \(|\zeta|=e^\ell\). For the point
  \(q\in\Gamma_\ell\), the purple
  segment has length \(r=|q-1|\). The orange segment joins \(q\)
  to a nearest point \(q_b\in\partial\mathcal D\) and has length
  \(d=\operatorname{dist}(q,\mathcal D)\). Near \(q=1\),
  \(d\asymp\ell/\sqrt r\). In the region \(r\asymp\ell^{2/3}\),
  this gives \(d\asymp\ell^{2/3}\).}
  \label{fig:exterior-collars}
\end{figure}

We now choose the contour as follows.
The two disks $\mathbb{D}$ and $T(\mathbb{D})$ have radius one and centers \(0\) and \(-\omega^2\).
Their boundary circles intersect at \(1\) and \(\omega\). Let
\begin{equation}\label{formulaofPhi}
    \Phi(q)=e^{-i\pi/6}\frac{1+v(q)}{1-v(q)}, \quad \mathrm{where}\ v=\left(\frac{q-1}{q-\omega}\right)^{3/2}.
\end{equation}
Choose the branch with \(v(\infty)=1\) and recall that
\(\chi=e^{i\pi/6}\). The fraction \((q-1)/(q-\omega)\) maps the
exterior of \(\mathcal D\) onto the sector \(|\arg w|<\pi/3\)
on the Riemann sphere, with \(q=\infty\) mapped to \(w=1\).
Thus \(\Phi\) maps the exterior conformally onto \(|\zeta|>1\),
with \(\Phi(1)=\chi^{-1}\), \(\Phi(\omega)=-\Phi(1)\), and
\(\Phi(\infty)=\infty\). For \(\ell>0\), choose the contour in
\eqref{eq:corner-first-trace-integral}--\eqref{eq:corner-y-integral}
to be the counterclockwise curve
\begin{equation}\label{eq:corner-exterior-collar}
 \Gamma_\ell=\{q\in\mathbb C\setminus\mathcal D:
                  \log |\Phi(q)|=\ell\}.
\end{equation}
Denote $r(q)=|q-1|$ and $d(q)=\operatorname{dist}(q,\mathcal D)$. For sufficiently small \(\ell>0\), we have
\begin{equation}\label{eq:collar-geometry}
  \frac{\ell}{\sqrt {r(q)}}\lesssim d(q)\lesssim\ell^{2/3},\quad q\in \Gamma_\ell.
\end{equation}
We derive these estimates from the inverse conformal map in the proof below.

\begin{lemma}\label{lem:corner-collar-estimates}
There are constants \(\ell_0>0\) and \(C>0\) such that the following
estimates hold for \(0<\ell\leq\ell_0\) and \(q_*\in\Gamma_\ell\).
The constant \(C\) and the constants implicit in \(\lesssim\) are
independent of \(h,\ell,j,A,P,q_*,z_*\).

\begin{itemize}
    \item[(a)] For every polynomial \(P\) of degree at most \(A\), 
\begin{equation}\label{eq:P-collar}
  \sup_{|q-q_*|\leq d(q_*)/4}|P(q)|
  \lesssim M(P)e^{CA\ell}d(q_*)^{-1/2},
\end{equation}
where $M(P)=\| P\|_{H^2(\mathbb{D})} + \| P\circ T\|_{H^2(\mathbb{D})} $.
    \item[(b)] Fix $z_*$ such that \(|z_*|\leq 2\) and
\(|q_*-T(z_*)|\geq d(q_*)/2\). For \(1/2\leq s\leq1\), define the following neighborhoods 
\[
\begin{aligned}
 \mathcal P_s &=
 \bigl\{q: |q-q_*|\leq 10^{-5}s d(q_*)\bigr\}\times \bigl\{z: |z-z_*|\leq 10^{-5}s d(q_*)\bigr\},\\
  \mathcal R_s &=
 \left\{(q,z): |q-q_*|\leq 10^{-5}s d(q_*),\ 
       |z-Z(q)|\leq 10^{-2}\frac{s r(q_*)^2}{|g(q)|}\right\}.
\end{aligned}
\]
Let \(\Theta=h(j+1)/\ell^2\). The rational functions in \eqref{eq:unprojected-corner} satisfy
\begin{equation}
\label{eq:corner-resonant-costs}
 \begin{aligned}
 \sup_{\mathcal{R}_{1/2}}|h B_j|
   &\lesssim \frac{h(j+1)}{d(q_*) r(q_*)^2}(C\Theta)^{2j}\sup_{|q-q_*|\leq d(q_*)/4}|P(q)|,\\
 \sup_{\mathcal{R}_{1/2}} |X_j|
   &\lesssim \frac{h(j+1)}{d(q_*) r(q_*)^4}(C\Theta)^{2j}\sup_{|q-q_*|\leq d(q_*)/4}|P(q)|,
 \end{aligned}
\end{equation}
and
\begin{equation}
\label{eq:corner-word-bounds}
 \begin{aligned}
 \sup_{\mathcal{R}_{1/2}} |U_j |  &\lesssim (C\Theta)^{2j} \sup_{|q-q_*|\leq d(q_*)/4}|P(q)|,\\
 \sup_{\mathcal{P}_{1/2}} |U_j | &\lesssim
         \ell^{2/3}(C\Theta)^{2j} \sup_{|q-q_*|\leq d(q_*)/4}|P(q)|,\qquad j\geq1,\\
 \sup_{\mathcal{P}_{1/2}} |h Q_1X_j | &\lesssim
         \ell^{2/3}(C\Theta)^{2j+2} \sup_{|q-q_*|\leq d(q_*)/4}|P(q)|.
 \end{aligned}
\end{equation}
\item[(c)] If \(A\geq1\), \(P(0)=0\), and \(h(A+2)^2\leq\Lambda\), the forcing
trace \(G_0\) in \eqref{eq:traces-corner} satisfies
\begin{equation}
\label{eq:corner-outgoing-correction}
 \sup_{T(z)\in\mathcal D}|G_0(z)+P(T(z))|
 \leq C_\Lambda(A+2)^{-1/6}
           \bigl(1+\log(A+2)\bigr)M(P).
\end{equation}
\end{itemize}
\end{lemma}

\begin{proof}

\emph{Polynomial bound.}
Let \(\Psi=\Phi^{-1}\), and write
\(\zeta_1=\Phi(1)\) and \(\zeta_2=\Phi(\omega)=-\zeta_1\).
Inverting the formula \eqref{formulaofPhi} for \(\Phi\) gives
\begin{equation}\label{eq:corner-explicit-inverse}
  u(\zeta)=\left(\frac{\zeta-\zeta_1}{\zeta+\zeta_1}\right)^{2/3},
  \qquad
  \Psi(\zeta)=\frac{1-\omega u(\zeta)}{1-u(\zeta)},
  \qquad |\zeta|>1.
\end{equation}
Write \(q_1=1\), \(q_2=\omega\). Near \(\zeta_j\),
\eqref{eq:corner-explicit-inverse} gives
\(|\Psi(\zeta)-q_j|\asymp|\zeta-\zeta_j|^{2/3}\) and
\begin{equation}\label{eq:corner-inverse-derivative-bound}
  |\Psi'(\zeta)|\asymp|\zeta-\zeta_j|^{-1/3}
  \qquad\text{near }\zeta_j,\quad j=1,2.
\end{equation}
Applying Koebe's quarter theorem \cite[Theorem~2.3]{DurenUnivalent}
to \(\Psi\) on \(B(\zeta,|\zeta|-1)\) and to \(\Phi\) on
\(B(q,d(q))\), where \(q=\Psi(\zeta)\), gives
\(d(q)\asymp (|\zeta|-1)|\Psi'(\zeta)|\).
On \(|\zeta|=e^\ell\) we have \(|\zeta|-1\asymp\ell\) and
\(|\zeta-\zeta_j|\geq e^\ell-1\). The two corner estimates above,
together with \(|\Psi'|\asymp1\) on the rest of the collar, give
\eqref{eq:collar-geometry}.

For \(\deg P\leq A\), define
\begin{equation}\label{eq:corner-hardy-transform}
  H(\zeta)=P(\Psi(\zeta))\zeta^{-A}\sqrt{\Psi'(\zeta)},
  \qquad |\zeta|>1.
\end{equation}
Since \(\Psi\) is conformal and $\Psi(\infty)=\infty$,
\(\Psi(\zeta)=a\zeta+b+O(\zeta^{-1})\) as \(\zeta\to\infty\), with
\(a\ne0\). Thus \(s\mapsto\Psi'(1/s)\) extends to a nonvanishing
holomorphic function on \(\mathbb D\), with value \(a\) at \(s=0\).
It admits a holomorphic square root there, which determines the
branch in \eqref{eq:corner-hardy-transform}. The degree bound on
\(P\) implies that \(s^A P(\Psi(1/s))\) is holomorphic at \(s=0\).
Consequently, \(F(s)=H(1/s)\) extends holomorphically to \(\mathbb D\).

We claim that \(F\in H^2(\mathbb D)\). Since \(P\circ\Psi\) is bounded
near the unit circle, \eqref{eq:corner-inverse-derivative-bound} gives,
for \(\rho>1\) sufficiently close to \(1\),
\[
  |H(\rho e^{i\theta})|^2
  \leq C_P\left(1+\sum_{j=1}^2
                 |e^{i\theta}-\zeta_j|^{-1/3}\right).
\]
The right-hand side is integrable in \(\theta\) and independent
of \(\rho\). The radial characterization of \(H^2\)
\cite[Section~2.3]{Duren} gives \(F\in H^2(\mathbb D)\). Moreover,
\begin{equation}\label{eq:corner-polynomial-hardy-norm}
  \begin{aligned}
  \|F\|_{H^2(\mathbb D)}^2
  &=\frac{1}{2\pi}\int_{\partial\mathcal D}|P(q)|^2\,|dq|\\
  &\leq \|P\|_{H^2(\mathbb D)}^2
       +\|P\circ T\|_{H^2(\mathbb D)}^2
  \leq M(P)^2.
  \end{aligned}
\end{equation}
Writing \(F(s)=\sum_{n\geq0}a_ns^n\), we apply Cauchy--Schwarz inequality to
\(H(\zeta)=\sum_{n\geq0}a_n\zeta^{-n}\) and use \eqref{eq:corner-hardy-transform} and
\eqref{eq:corner-polynomial-hardy-norm} to obtain
\begin{equation}\label{estimateofHzeta}
    |H(\zeta)|\leq M(P)(1-|\zeta|^{-2})^{-1/2}, \qquad |\zeta|>1.
\end{equation}
For $|q-q_*|\leq d(q_*)/4$, set \(\zeta=\Phi(q)\). By the Koebe quarter theorem
\cite[Theorem~2.3]{DurenUnivalent}, the image under \(\Phi\)
of \(B(q,d(q))\) contains the disk \(B(\zeta,d(q)|\Phi'(q)|/4)\). Since this image lies in \(\{|\zeta|>1\}\),
\begin{equation}\label{estimateofdq}
    d(q)\leq 4(|\zeta|-1)|\Psi'(\zeta)|.
\end{equation}
Solving \eqref{eq:corner-hardy-transform} for \(P(q)\) and
using \eqref{estimateofHzeta} and \eqref{estimateofdq}, we obtain
\[
  |P(q)|
  \lesssim M(P)e^{A\log|\Phi(q)|}d(q_*)^{-1/2}, \qquad |q-q_*|\leq d(q_*)/4.
\]
The function \(\log|\Phi|\) is positive and harmonic outside $\mathcal{D}$, and \(\log|\Phi(q_*)|=\ell\).
Harnack's inequality gives
\(\log|\Phi(q)|\lesssim \ell\) for \(|q-q_*|\leq d(q_*)/4\).
Thus, \eqref{eq:P-collar} holds.

\begin{figure}[tbp]
  \centering
  \includegraphics[width=\linewidth]{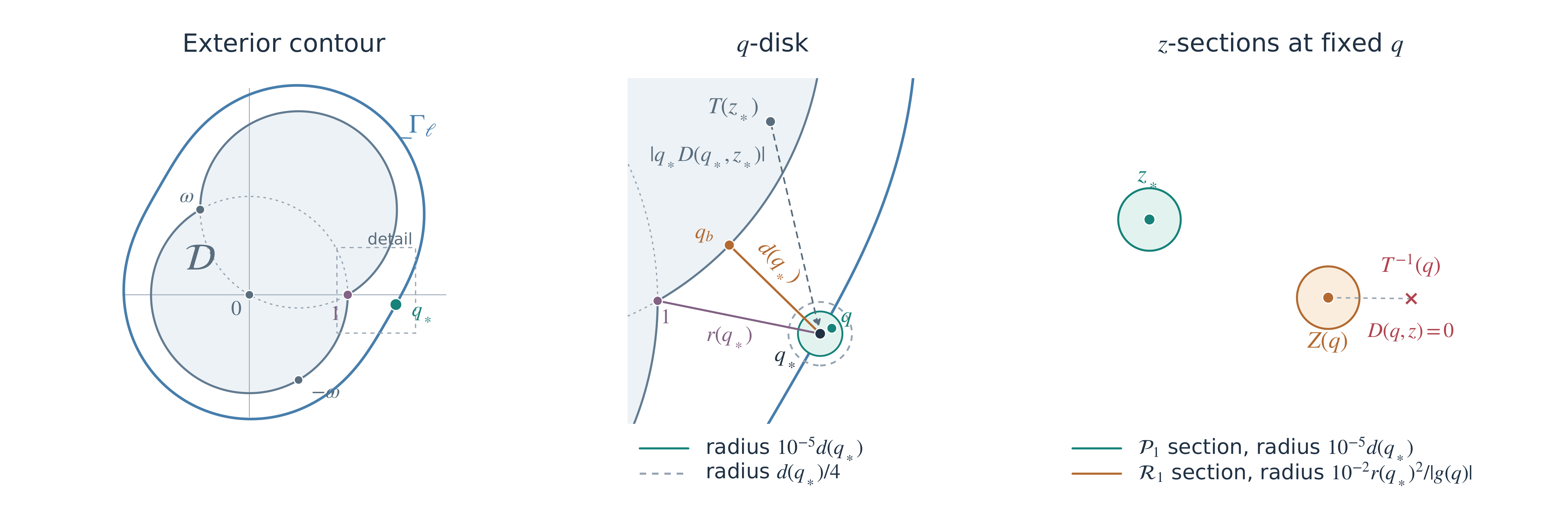}
  \caption{The exterior contour and the neighborhoods in
  Lemma~\ref{lem:corner-collar-estimates}.
  The left panel shows \(\mathcal D\), \(\Gamma_\ell\), and the
  center \(q_*\in\Gamma_\ell\).
  The middle panel shows \(r(q_*)=|q_*-1|\) and
  \(d(q_*)=|q_*-q_b|\), where \(q_b\) is a nearest point of
  \(\mathcal D\) to \(q_*\).
  The solid circle bounds the common \(q\)-disk of
  \(\mathcal P_1\) and \(\mathcal R_1\), and the dashed circle
  bounds the disk in \eqref{eq:P-collar}.
  The dashed segment from \(T(z_*)\) to \(q_*\) has length
  \(|q_*D(q_*,z_*)|\geq d(q_*)/2\).
  The right panel shows the \(z\)-sections at a fixed \(q\),
  centered at \(z_*\) and \(Z(q)\), respectively.
  The cross marks the zero \(z=T^{-1}(q)\) of \(D(q,z)\).}
  \label{fig:corner-collar-geometry}
\end{figure}

\emph{Bounds for the rational recursion.}
Fix \(j\geq0\) and the centers \(q_*,z_*\) from the statement. Write
\(d=d(q_*)\), \(r=r(q_*)\), and \(\|F\|_{\mathcal S}=\sup_{\mathcal S}|F|\)
within this part of the proof. By decreasing \(\ell_0\), we may assume
\(d\leq1/16\). Set
\[
  s_n=1-\frac{n}{4(j+2)},\qquad 0\leq n\leq 2(j+2).
\]
The gap between successive radii of the disks in \(\mathcal P_{s_n}\)
is \(10^{-5}d/(4(j+2))\). Cauchy's estimate therefore gives
\begin{equation}\label{eq:corner-cauchy-P}
  \|Q_\nu F\|_{\mathcal P_{s_{n+1}}}
  \lesssim \frac{j+1}{d}\|F\|_{\mathcal P_{s_n}},
  \qquad \nu=1,2,
\end{equation}
for \(0\leq n<2(j+2)\) and \(F\) holomorphic on a neighborhood of \(\mathcal P_{s_n}\).

We will use the following bounds
\begin{equation}\label{eq:corner-collar-g-bound}
\begin{aligned}
    & \frac{1}{r|g(q)|}= \frac{|q|}{|q_*-1| |q+\omega|}\lesssim d^{-1}, \qquad |q-q_*|\leq10^{-5}d, \\
    & |D(q,z)^{-1}|=\frac{|q|}{|q-T(z)|}\lesssim d^{-1} \quad\text{on }\mathcal P_1,
\end{aligned}
\end{equation}
where the second line follows from the requirement that $|q_*-T(z_*)|\geq d/2$. Moreover, since
\begin{equation}
    |Z(q)-T^{-1}(q)| = |q-T\circ Z(q)|\asymp \frac{r^2}{|g(q)|},
\end{equation}
we obtain
\begin{equation}\label{eq:corner-collar-multiplier-bounds}
    |zD(q,z)^{-1}|=\frac{|z||q|}{|q-T(z)|} \lesssim r^{-2} \quad\text{on }\mathcal R_1.
\end{equation}

For the derivative estimate on \(\mathcal R_s\), set
\[
  q(\tau)=e^{\beta\tau}q \quad \mathrm{and} \quad z(\tau)=e^{\bar\beta\tau}z
\]
for \((q,z)\in\mathcal R_{s_{n+1}}\). For an absolute constant \(c>0\) small enough, this curve stays
in \(\mathcal R_{s_n}\) for \(|\tau|\leq cd/(j+2)\).
Indeed, \(|q(\tau)-q|\lesssim|\tau|\), so its first component
stays in the \(q\)-disk at level \(s_n\). For the second component, by the first line of
\eqref{eq:corner-collar-g-bound},
\[
  \left|\frac{d}{d\tau}\bigl(g(q(\tau))z(\tau)+\omega^2\bigr)\right|
  \lesssim \frac{r}{|g(q)|}\lesssim \frac{r^2}{d}.
\]
The change in \(g(q(\tau))z(\tau)+\omega^2\) is bounded by
\(Cr^2|\tau|/d\). Choosing \(c\) small makes this change less than
\(10^{-2}r^2(s_n-s_{n+1})\), the gap in the second condition
defining \(\mathcal R_s\). Cauchy's estimate for
\(F(q(\tau),z(\tau))\) at \(\tau=0\), together with the term
\(\nu F\), gives
\begin{equation}\label{eq:corner-cauchy-R}
  \|Q_\nu F\|_{\mathcal R_{s_{n+1}}}
  \lesssim \frac{j+1}{d}\|F\|_{\mathcal R_{s_n}},
  \qquad \nu=1,2.
\end{equation}

Consider one step of \eqref{eq:unprojected-corner} with input \(U\)
and successive functions
\(Y,B,X\). Take \(0\leq n\leq 2(j+2)-2\). We use the transition from
\(\mathcal R_{s_n}\) to \(\mathcal R_{s_{n+1}}\) to estimate \(B\),
and the transition from \(\mathcal R_{s_{n+1}}\) to
\(\mathcal R_{s_{n+2}}\) below to estimate \(Q_1X\). Since
\(B=(Q_2-\bar\beta I)(zD^{-1}U)\),
\eqref{eq:corner-cauchy-R} and
\eqref{eq:corner-collar-multiplier-bounds} give
\[
  \|hB\|_{\mathcal R_{s_{n+1}}}
  \lesssim\frac{h(j+1)}{dr^2}\|U\|_{\mathcal R_{s_n}}.
\]
For fixed \(q\), the function \(h[B(q,z)-B(q,Z(q))]\) vanishes
at the center of the \(z\)-disk in \(\mathcal R_{s_{n+1}}\).
Schwarz's lemma on this disk gives
\[
  \big|h[B(q,z)-B(q,Z(q))]\big|
  \leq 2\|hB\|_{\mathcal R_{s_{n+1}}}
       \frac{|g(q)(z-Z(q))|}{10^{-2}s_{n+1}r^2}.
\]
Dividing by \(|g(q)(z-Z(q))|\) and extending by continuity
at \(z=Z(q)\), we obtain
\(\|X\|_{\mathcal R_{s_{n+1}}}
\lesssim r^{-2}\|hB\|_{\mathcal R_{s_{n+1}}}\).
The preceding bound for \(hB\) and a further application of
\eqref{eq:corner-cauchy-R} give
\begin{align}
  \|X\|_{\mathcal R_{s_{n+1}}}
  &\lesssim \frac{h(j+1)}{dr^4}\|U\|_{\mathcal R_{s_n}},
  \label{eq:corner-recursion-X-step}\\
  \|hQ_1X\|_{\mathcal R_{s_{n+2}}}
  &\lesssim \frac{h^2(j+1)^2}{d^2r^4}\|U\|_{\mathcal R_{s_n}}
   \lesssim \Theta^2\|U\|_{\mathcal R_{s_n}}.
  \label{eq:corner-recursion-R-step}
\end{align}
The last inequality follows from
\(\ell^4/(d^2r^4)\lesssim d^2/r^2\leq1\).

For the estimate on \(\mathcal P_s\), one verifies that, for \((q,z)\in\mathcal P_s\), 
\begin{equation}\label{eq:corner-physical-center-variation}
  |g(q)z-g(q_*)z_*|\leq4\cdot10^{-5}s d,
  \qquad
  |q-T(z)-(q_*-T(z_*))|\leq2\cdot10^{-5}s d.
\end{equation} 
Set
\[
  \begin{aligned}
  a_* &= |q_*-T(z_*)|,\\
  b_* &= |g(q_*)|\,|z_*-Z(q_*)|
       = |g(q_*)z_*+\omega^2|.
  \end{aligned}
\]

Since \(T\) is an isometry and
\(g(q)T^{-1}(q)+\omega^2=-\omega^2(q-1)^2/q\), we have
\[
 \tfrac12|g(q_*)|d\leq |g(q_*)|a_*
 \leq b_*+r^2/|q_*|.
\]
For \(r\leq1/4\), \(|q_*|\geq1\) and
\(|g(q_*)|=|q_*+\omega|/|q_*|\geq3/5\), so
\(d\leq(10/3)(b_*+r^2)\). For \(r\geq1/4\), we already have
\(d\leq1/16\leq r^2\).

If \(b_*\leq10^{-3}r^2\), these bounds give \(d\leq4r^2\).
For \(1/2\leq s\leq1\), \eqref{eq:corner-physical-center-variation}
then gives \(|g(q)z+\omega^2|\leq b_*+4\cdot10^{-5}sd
\leq10^{-2}sr^2\) on \(\mathcal P_s\), so
\(\mathcal P_s\subset\mathcal R_s\).
By \eqref{eq:corner-recursion-X-step} and \eqref{eq:corner-cauchy-P},
\[
  \|hQ_1X\|_{\mathcal P_{s_{n+2}}}
  \lesssim \frac{h^2(j+1)^2}{d^2r^4}\|U\|_{\mathcal R_{s_n}}
  \lesssim d\Theta^2\|U\|_{\mathcal R_{s_n}}.
\]
Here we used \(\ell^4/(d^2r^4)\lesssim d^2/r^2\lesssim d\).

If \(b_*>10^{-3}r^2\), the same bounds give
\(d\leq(10/3)(1001)b_*\), hence \(4\cdot10^{-5}d<0.14 b_*\).
Using also \(a_*\geq d/2\), \eqref{eq:corner-physical-center-variation} gives
\[
  |g(q)z+\omega^2|\asymp b_*,
  \qquad |D(q,z)|\asymp a_*, \qquad (q,z)\in\mathcal P_1.
\]
In the numerator of \(X\) in \eqref{eq:unprojected-corner},
we estimate \(B(q,z)\) on \(\mathcal P_{s_{n+1}}\) and
\(B(q,Z(q))\) on \(\mathcal R_{s_{n+1}}\). Writing
\(B=(Q_2-\bar\beta I)(zD^{-1}U)\), we use
\eqref{eq:corner-cauchy-P} and \eqref{eq:corner-cauchy-R}
with the respective bounds \(a_*^{-1}\) and \(r^{-2}\) for
\(|zD^{-1}|\), the latter from
\eqref{eq:corner-collar-multiplier-bounds}.
Dividing by the denominator of \(X\) gives
\[
  \|X\|_{\mathcal P_{s_{n+1}}}
  \lesssim \frac{h(j+1)}{d b_*}
  \left(
    \frac{\|U\|_{\mathcal P_{s_n}}}{a_*}
    +\frac{\|U\|_{\mathcal R_{s_n}}}{r^2}
  \right).
\]
One more application of \eqref{eq:corner-cauchy-P} gives
\[
  \|hQ_1X\|_{\mathcal P_{s_{n+2}}}
  \lesssim \frac{h^2(j+1)^2}{d^3r^2}
  \max\{\|U\|_{\mathcal P_{s_n}},\|U\|_{\mathcal R_{s_n}}\},
\]
Since \(\ell^4\lesssim d^4r^2\) by \eqref{eq:collar-geometry},
the coefficient is \(O(d\Theta^2)\). Combining the two cases gives
\begin{equation}\label{eq:corner-recursion-P-step}
  \|hQ_1X\|_{\mathcal P_{s_{n+2}}}
  \lesssim d\Theta^2
  \max\{\|U\|_{\mathcal P_{s_n}},\|U\|_{\mathcal R_{s_n}}\}.
\end{equation}

The initial input \(U_0=\omega^2q^{-1}P\) satisfies
\[
  \max\{\|U_0\|_{\mathcal P_1},\|U_0\|_{\mathcal R_1}\}
  \leq \sup_{|q-q_*|\leq d(q_*)/4}|P(q)|.
\]
Applying \eqref{eq:corner-recursion-R-step} and
\eqref{eq:corner-recursion-P-step} with \(n=2m\) for the step
from \(U_m\) to \(U_{m+1}\) bounds the maximum of the two
norms by a factor \(C^2\Theta^2\) at each step.
When \(j\geq1\), retain \(d\lesssim\ell^{2/3}\) in the last
step for \(U_j\) on \(\mathcal P_{s_{2j}}\). With input \(U_j\)
at level \(s_{2j}\), the estimates for \(hB_j,X_j\) use level
\(s_{2j+1}\), and the estimate for \(hQ_1X_j\) uses level
\(s_{2j+2}\). All these levels are at least \(1/2\).
This proves \eqref{eq:corner-resonant-costs} and
\eqref{eq:corner-word-bounds}.

\emph{Forcing correction.}
We use the uniform arclength bound
\begin{equation}\label{eq:corner-collar-arclength}
  \operatorname{length}\bigl(\Gamma_\ell\cap B(p,R)\bigr)
  \lesssim R,
  \qquad p\in\mathbb C,\quad R>0,\quad 0<\ell\leq\ell_0.
\end{equation}
To prove it, put \(\xi=(q-1)/(q-\omega)\) and
\(k=\tanh\ell\). On \(\Gamma_\ell\), \eqref{formulaofPhi} gives
\(v^2=\xi^3\) and \(2\Re v=k(1+|\xi|^3)\). Squaring and
eliminating \(|\xi|^3\) gives
\[
 \bigl[k^2(1+|\xi|^6)-2\Re(\xi^3)\bigr]^2
 =4(1-k^2)^2|\xi|^6 .
\]
After clearing denominators, \(\Gamma_\ell\) lies in the zero set
of a real polynomial of degree at most 12. The polynomial is nonzero,
as evaluation at \(q=1\) shows. Almost every vertical or horizontal
line therefore meets this curve at most 12 times. On
\(\Gamma_\ell\cap B(p,R)\), arclength is bounded by the sum of the
total variations of the two coordinates. Integrating these intersection
counts over coordinate intervals of length \(2R\) bounds that sum
by \(48R\), proving \eqref{eq:corner-collar-arclength}.

Fix \(T(z)\in\mathcal D\). Decomposing $\Gamma_\ell$
into dyadic annuli centered at \(T(z)\) and using
\eqref{eq:corner-collar-arclength} gives
\begin{equation}\label{eq:corner-collar-log-integral}
  \int_{\Gamma_\ell}\frac{|dq|}{|q-T(z)|}
  \lesssim 1+|\log\ell|.
\end{equation}

For \(0\leq j\leq A-1\), choose
\(\ell_j=c_0(j+1)/(A+2)\) in the \(j\)-th integral of
\eqref{eq:corner-forcing-integral}, where \(0<c_0\leq\ell_0\)
is fixed. Since \(h(A+2)^2\leq\Lambda\),
we have \(\Theta=h(j+1)/\ell_j^2\lesssim\Lambda/(j+1)\).
The bounds \eqref{eq:P-collar}, \eqref{eq:corner-word-bounds},
and \eqref{eq:corner-collar-log-integral} give
\[
  \left|\frac{h}{2\pi i}\int_{\Gamma_{\ell_j}}
    \frac{(Q_1X_j)(q,z)}{q-T(z)}\,dq\right|
  \lesssim M(P)e^{C(j+1)}
    \left(\frac{C\Lambda}{j+1}\right)^{2j+2}
    \ell_j^{1/6}(1+|\log\ell_j|).
\]
Finally, \(\ell_j^{1/6}\lesssim (A+2)^{-1/6}(j+1)^{1/6}\) and
\(1+|\log\ell_j|\lesssim1+\log(A+2)\). The series
\[
  \sum_{j=0}^{\infty} e^{C(j+1)}(j+1)^{1/6}
       \left(\frac{C\Lambda}{j+1}\right)^{2j+2}
\]
converges for each fixed \(\Lambda\). Summing over
\(0\leq j\leq A-1\) in \eqref{eq:corner-forcing-integral}
proves \eqref{eq:corner-outgoing-correction}.

\end{proof}

\subsection{Faber wave-packets and the corner limit}\label{app:faber-packets}

We construct forcing polynomials whose rescaled profile at \(q=1\)
is the function \(p_a\) in \eqref{eq:corner-profile}.

Fix \(a\in C_c^\infty((0,T_*))\), extend it by zero to \(\mathbb R\),
and set
\[
  \delta=h^{1/3},\qquad
  \Delta t=\frac{2}{3^{3/4}}\delta^{3/2}=\frac{2}{3^{3/4}}h^{1/2},\qquad
  A=\left\lceil T_*/\Delta t\right\rceil.
\]
Let \(\mathcal F_n\) be the \(n\)-th Faber polynomial
\cite{Suetin}, namely the unique polynomial such that
\begin{equation}
    \Phi(q)^n - \mathcal{F}_n(q)=O(q^{-1}) \quad \mathrm{as} \ q\rightarrow \infty.
\end{equation}
Define
\begin{equation}\label{eq:corner-faber-packet}
  \begin{aligned}
  \widetilde P_\delta(q)
    &=\frac{3\Delta t}{2\sqrt{\delta}}
      \sum_{n\geq0}a(n\Delta t)\frac{\mathcal F_n(q)}{\Phi(1)^n},\\
  P_\delta(q)&=\widetilde P_\delta(q)-\widetilde P_\delta(0).
  \end{aligned}
\end{equation}
The sum is finite, \(\deg P_\delta\leq A\), and \(P_\delta(0)=0\).
Thus, \(P_\delta\) is an admissible input for
Lemma~\ref{lem:corner-polynomial-lift}. Denote its lift by
\(u_h=u_h(a)\). Both \(P_\delta\) and \(u_h\) depend linearly on \(a\).

With \(\Psi=\Phi^{-1}\), for \(b>0\), put \(\ell=b\Delta t\) and parametrize \(\Gamma_\ell\) by
\[
  q_{\delta,b}(y)=\Psi\bigl(\Phi(1)e^{\Delta t(b+iy)}\bigr),
  \qquad -\pi/\Delta t< y\leq\pi/\Delta t.
\]
The parameter \(y\) increases in the positive orientation.
Write \(\widehat a(v)=\int_0^{T_*}a(t)e^{tv}\,dt\).

We construct \(\widetilde P_\delta\) by pulling back a semiclassical
wave packet from the circle to the exterior contour and taking its
Laurent polynomial part.

On \(\mathbb T=\mathbb R/(2\pi\mathbb Z)\), we use the semiclassical toroidal
quantization 
\[
  \bigl(\operatorname{Op}^{\mathbb T}_{\Delta t}(p)f\bigr)(\varphi)
  =\sum_{n\in\mathbb Z} e^{in\varphi}
       p(\varphi,n\Delta t)\widehat f(n),
  \qquad
  \widehat f(n)
  =\int_{\mathbb T}e^{-in\varphi'}f(\varphi')
       \,\frac{d\varphi'}{2\pi}.
\]
Let \(\delta_0\) be the Dirac distribution at the angular origin, whose Fourier
coefficients are all equal to \(1\). For \(b>0\), set
\[
  p_b(\varphi,\xi)=a(\xi)e^{b\xi}.
\]
The wave packet \(\operatorname{Op}^{\mathbb T}_{\Delta t}(p_b)\delta_0\)
therefore has \(n\)-th Fourier coefficient
\(a(n\Delta t)e^{bn\Delta t}\).

For \(q\) in the exterior of \(\mathcal D\), define
\[
  \rho_\delta(q)
  =\frac{3\Delta t}{2\sqrt\delta}
    \sum_{n\geq0}a(n\Delta t)
       \left(\frac{\Phi(q)}{\Phi(1)}\right)^n.
\]
Since \(\Phi(q_{\delta,b}(y))/\Phi(1)=e^{\Delta t(b+iy)}\), we have
\begin{equation}\label{eq:faber-density-wave-packet}
  \rho_\delta(q_{\delta,b}(y))
  =\frac{3\Delta t}{2\sqrt\delta}\,
    \bigl(\operatorname{Op}^{\mathbb T}_{\Delta t}(p_b)
          \delta_0\bigr)(\Delta t\,y).
\end{equation}
Applying \(\Pi_\infty\) term by term and using
\(\Pi_\infty(\Phi^n)=\mathcal F_n\) gives
\(\widetilde P_\delta=\Pi_\infty\rho_\delta\).

\begin{lemma}\label{lem:faber-angular-kernel}
For \(q\in\Gamma_{b\Delta t}\), write
\(\Phi(q)/\Phi(1)=e^{b\Delta t+i\theta}\), with
\(-\pi<\theta\leq\pi\). For every integer \(N\geq0\),
\begin{equation}\label{eq:faber-angular-bound}
  |\rho_\delta(q)|
  \leq C_N\delta^{-1/2}
        \left(1+\frac{|\theta|}{\Delta t}\right)^{-N}.
\end{equation}
Moreover, as \(\delta\to0^+\),
\begin{equation}\label{eq:corner-packet-density-limit}
  \sqrt\delta\,\rho_\delta(q_{\delta,b}(y))
  \longrightarrow \frac32\widehat a(b+iy)
\end{equation}
locally uniformly in \(y\). Both assertions are uniform for \(b\)
in compact subsets of \((0,\infty)\).
\end{lemma}

\begin{proof}
Apply Poisson summation to the function
\(t\mapsto a(t)e^{bt+i\theta t/\Delta t}\) in
\(C_c^\infty(\mathbb R)\). Using
\(\widehat a(v)=\int_{\mathbb R}a(t)e^{tv}\,dt\) and reindexing
\(k\mapsto-k\) on the Fourier side, we obtain
\[
  \Delta t\sum_{n\in\mathbb Z}
       a(n\Delta t)e^{bn\Delta t}e^{in\theta}
  =\sum_{k\in\mathbb Z}
       \widehat a\left(b+i\frac{\theta+2\pi k}{\Delta t}\right).
\]
By the definition of \(\rho_\delta\), this gives
\begin{equation}\label{eq:faber-kernel-periodization}
  \sqrt\delta\,\rho_\delta(q)
  =\frac32\sum_{k\in\mathbb Z}
    \widehat a\left(b+i\frac{\theta+2\pi k}{\Delta t}\right).
\end{equation}

The function \(y\mapsto\widehat a(b+iy)\) is Schwartz, uniformly
for \(b\) in compact subsets of \((0,\infty)\). The \(k=0\) term
in \eqref{eq:faber-kernel-periodization} is bounded by
\(C_N(1+|\theta|/\Delta t)^{-N}\). For \(k\ne0\),
\(|\theta+2\pi k|\geq\pi|k|\), so the sum of the remaining
terms is \(O_M((\Delta t)^M)\) for every \(M>1\), uniformly in
\(|\theta|\leq\pi\). Taking \(M>N+1\) proves
\eqref{eq:faber-angular-bound}.

At \(q=q_{\delta,b}(y)\), we have \(\theta=\Delta t\,y\).
The \(k=0\) term in \eqref{eq:faber-kernel-periodization} gives \(\frac32\widehat a(b+iy)\), and the remaining
terms tend to zero locally uniformly in \(y\). This proves
\eqref{eq:corner-packet-density-limit}.
\end{proof}

\begin{figure}[htbp]
  \centering
  \includegraphics[width=\linewidth]{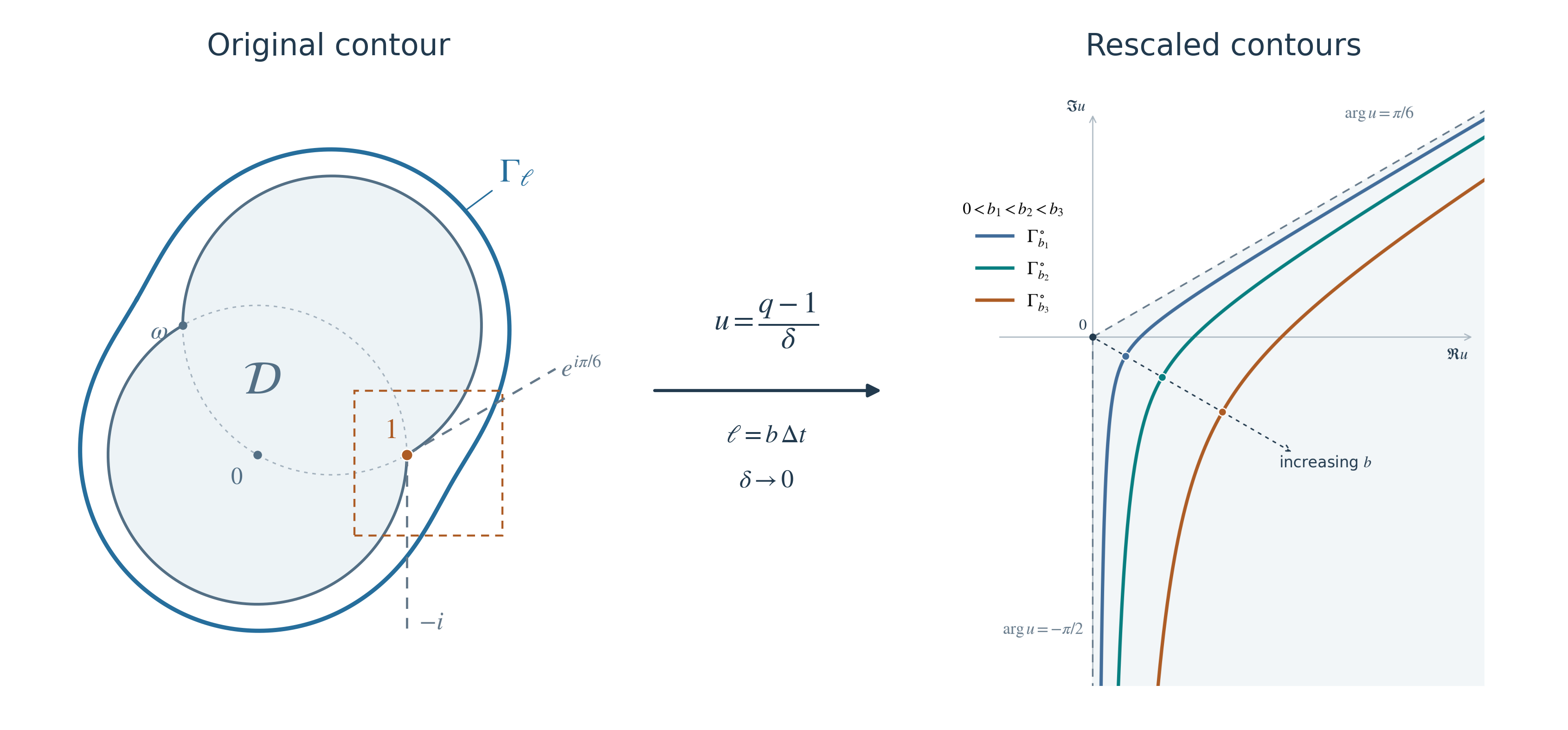}
  \caption{Corner scaling of the exterior contour \(\Gamma_\ell\).
  The dashed box marks a neighborhood of \(q=1\).
  For each fixed \(b>0\), the rescaling \(u=(q-1)/\delta\),
  with \(\ell=b\Delta t\), gives the limiting contour
  \(\Gamma_b^\circ\) as \(\delta\to0\).
  The right panel shows the limits for \(0<b_1<b_2<b_3\).
  The gray dashed rays at \(q=1\) correspond to the rays at
  \(u=0\) in the rescaled coordinates.}
  \label{fig:corner-contour-family}
\end{figure}

\begin{lemma}\label{lem:corner-faber-profile}
As \(\delta\to0^+\),
\begin{equation}\label{eq:packet-limit}
  \sqrt\delta\,P_\delta(1+\delta s)\longrightarrow p_a(s)
\end{equation}
locally uniformly in \(s\in\mathbb C\), together with all
holomorphic derivatives.

For \(b>0\), the rescaled parametrization satisfies
\begin{equation}\label{eq:corner-rescaled-contour-limit}
  \frac{q_{\delta,b}(y)-1}{\delta}
  \longrightarrow u_b(y):=\chi^{-1}(b+iy)^{2/3}
  \quad\text{in }C^1_{\mathrm{loc}}(\mathbb R_y),
\end{equation}
uniformly for \(b\) in compact subsets of \((0,\infty)\).
Let \(\Gamma_b^\circ=u_b(\mathbb R)\) be oriented by increasing
\(y\). On the component of \(\mathbb C\setminus\Gamma_b^\circ\)
containing \(0\), we have
\begin{equation}\label{eq:corner-packet-cauchy}
  p_a(s)=\frac32\frac{1}{2\pi i}
    \int_{\Gamma_b^\circ}
      \frac{\widehat a((\chi u)^{3/2})}{u-s}\,du,
  \qquad
  (\chi u_b(y))^{3/2}=b+iy .
\end{equation}
\end{lemma}

\begin{proof}
Since \(\widetilde P_\delta=\Pi_\infty\rho_\delta\), for \(q_0\) in the bounded component of
\(\mathbb C\setminus\Gamma_\ell\),
\begin{equation}\label{eq:corner-faber-cauchy}
  \widetilde P_\delta(q_0)
  =\frac{1}{2\pi i}\int_{\Gamma_\ell}
       \frac{\rho_\delta(q)}{q-q_0}\,dq.
\end{equation}
By \eqref{eq:corner-explicit-inverse}, for small \(\eta\) in the
right half-plane,
\[
  \Psi(\Phi(1)e^\eta)-1
  =(1-\omega)\frac{\tanh(\eta/2)^{2/3}}
                   {1-\tanh(\eta/2)^{2/3}}
  =\frac{1-\omega}{2^{2/3}}\eta^{2/3}
       \bigl(1+O(|\eta|^{2/3})\bigr).
\]
The expansion is analytic in
\(\eta^{2/3}\). Substituting \(\eta=\Delta t(b+iy)\) and using
\(1-\omega=\sqrt3\,\chi^{-1}\) proves
\eqref{eq:corner-rescaled-contour-limit}, including convergence
of the first derivative. On a fixed sufficiently small angular
interval \(|\Delta t\,y|\leq\theta_0\), the same expansion gives
\begin{equation}\label{eq:corner-packet-parametrization}
  |q_{\delta,b}(y)-1|\asymp_b\delta(1+|y|)^{2/3},
  \qquad
  |q'_{\delta,b}(y)|\lesssim_b\delta(1+|y|)^{-1/3}.
\end{equation}
On the complementary arc, \(|q-1|\) is bounded below uniformly
for small \(\delta\), since \(\Psi\) extends continuously and
injectively to the boundary circle.

For fixed \(b>0\), we record the following weighted bound for
use in estimating the Cauchy integral on the two trace circles:
\begin{equation}\label{eq:corner-packet-density-mass}
  \int_{\Gamma_\ell}
     \left(1+\frac{\delta+|q-1|}{d(q)}\right)
     |\rho_\delta(q)|\,|dq|
  \lesssim_b \sqrt\delta .
\end{equation}
Indeed, on the local arc, \eqref{eq:collar-geometry} and
\eqref{eq:corner-packet-parametrization} give
\[
  \frac{\delta+|q-1|}{d(q)}
  \lesssim
  \frac{(\delta+|q-1|)\sqrt{|q-1|}}{\ell}
  \lesssim_b 1+|y|.
\]
Using \eqref{eq:faber-angular-bound} with \(N=2\), we bound the
weighted integrand there by
\(C_b\sqrt\delta(1+|y|)^{-4/3}\,dy\). On the complementary
arc, \(d(q)\gtrsim\ell\) by \eqref{eq:collar-geometry}, and
the length is uniformly bounded by \eqref{eq:corner-collar-arclength}.
Since \(|\theta|\geq\theta_0\) there,
\eqref{eq:faber-angular-bound} with \(N=2\) bounds this
contribution by \(O_b(\delta^{-1/2}(\Delta t)^2/\ell)=O_b(\delta)\).
This proves \eqref{eq:corner-packet-density-mass}. In particular,
\eqref{eq:corner-faber-cauchy} gives
\begin{equation}\label{eq:corner-packet-center-values}
  |\widetilde P_\delta(0)|+|P_\delta(T(0))|
  =O(\sqrt\delta).
\end{equation}

We identify the limiting Cauchy integral for any \(b>0\).
The change of variables \(v=(\chi u)^{3/2}\) transforms
the right-hand side of \eqref{eq:corner-packet-cauchy} into
\[
  \frac{1}{2\pi i}\int_{b-i\infty}^{b+i\infty}
       \frac{\widehat a(v)}{v(1-\chi s v^{-2/3})}\,dv .
\]
For \(|s|<b^{2/3}\), we expand the denominator geometrically and use
\[
  \frac{1}{2\pi i}\int_{b-i\infty}^{b+i\infty}
      \widehat a(v)v^{-\gamma}\,dv
  =\frac{1}{\Gamma(\gamma)}
       \int_0^{T_*}a(t)t^{\gamma-1}\,dt,
  \qquad \gamma>0.
\]
This identity follows by inserting the Laplace representation of
\(v^{-\gamma}\) and applying Fourier inversion to \(e^{bt}a(t)\).
The rapid decay of \(\widehat a(b+iy)\) and the integrability of
\(e^{-bt}t^{\gamma-1}\) justify the interchange. Taking
\(\gamma=1+2m/3\) in the \(m\)-th term gives the series of \(p_a\)
in \eqref{eq:corner-profile}. Both sides are holomorphic on the
component containing \(0\), so the identity theorem proves
\eqref{eq:corner-packet-cauchy} on that component.

Finally, we fix \(R>0\). Since \(d(q)\leq |q-1|\),
\eqref{eq:collar-geometry} gives \(|q-1|\gtrsim\ell^{2/3}\).
Choose \(b\) large enough that \(R<b^{2/3}\) and
\(\inf_{\Gamma_\ell}|q-1|>2R\delta\) for small \(\delta\).
For \(|s|\leq R\), the point \(1+\delta s\) then lies inside
\(\Gamma_\ell\), and
\(|q-1-\delta s|\geq |q-1|/2\) on the contour.
By \eqref{eq:faber-angular-bound} and
\eqref{eq:corner-packet-parametrization}, the local part of the
rescaled Cauchy integral is dominated by \(C_b(1+|y|)^{-2}\,dy\).
The complementary part tends to zero by
\eqref{eq:faber-angular-bound} and the uniform length bound.
Thus, \eqref{eq:corner-rescaled-contour-limit} and
\eqref{eq:corner-packet-density-limit} give \(\sqrt\delta\,\widetilde P_\delta(1+\delta s)\to p_a(s)\)
uniformly for \(|s|\leq R\), with the limit identified by
\eqref{eq:corner-packet-cauchy}. By
\eqref{eq:corner-packet-center-values}, the subtracted constant
changes the rescaled expression by \(O(\delta)\). This proves
\eqref{eq:packet-limit}, with convergence of all derivatives by
Cauchy's formula on larger disks.
\end{proof}

\begin{lemma}\label{lem:corner-faber-outgoing}
The two circle norms satisfy
\begin{equation}\label{eq:corner-packet-circle-norm-limit}
  \lim_{\delta\to0^+}
  \left(\|P_\delta\|_{H^2(\mathbb D)}^2+
        \|P_\delta\circ T\|_{H^2(\mathbb D)}^2\right)
  =
  \int_{\mathbb R}
    \bigl(|p_a(iy)|^2+|p_a(-i\omega y)|^2\bigr)\frac{dy}{2\pi}.
\end{equation}
In particular, \(M(P_\delta)=O(1)\). The lifted forcing has
the same squared-norm limit:
\begin{equation}\label{eq:corner-outgoing-norm-limit}
  \lim_{h\to0^+}\|V^{-1/2}M_hu_h\|^2
  =
  \int_{\mathbb R}
    \bigl(|p_a(iy)|^2+|p_a(-i\omega y)|^2\bigr)\frac{dy}{2\pi}.
\end{equation}
\end{lemma}

\begin{proof}
Fix \(b>0\), we set \(\ell=b\Delta t\), and take
\(q_0\in\partial\mathbb D\cup T(\partial\mathbb D)\).
Since \(q_0\in\mathcal D\), the triangle inequality gives
\[
  \frac{\delta+|q_0-1|}{|q-q_0|}
  \leq 1+\frac{\delta+|q-1|}{d(q)}
  \qquad(q\in\Gamma_\ell).
\]
Thus, \eqref{eq:corner-faber-cauchy} and
\eqref{eq:corner-packet-density-mass} give
\((\delta+|q_0-1|)|\widetilde P_\delta(q_0)|\lesssim\sqrt\delta\).
Using \eqref{eq:corner-packet-center-values} for the subtracted
constant and the boundedness of \(|q_0-1|\), we obtain
\begin{equation}\label{eq:corner-packet-tail}
  |P_\delta(q_0)|
  \lesssim\delta^{-1/2}(1+|q_0-1|/\delta)^{-1}.
\end{equation}

Parametrize the two circles by \(q_0=e^{i\delta y}\) and
\(q_0=T(e^{i\delta y})\), with \(-\pi<\delta y\leq\pi\).
In these parametrizations the normalized arclength is
\(\delta\,dy/(2\pi)\), and \(|q_0-1|\asymp\delta|y|\).
The rescaled displacements \((q_0-1)/\delta\) tend to \(iy\)
and \(-i\omega y\), respectively. By \eqref{eq:packet-limit},
\(\sqrt\delta P_\delta(q_0)\) therefore converges to the
corresponding value of \(p_a\). Its squared modulus is bounded by
\(C(1+|y|)^{-2}\) by \eqref{eq:corner-packet-tail}.
Extending the integrands by zero outside the parameter
interval, dominated convergence proves
\eqref{eq:corner-packet-circle-norm-limit}.

Since \(A\to\infty\), \(h(A+2)^2=O(1)\), and \(M(P_\delta)=O(1)\),
\eqref{eq:corner-outgoing-correction} gives
\[
  \|G_0+P_\delta\circ T\|_{L^\infty(\overline{\mathbb D})}=o(1).
\]
The same bound holds in \(H^2(\mathbb D)\), so the squared norms
of \(G_0\) and \(P_\delta\circ T\) differ by \(o(1)\).
Also, \(G_0(0)=o(1)\) by \eqref{eq:corner-packet-center-values}.
Substitution in \eqref{eq:corner-lattice-trace-norms}, followed
by \eqref{eq:corner-packet-circle-norm-limit}, proves
\eqref{eq:corner-outgoing-norm-limit}.
\end{proof}

\subsection{Projection and identification of the state traces}
\label{subsec:corner-projection}

Let \(F_h\) and \(F_{0,h}\) be the state traces of the lift of
\(P_\delta\) in \eqref{eq:corner-faber-packet}, where \(\delta=h^{1/3}\).
The first trace is obtained by projecting the rescaled recursion and
identifying it with the series \eqref{definingseriesforYf} at
\(\varepsilon=1\). The lower component equation then determines the
limit of the second trace.

\begin{lemma}\label{lem:corner-state-traces}
As \(h\to0^+\), locally uniformly for \(s\in\mathbb C\),
\begin{align}
  \sqrt\delta\,F_h(1+\delta s)&\longrightarrow \omega p_{S_1a}(s),
  \label{eq:corner-first-incoming-limit}\\
  \sqrt\delta\,F_{0,h}(1+\delta s)
     &\longrightarrow -\omega^2p_{S_1a}(-\omega s).
  \label{eq:corner-second-incoming-limit}
\end{align}
\end{lemma}

\begin{proof}
\emph{Limit of the rational recursion.}
For \(q=1+\delta s\) with \(s\ne0\), use the transverse variable
\[
  w=\frac{g(q)(z-Z(q))}{(1-q^{-1})^2},\qquad
  z=\frac{(1-q^{-1})^2w-\omega^2}{g(q)}.
\]
In particular, \(z=Z(q)\) corresponds to \(w=0\). We have
\begin{equation}\label{eq:corner-resonant-derivative}
  Q_\nu=\nu+\beta q\partial_q
        +\frac{\bar\beta z-2\beta q^{-1}w}{1-q^{-1}}\partial_w,
  \qquad \nu=1,2,
\end{equation}
Since \(g(1)=-\omega^2\),
we have \(z\to1\), \(\delta^2D^{-1}\to-\omega^2/[s^2(1+\omega w)]\),
and \(\delta^{-2}g(q)(z-Z(q))\to s^2w\). Equation
\eqref{eq:corner-resonant-derivative} gives the coefficientwise limit
\begin{equation}\label{eq:corner-limit-derivative}
  \delta Q_\nu\longrightarrow
  \mathcal Q=\beta\partial_s+s^{-1}(\bar\beta-2\beta w)\partial_w.
\end{equation}
These limits are locally uniform for \(s\ne0\) and \(|w|<1/2\).

For each fixed \(j\), let \(U_j^\circ,Y_j^\circ,B_j^\circ,X_j^\circ\)
denote the limits of \(\sqrt\delta\,U_j,\delta^{5/2}Y_j,\delta^{7/2}B_j,
\delta^{5/2}X_j\), respectively, in these variables. The initial limit
follows from \eqref{eq:packet-limit}. The scaled factors above and
\eqref{eq:corner-limit-derivative} give the limits inductively in
\eqref{eq:unprojected-corner}, using Cauchy's formula for derivatives
and for the removable divided difference at \(w=0\). Thus, the limits
are locally uniform and satisfy
\begin{equation}\label{eq:corner-scaled-recursion}
  \begin{aligned}
    U_0^\circ&=\omega^2p_a,&
    Y_j^\circ&=-\frac{\omega^2}{s^2(1+\omega w)}U_j^\circ,\\
    B_j^\circ&=\mathcal QY_j^\circ,&
    X_j^\circ&=-\frac{B_j^\circ(s,w)-B_j^\circ(s,0)}{s^2w},\\
    U_{j+1}^\circ&=\omega^2\mathcal Q X_j^\circ,&
    F_j^\circ(s)&=\omega^{-2}B_j^\circ(s,0).
  \end{aligned}
\end{equation}
In particular, \(F_j^\circ\) is the limit of
\(\omega^{-2}\sqrt\delta\,hB_j(1+\delta s,Z(1+\delta s))\).

\medskip
\emph{Expression in the Hardy variable.}
Set \(v=-\omega w/(1+\omega w)\) and use \(B,M\) from
\eqref{eq:hardy-mode-operators}. We have
\[
  \mathcal Q=\beta s^{-1}\bigl(s\partial_s+(1-v^2)\partial_v\bigr).
\]
With $\mathscr E:=s^{-3}(s\partial_s-I+B)$, we have
\begin{equation}\label{eq:corner-hardy-word}
  \begin{aligned}
  \mathcal Q(s^{-2}M^*H)&=\beta M^*\mathscr EH,\\
  \frac{(M^*H)(s,v)-(M^*H)(s,0)}{w}
    &=-\omega M^*MH.
  \end{aligned}
\end{equation}
Here, \(M^*\) acts by multiplication by \(1+v\). Substituting
\eqref{eq:corner-hardy-word} into \eqref{eq:corner-scaled-recursion}
first gives \(B_j^\circ=\bar\beta M^*\mathscr EU_j^\circ\) and
\(X_j^\circ=\omega\bar\beta s^{-2}M^*M\mathscr EU_j^\circ\).
Since \(\beta\bar\beta=3\), it follows that
\begin{equation}\label{eq:corner-unprojected-word}
  U_{j+1}^\circ=3M^*\mathscr E M\mathscr EU_j^\circ,
  \qquad
  F_j^\circ=\bar\beta
    \bigl[\mathscr E(3M^*\mathscr E M\mathscr E)^jp_a\bigr]_{v=0}.
\end{equation}
The initial profile \(p_a\) is constant in \(v\). In particular,
\(F_j^\circ(s)\) is \(s^{-6j-3}\) times a polynomial in
\(s\partial_s\) applied to \(p_a(s)\), and its only possible pole
is at \(s=0\).

\medskip
\emph{Passage to the Laurent projection.}
Write \(F_h^{(j)}=\omega^{-2}\Pi_\infty[hB_j(q,Z(q))]\), the
\(j\)-th summand of \(F_h\) in \eqref{eq:traces-corner}. Fix \(R>0\)
and choose \(c_R>0\) so that the contours at levels
\begin{equation}\label{eq:corner-state-collar-levels}
  \ell_j=\min\{\ell_0,c_R(j+1)/(A+2)\},\qquad 0\leq j<A,
\end{equation}
satisfy \(r(q)\geq 2R\delta\) for all sufficiently small \(\delta\).
Indeed, \eqref{eq:collar-geometry} and \(d(q)\leq r(q)\) imply
\(r(q)\gtrsim\ell_j^{2/3}\), and \(A+2\asymp\delta^{-3/2}\).
Thus, \(1+\delta s\) for \(|s|\leq R\) lies inside each contour.
The finite poles lie in \(\{0,1,-\omega\}\subset\mathcal D\) by
Lemma~\ref{lem:corner-rational-poles}. The projection formula
\eqref{eq:corner-cauchy-projection} gives
\begin{equation}\label{eq:corner-first-trace-scaled-integral}
  \sqrt\delta\,F_h^{(j)}(1+\delta s)
   =\frac{1}{2\pi i}\int_{\Gamma_{\ell_j}}
     \frac{\omega^{-2}\sqrt\delta\,hB_j(q,Z(q))}{q-1-\delta s}\,dq .
\end{equation}

In the estimates below, \(\Theta=h(j+1)/\ell_j^2\). On
\(\Gamma_{\ell_j}\), use \eqref{eq:corner-resonant-costs} with
\(q_*=q\) and \(z_*=0\), which is admissible since
\(T(0)\in\mathcal D\). By \eqref{eq:P-collar},
\eqref{eq:collar-geometry}, and \(|q-1-\delta s|\geq r(q)/2\),
\begin{equation}\label{eq:corner-incoming-word-majorant}
  \begin{aligned}
  \sup_{|s|\leq R}|F_h^{(j)}(1+\delta s)|
  &\lesssim M(P_\delta)e^{CA\ell_j}(C\Theta)^{2j}
    h(j+1)\ell_j^{-3/2}
    \int_{\Gamma_{\ell_j}}r(q)^{-9/4}\,|dq|\\
  &\lesssim M(P_\delta)e^{CA\ell_j}
    (C\Theta)^{2j+1}\ell_j^{-1/3}.
  \end{aligned}
\end{equation}
For the second inequality, \eqref{eq:corner-collar-arclength} gives
\begin{equation}\label{eq:corner-collar-dyadic-tail}
  \int_{\Gamma_\ell\cap\{r(q)\geq t\}}r(q)^{-p}\,|dq|
  \lesssim_p\sum_{m\geq0}(2^mt)^{1-p}\lesssim_p t^{1-p},
  \qquad p>1,\quad t>0.
\end{equation}
Taking \(p=9/4\) and \(t\) a constant multiple of \(\ell_j^{2/3}\)
gives the bound \(\ell_j^{-5/6}\) for the integral above.
Since \(\ell_j\asymp_R(j+1)/(A+2)\),
we have \(A\ell_j\lesssim_R j+1\), \(\Theta\lesssim_R(j+1)^{-1}\),
and \(\sqrt\delta\,\ell_j^{-1/3}\lesssim_R(j+1)^{-1/3}\).
Together with \(M(P_\delta)=O(1)\) from
Lemma~\ref{lem:corner-faber-outgoing}, these bounds give a summable
majorant for the rescaled summands, uniform in \(h\).

For fixed \(j\), \(\ell_j/\Delta t\to b_j=c_R(j+1)/T_*\).
In \eqref{eq:corner-first-trace-scaled-integral}, the part with
\(r(q)>L\delta\) is \(O_{R,j}(L^{-5/4})\) for \(L\geq1\).
Indeed, \eqref{eq:corner-collar-dyadic-tail} bounds the integral
of \(r(q)^{-9/4}\) on that part by \(C(L\delta)^{-5/4}\).
After multiplication by \(\sqrt\delta\), its coefficient in
\eqref{eq:corner-incoming-word-majorant} is \(O_{R,j}(\delta^{5/4})\).
By \eqref{eq:corner-packet-parametrization}, the parts with
\(r(q)\leq L\delta\) lie in bounded \(y\)-intervals for fixed \(L\).
On bounded intervals of the contour parameter \(y\), the
contour and its derivative converge by
\eqref{eq:corner-rescaled-contour-limit}, and the integrand
converges by \eqref{eq:corner-scaled-recursion}. Therefore, the tail bound
gives
\begin{equation}\label{eq:corner-limiting-projection}
  \sqrt\delta\,F_h^{(j)}(1+\delta s)\longrightarrow
  \frac{1}{2\pi i}\int_{\Gamma_{b_j}^\circ}\frac{F_j^\circ(u)}{u-s}\,du,
  \qquad |s|\leq R,
\end{equation}
uniformly on the indicated disk.

Let \(\Pi_+\) denote removal of the Laurent principal part at \(s=0\).
To identify the integral in \eqref{eq:corner-limiting-projection},
close \(\Gamma_{b_j}^\circ\) by the arc of \(|u|=L\) on the side
containing \(0\). Fix \(b>b_j\). This arc has distance
\(\gtrsim L^{-1/2}\) from \(\Gamma_b^\circ\). Indeed, pairs of
points at distance at most \(1\) lie near one of the two limiting rays,
where the same branch of \((\chi u)^{3/2}\) is holomorphic.
The real part of this power is at most \(b_j\) on the arc near those
points and equals \(b\) on \(\Gamma_b^\circ\). Its derivative
along the joining segment is \(O(L^{1/2})\). The density in
\eqref{eq:corner-packet-cauchy} on \(\Gamma_b^\circ\) is integrable
in arclength by rapid decay of \(\widehat a(b+iy)\). Differentiating
that Cauchy integral gives \(p_a^{(m)}(u)=O_m(L^{(m+1)/2})\) on
the closing arc. By \eqref{eq:corner-unprojected-word}, the polynomial
in \(u\partial_u\) defining \(u^{6j+3}F_j^\circ(u)\) has degree at most
\(2j+1\). Thus, \(F_j^\circ(u)=O_j(L^{-3j-1})\) on the arc, and its
contribution to \eqref{eq:corner-limiting-projection} tends to zero.
The residues at
\(u=s\) and \(u=0\) consequently give
\begin{equation}\label{eq:corner-projected-word}
  (\Pi_+F_j^\circ)(s)=
  \bar\beta\,\bigl[\Pi_+\mathscr E
     (3M^*\mathscr E M\mathscr E)^jp_a\bigr]_{v=0}
\end{equation}
for the limit in \eqref{eq:corner-limiting-projection}, including
\(s=0\) by holomorphy.

\medskip
\emph{Identification of the first trace.}
Let \(\mathfrak F\) be the transform \(a\mapsto p_a\) in
\eqref{eq:corner-profile}, extended coefficientwise to polynomials
in \(v\) with coefficients in \(L^1(0,T_*)\) extended by zero.
Because
\(\mathscr E\) lowers Laurent exponents in \(s\) by three and
\(M,M^*\) preserve them, \(\Pi_+\) may be applied after each
\(\mathscr E\) in \eqref{eq:corner-projected-word}. For \(n\geq0\),
Fubini's identity in \eqref{eq:hardy-time-operators} gives
\[
  \int_0^\infty t^{2n/3}(\mathcal L a)(t)\,dt
  =\frac{(n+2+B)\int_0^\infty t^{2n/3+2}a(t)\,dt}
        {(2n/3+1)(2n/3+2)}.
\]
In the defining series of \(\mathfrak F\), the coefficient of
\(s^n\) in \(\Pi_+\mathscr E\mathfrak F a\) comes from the
\(s^{n+3}\) term, with multiplier \(n+2+B\). The Gamma recurrence
and \(\chi^3=i\) therefore give
\begin{equation}\label{eq:corner-moment-intertwining}
  \Pi_+\mathscr E\mathfrak F a=i\mathfrak F(\mathcal L a).
\end{equation}
Since \(\mathfrak F\) commutes with \(M,M^*\) and with evaluation
at \(v=0\), \eqref{eq:corner-moment-intertwining} turns the two
operators \(\mathscr E\) in each iteration into \(i\mathcal L\).
The outer factor gives \(i\bar\beta=\omega\sqrt3\). Summing
\eqref{eq:corner-projected-word} therefore gives \(\omega p_{S_1a}\)
by \eqref{definingseriesforYf} and \eqref{eq:wall-transfer}. The
sum commutes with \(\mathfrak F\) because
Lemma~\ref{lem:hardy-iteration} gives uniform convergence on the
common time support and the profile kernel is bounded there for
\(s\) in compact sets. The summable majorant from
\eqref{eq:corner-incoming-word-majorant} allows termwise passage
to the limit in \(\sqrt\delta\,F_h\). This proves
\eqref{eq:corner-first-incoming-limit}.

\medskip
\emph{The second state trace.}
For \(z\) near \(1\), the coefficient of \(\mathbf x\) in
\eqref{eq:lower-poly} vanishes at
\begin{equation}\label{eq:corner-other-axis-root}
  q=C(z):=-\frac{\omega z}{z+\omega^2},
  \qquad C(1)=1,\qquad C'(1)=-\omega.
\end{equation}
Evaluating \eqref{eq:lower-poly} there and dividing by \(\omega z\) gives
\begin{equation}\label{eq:corner-second-incoming-equation}
  F_{0,h}(z)=-\omega\,\frac{C(z)}{z}F_h(C(z))
  +\frac{hC(z)}{\omega}(Q_2\mathbf y)(C(z),z).
\end{equation}

To bound the second term, we estimate \(\mathbf y(q_0,z)\) on
\(|q_0-1|,|z-1|\le R\delta\) for each fixed \(R>0\).
The term \(Y_0(q,z)=\omega^2P_\delta(q)/(q-T(z))\) contributes
\[
  (\Pi_\infty Y_0)(q_0,z)
  =\omega^2\frac{P_\delta(q_0)-P_\delta(T(z))}{q_0-T(z)}
  =O_R(\delta^{-3/2}),
\]
where the divided difference extends across \(q_0=T(z)\).
The bound follows from the derivative convergence in \eqref{eq:packet-limit}
and integration along the segment from \(T(z)\) to \(q_0\).

For \(1\leq j<A\), we take the levels \(\ell_j\) in
\eqref{eq:corner-state-collar-levels}. Since \(|T(z)-1|=|z-1|\), we obtain
\[
  |q-q_0|,\ |q-T(z)|\ge r(q)/2\ge d(q)/2
  \qquad(q\in\Gamma_{\ell_j}).
\]
The points \(q_0,T(z)\) lie inside the contour, as do the other possible
finite poles of \(Y_j\) by Lemma~\ref{lem:corner-rational-poles}.
The condition for \eqref{eq:corner-word-bounds} holds at \((q_*,z_*)=(q,z)\)
for small \(\delta\). Using \(Y_j=D^{-1}U_j\), \(|D(q,z)^{-1}|\lesssim r(q)^{-1}\),
and \eqref{eq:P-collar} with \(d(q)\gtrsim\ell_j\) in
\eqref{eq:corner-cauchy-projection} gives
\[
  |(\Pi_\infty Y_j)(q_0,z)|
  \lesssim M(P_\delta)e^{CA\ell_j}(C\Theta)^{2j}\ell_j^{1/6}
          \int_{\Gamma_{\ell_j}}r(q)^{-2}\,|dq|.
\]
With \(p=2\) and \(t\asymp\ell_j^{2/3}\),
\eqref{eq:corner-collar-dyadic-tail} bounds the integral by
\(O(\ell_j^{-2/3})\). The bounds following
\eqref{eq:corner-incoming-word-majorant} therefore give a summable
majorant for these terms after multiplication by \((A+2)^{-1/2}\).
Thus, their sum is \(O_R((A+2)^{1/2})=O_R(\delta^{-3/4})\).
Together with the estimate for \(Y_0\), this gives
\begin{equation}\label{eq:corner-y-local-bound}
  \sup_{|q_0-1|,\,|z-1|\le R\delta}|\mathbf y(q_0,z)|
  =O_R(\delta^{-3/2}).
\end{equation}
Applying Cauchy's estimates to \eqref{eq:corner-y-local-bound}
on a larger fixed scaled polydisk gives
\((Q_2\mathbf y)(C(1+\delta s),1+\delta s)=O_R(\delta^{-5/2})\) for
\(|s|\le R\). Hence, the second term in \eqref{eq:corner-second-incoming-equation}
is \(O_R(\delta)\) after multiplication by \(\sqrt\delta\), since \(h=\delta^3\).
Using \eqref{eq:corner-other-axis-root} and
\eqref{eq:corner-first-incoming-limit} in the first term then gives
\eqref{eq:corner-second-incoming-limit}.
\end{proof}

\subsection{The two-line norm}\label{app:metric}

The line integrals in \eqref{highfrequencylimitofforcing} and
\eqref{highfrequencylimitofstate} are multiples of the squared norm
in \eqref{eq:time-metric}.

\begin{lemma}\label{lem:corner-two-line-norm}
Let \(T>0\), and extend \(a\in L^2(0,T)\) by zero to \((0,\infty)\).
Then the profile in \eqref{eq:corner-profile} satisfies
\begin{equation}\label{eq:two-line-energy}
  \int_{\mathbb R}
    \bigl(|p_a(iy)|^2+|p_a(-i\omega y)|^2\bigr)\frac{dy}{2\pi}
  =\frac{\sqrt3}{2\Gamma(1/3)}\|a\|_{\mathcal H}^2.
\end{equation}
In particular,
\begin{equation}\label{eq:corner-two-line-L2-bound}
  \int_{\mathbb R}
    \bigl(|p_a(iy)|^2+|p_a(-i\omega y)|^2\bigr)\frac{dy}{2\pi}
  \leq\frac{3\sqrt3}{\Gamma(1/3)}T^{1/3}\|a\|_{L^2(0,T)}^2.
\end{equation}
\end{lemma}

\begin{proof}
Multiplication by \(\chi\) takes the two lines in
\eqref{eq:two-line-energy} to \(e^{\pm i\pi/3}\mathbb R\) and
preserves arclength. For \(\lambda\) on either of these lines,
\(t\mapsto E_{2/3}(\lambda t^{2/3})\) is bounded on \([0,\infty)\)
by the sectorial asymptotics of the Mittag--Leffler function
\cite[Section~3.4]{GKMR}. In particular, the integral defining
\(p_f\) in \eqref{eq:corner-profile} is well defined on the two
lines for every \(f\in L^1(0,\infty)\). For exponential inputs,
the Mittag--Leffler Laplace transform gives
\begin{equation}\label{eq:corner-ML-laplace}
  R_\zeta(\lambda)
  :=\int_0^\infty e^{-\zeta t}E_{2/3}(\lambda t^{2/3})\,dt
  =\frac{\zeta^{-1/3}}{\zeta^{2/3}-\lambda},
  \qquad \Re\zeta>0,
\end{equation}
with principal powers. Termwise integration first gives the identity
for real \(\zeta>|\lambda|^{3/2}\) by absolute convergence
\cite[Section~3.7.1]{GKMR}. Both sides are holomorphic for
\(\Re\zeta>0\), since the integrand is exponentially damped and
\(|\arg(\zeta^{2/3})|<\pi/3\). The identity theorem gives
\eqref{eq:corner-ML-laplace} on that half-plane.

For \(\zeta,\eta>0\), put \(A=\zeta^{2/3}\) and \(B=\eta^{2/3}\).
For \(\theta=\pi/3\), the rational integrand
\[
  \overline{R_\zeta(e^{i\theta}y)}R_\eta(e^{i\theta}y)
  =\frac{(\zeta\eta)^{-1/3}}
     {(A-e^{-i\theta}y)(B-e^{i\theta}y)}
  \qquad (y\in\mathbb R)
\]
has one pole in the upper half-plane, at \(y=e^{i\theta}A\).
By the residue theorem, its integral with measure \(dy/(2\pi)\)
equals \(-i e^{i\theta}(\zeta\eta)^{-1/3}/(B-e^{2i\theta}A)\).
Adding the complex conjugate from the line \(\theta=-\pi/3\) gives
\begin{equation}\label{eq:corner-two-line-residue}
  \begin{aligned}
   &\sum_{\theta=\pm\pi/3}\int_{\mathbb R}
     \overline{R_\zeta(e^{i\theta}y)}R_\eta(e^{i\theta}y)
       \frac{dy}{2\pi} \\
   &\qquad=\sqrt3\,(\zeta\eta)^{-1/3}\frac{A+B}{A^2+AB+B^2} \\
   &\qquad=\frac{\sqrt3}{2}\left(
        \frac{\zeta^{-1/3}+\eta^{-1/3}}{\zeta+\eta}
        +\frac{\eta^{-1/3}-\zeta^{-1/3}}{\zeta-\eta}\right),
  \end{aligned}
\end{equation}
where the last quotient is extended by continuity to \(\eta=\zeta\).

Write \(K(t,u)=|t-u|^{-2/3}+(t+u)^{-2/3}\) for the kernel in
\eqref{eq:time-metric}. Integrating in \(|t-u|\) on the regions
\(t>u\) and \(u>t\) gives the first identity below. The change of
variables \((t,u)\mapsto(t,t+u)\) gives the second.
\begin{equation}\label{eq:corner-kernel-laplace}
  \begin{aligned}
    \int_0^\infty\!\!\int_0^\infty
      e^{-\zeta t-\eta u}|t-u|^{-2/3}\,du\,dt
      &=\Gamma(1/3)\frac{\zeta^{-1/3}+\eta^{-1/3}}{\zeta+\eta},\\
    \int_0^\infty\!\!\int_0^\infty
      e^{-\zeta t-\eta u}(t+u)^{-2/3}\,du\,dt
      &=\Gamma(1/3)\frac{\eta^{-1/3}-\zeta^{-1/3}}{\zeta-\eta}.
  \end{aligned}
\end{equation}
The diagonal value is again obtained by continuity. Comparing
\eqref{eq:corner-two-line-residue} and \eqref{eq:corner-kernel-laplace}
proves \eqref{eq:two-line-energy}, with the integral in
\eqref{eq:time-metric} on the right, for finite linear combinations of
\(e^{-nt}\), \(n\geq1\).

These combinations are dense in \(L^2((0,\infty),e^t\,dt)\). Indeed,
the unitary change of variables
\[
  f\longmapsto\bigl[x\mapsto x^{-1}f(-\log x)\bigr],
  \qquad 0<x<1,
\]
sends \(e^{-nt}\) to \(x^{n-1}\). The time form is continuous on this
weighted space. To see this, use \(K(t,u)\leq2|t-u|^{-2/3}\).
On \(|t-u|\leq1\), Young's inequality with the integrable
convolution kernel \(\mathbf 1_{[-1,1]}(v)|v|^{-2/3}\) bounds the
form by a constant times the product of the \(L^2\) norms. On
\(|t-u|>1\), the product of the \(L^1\) norms gives the bound.
Both norms are controlled by the weighted \(L^2\) norm.

Take finite linear combinations \(a_j\) converging to \(a\) in
this weighted space. By the identity on their span,
\((p_{a_j}(iy),p_{a_j}(-i\omega y))\) is Cauchy in
\(L^2(\mathbb R,dy/(2\pi);\mathbb C^2)\). For each point on either
line, the boundedness of the Mittag--Leffler factor and convergence
\(a_j\to a\) in \(L^1\) give convergence of the profile integral
to \(p_a\). Thus, the line-space limit is the pair of traces of
\(p_a\), proving \eqref{eq:two-line-energy}.

Finally, for \(0<t<T\),
\[
  \int_0^T K(t,u)\,du
  =3\bigl((T-t)^{1/3}+(T+t)^{1/3}\bigr)
  \leq6T^{1/3}.
\]
By symmetry and the Schur test,
\(\|a\|_{\mathcal H}^2\leq6T^{1/3}\|a\|_{L^2(0,T)}^2\).
Substitution in \eqref{eq:two-line-energy} proves
\eqref{eq:corner-two-line-L2-bound}.
\end{proof}

\begin{proof}[Proof of Proposition~\ref{prop:corner}]
Let \(E\) be as in the proposition. The case \(E=\{0\}\) is
immediate, so suppose \(E\ne\{0\}\). Choose a common upper support
bound \(T_*\) for a basis of \(E\). By
Lemma~\ref{lem:hardy-iteration}, \(S_1a\) also vanishes for \(t>T_*\)
and belongs to \(L^2(0,T_*)\) for every \(a\in E\). By
\eqref{eq:corner-outgoing-norm-limit} and \eqref{eq:two-line-energy},
\[
  \bigl\|V^{-1/2}M_hu_h(a)\bigr\|^2
  \longrightarrow\frac{\sqrt3}{2\Gamma(1/3)}\|a\|_{\mathcal H}^2.
\]

For \(R>0\), restrict the two state-trace integrals in
\eqref{eq:corner-lattice-trace-norms} to \(q=e^{i\delta y}\) and
\(z=e^{i\delta y}\) with \(|y|\leq R\).
By Lemma~\ref{lem:corner-state-traces}, their sum satisfies
\begin{equation}\label{eq:corner-state-arc-limit}
  \begin{aligned}
  &\lim_{h\to0^+}\frac{\delta}{2\pi}\int_{-R}^R
    \bigl(|F_h(e^{i\delta y})|^2
          +|F_{0,h}(e^{i\delta y})|^2\bigr)\,dy\\
  &\qquad=
  \int_{-R}^R
    \bigl(|p_{S_1a}(iy)|^2+|p_{S_1a}(-i\omega y)|^2\bigr)
    \frac{dy}{2\pi}.
  \end{aligned}
\end{equation}
The two limits in \(h\) are uniform on the \(\mathcal H\)-unit sphere
of \(E\). Indeed, the corresponding quantities are Hermitian
quadratic forms on \(E\) by linearity of the lift, so convergence
on every \(a\in E\) implies convergence of their matrices in a
fixed basis by polarization. As \(R\to\infty\), the integral on
the right of \eqref{eq:corner-state-arc-limit} increases to
\(\frac{\sqrt3}{2\Gamma(1/3)}\|S_1a\|_{\mathcal H}^2\) by
\eqref{eq:two-line-energy}. This convergence is also uniform on
the unit sphere by the same finite-dimensional argument.

The minimum of
\(\|S_1a\|_{\mathcal H}^2-\|a\|_{\mathcal H}^2\)
on the \(\mathcal H\)-unit sphere of \(E\) is positive. Choose \(R\)
large enough that the limiting arc integral exceeds the limiting
forcing norm squared uniformly on the sphere. Then choose \(h>0\)
sufficiently small so that the same strict inequality holds for the
actual arc integral and forcing norm squared. Since the full state
norm squared dominates the arc integral, homogeneity gives
\[
  \|V^{1/2}u_h(a)\|^2>\|V^{-1/2}M_hu_h(a)\|^2,
  \qquad a\in E\setminus\{0\}.
\]
In particular, the map \(a\mapsto u_h(a)\) is injective on \(E\).
Its image lies in the operator domain, and
\(M_hu_h(a)\in\operatorname{ran}V\) by
Lemma~\ref{lem:corner-polynomial-lift}. Applying
Lemma~\ref{lem:boundary-index} to this image yields
\(\Delta(\alpha)\geq\dim E\) for all sufficiently large
\(\alpha=h^{-1}\).
\end{proof}

\end{document}